\documentclass[11pt]{article}
\usepackage[T1]{fontenc}
\usepackage[utf8]{inputenc}
\usepackage{lmodern,microtype}
\usepackage[margin=1.1in]{geometry}
\usepackage{amsmath,amssymb,amsthm}
\usepackage{booktabs,enumitem}
\usepackage{tikz,pgfplots}
\usetikzlibrary{arrows.meta}
\pgfplotsset{compat=1.16}
\usepackage[hidelinks]{hyperref}

\newtheorem{theorem}{Theorem}[section]
\newtheorem{proposition}[theorem]{Proposition}
\newtheorem{lemma}[theorem]{Lemma}
\newtheorem{corollary}[theorem]{Corollary}
\theoremstyle{definition}
\newtheorem{definition}[theorem]{Definition}
\newtheorem{example}[theorem]{Example}
\theoremstyle{remark}
\newtheorem{remark}[theorem]{Remark}

\newcommand{\C}{\mathbb{C}}
\newcommand{\R}{\mathbb{R}}
\newcommand{\Z}{\mathbb{Z}}
\newcommand{\E}{\mathbb{E}}
\newcommand{\Prob}{\mathbb{P}}
\newcommand{\Cs}{\mathbb{C}^{*}}
\newcommand{\cS}{\mathcal{S}}
\newcommand{\cX}{\mathcal{X}}
\newcommand{\cG}{\mathcal{G}}
\newcommand{\cH}{\mathcal{H}}
\newcommand{\cL}{\mathcal{L}}
\newcommand{\cK}{\mathcal{K}}

\newcommand{\cW}{\mathcal{W}}
\newcommand{\Var}{\operatorname{Var}}
\newcommand{\Fix}{\operatorname{Fix}}
\newcommand{\cyc}{\operatorname{cyc}}
\newcommand{\ind}{\operatorname{ind}}
\newcommand{\Sym}{\mathrm{Sym}}

\title{Witsenhausen's Counterexample: The Optimal Controller Is Either Linear or Has No Closed Form}
\author{S. Rasoul Etesami and Behrouz Touri}
\date{}

\begin{document}
\maketitle

\begin{abstract}
We revisit the Witsenhausen counterexample and show that the unsuccessful search for a \textit{reasonable} general optimal policy was not coincidental. More precisely, we show that
an optimal first controller is either affine, or there is no nonempty open interval on which it coincides with a function
that can be constructed from single-valued analytic functions with at most countably many singular points by finitely many
arithmetic operations, compositions, differentiations, integrations and solutions of polynomial equations. We also give a short proof that the optimal second controller is not given on any half-line by a real expression in terms of powers, exponentials and logarithms. We further extend the result on the first controller to systems with several controllers. It also extends to non-Gaussian initial states with finite variance and without atoms, for which an optimal first controller is never affine.
\end{abstract}

\section{Introduction and Problem Formulation}\label{sec:intro}


We consider the system with two controllers $C_1$ and $C_2$ that is shown in Figure~\ref{fig:block}(a). Let $X$ and $Z$ be
independent real random variables with $X\sim\mathcal N(0,\sigma^2)$ and $Z\sim\mathcal N(0,1)$, where $\sigma>0$. An
\emph{admissible pair} of controllers consists of two Borel measurable functions $u_1,u_2:\R\to\R$. The first controller
observes the initial state $X$ and moves it to
\[
S=X+u_1(X).
\]
The second controller observes $Y=S+Z$ and applies the action $u_2(Y)$. It has access neither to $X$ nor to $S$. For a
given weight $k>0$, the cost of the pair is
\begin{equation}\label{eq:cost}
J(u_1,u_2)=K\,\E\bigl[u_1(X)^2\bigr]+\E\bigl[(S-u_2(Y))^2\bigr],\qquad K=k^2 .
\end{equation}
An admissible pair is called \emph{optimal} if it minimizes $J$ over all admissible pairs. A controller is called optimal
if it belongs to an optimal pair. The cost does not change if $u_1$ and $u_2$ are modified on sets of Lebesgue measure zero. We therefore identify controllers that coincide almost everywhere. For example, the statement
that $u_1$ is affine means that $u_1$ coincides almost everywhere with an affine function.

\begin{figure}[!ht]
\centering
\begin{tikzpicture}[>={Stealth[length=2.2mm]},line width=0.7pt,every node/.style={font=\small},
  sum/.style={circle,draw,inner sep=0pt,minimum size=6.5mm},
  first/.style={green!40!black},second/.style={violet!85!black},
  ctrl/.style={draw,minimum width=1.25cm,minimum height=0.95cm,font=\normalsize}]
\node[blue!75!black,anchor=east] (X) at (0,0) {$X\sim\mathcal N(0,\sigma^2)$};
\node[sum] (s1) at (3.75,0) {$+$};
\node[ctrl,first] (C1) at (1.65,-1.6) {$C_1$};
\node[sum] (s2) at (6.0,-1.6) {$+$};
\node[red!75!black] (Z) at (6.0,-2.85) {$Z\sim\mathcal N(0,1)$};
\node[ctrl,second] (C2) at (8.0,-1.6) {$C_2$};
\node[sum] (s3) at (10.1,0) {$+$};
\node[anchor=west] (e) at (11.1,0) {$S-u_2(Y)$};
\draw[->] (X.east)--(s1.west);
\draw[->] (0.35,0)|-(C1.west);
\draw[->,first] (C1.east)-|node[pos=0.25,below]{$u_1(X)$}(s1.south);
\draw[->] (s1.east)--node[pos=0.09,above,first]{$S$}(s3.west);
\draw[->] (4.95,0)|-(s2.west);
\draw[->,red!75!black] (Z.north)--(s2.south);
\draw[->] (s2.east)--node[above]{$Y$}(C2.west);
\draw[->,second] (C2.east)-|node[pos=0.25,below]{$u_2(Y)$}(s3.south);
\draw[->] (s3.east)--(e.west);
\node[font=\footnotesize] at (9.6,0.22) {$+$};
\node[font=\footnotesize] at (9.85,-0.52) {$-$};
\fill (0.35,0) circle (1.4pt) (4.95,0) circle (1.4pt);
\node[font=\normalsize] at (5.4,-3.75) {minimize $\ K\,\E\bigl[u_1(X)^2\bigr]+\E\bigl[(S-u_2(Y))^2\bigr]$};
\node at (5.4,-4.45) {(a) block diagram and cost};
\end{tikzpicture}

\bigskip
{\small
\begin{tabular}{@{}l@{\hspace{2em}}l@{\hspace{2em}}l@{}}
\toprule
controller & information & action\\
\midrule
$C_1$ & $\mathcal I_1=\{X\}$ & $u_1(X)$, which moves the state from $X$ to $S=X+u_1(X)$\\
$C_2$ & $\mathcal I_2=\{Y\}$ with $Y=S+Z$ & $u_2(Y)$, which is an estimate of $S$\\
\bottomrule
\end{tabular}

\medskip
(b) information structure}
\caption{Witsenhausen's counterexample. The first controller observes the initial state exactly, but its action is penalized. The action of the second controller is not
penalized, but this controller observes the state $S$ only in the presence of noise. The first action affects $Y$, and the second controller does not know $X$.}
\label{fig:block}
\end{figure}

The \emph{information structure} of a problem with several controllers specifies which variables are known to each controller when it acts. In the present problem,
the information of $C_1$ is $\mathcal I_1=\{X\}$, and the information of $C_2$ is $\mathcal I_2=\{Y\}$; see Figure~\ref{fig:block}(b). An information structure is called \emph{classical} if
every controller knows everything that is known to the controllers acting before it \cite{Witsenhausen1971}. It is called \emph{partially nested} if every controller knows
everything that is known to those controllers whose actions affect its own observations \cite{HoChu1972}. If the system is linear, the cost is quadratic and the random variables are Gaussian,
then affine controllers are optimal in both cases \cite{HoChu1972}. Here the action $u_1(X)$ affects the observation $Y$, but $C_2$ does not know $X$. So the
information structure is not partially nested, and in particular it is nonclassical. This is the source of the difficulty: if $C_2$ observed $X$ in addition to $Y$, then the actions $u_1=0$ and
$u_2=X$ would have cost zero. In the actual problem, the first action has two effects. It changes the state, and it determines how much information about the state is contained in $Y$.

This problem was introduced by Witsenhausen \cite{Witsenhausen1968}. The dynamics are linear, the cost is quadratic and
the random variables are Gaussian. Witsenhausen proved that an optimal pair exists for all $k,\sigma>0$
and that, for some values of the parameters, no pair of affine controllers is optimal. Overviews of the subject are given
in \cite{Ho2008,Basar2008}.

Many authors have computed good controllers numerically; see, for example, \cite{Baglietto2001,LeeLauHo2001}. Explicit
quantization-based controllers are known whose cost is within a constant factor of the optimal cost for all $k$ and $\sigma$
\cite{GroverParkSahai2013}. A discrete version of the problem is NP-complete \cite{PapadimitriouTsitsiklis1986}. In
December 2026, three manuscripts presented algorithms which compute, for every prescribed tolerance, a pair of controllers
whose cost exceeds the optimal cost by at most this tolerance \cite{AstraZhang2026,Ganz2026,LiChatGPT2026}. None of these works provides a closed-form expression
for an optimal controller, except for parameters for which affine controllers are optimal. The purpose of this paper is to show that an optimal first
controller has no such expression unless it is affine. For elementary functions, a result of this type is also stated by Ganz \cite[Theorem~13.1]{Ganz2026}. The class of expressions considered in the
present paper is larger than the class of elementary functions, and the main part of the proof uses a different method. The relation between the results is discussed in Section~\ref{sec:related}.

\subsection{Main results}\label{sec:results}

We describe a first controller $u_1$ by the function
\[
t(x)=x+u_1(x),
\]
that is, by the position to which it moves the state $x$. This function is called the \emph{signal} of $u_1$. The signal of
an optimal first controller coincides almost everywhere with a unique function that is strictly increasing and
right-continuous; see Proposition~\ref{prop:facts}. This function is called the \emph{optimal
signal} of the optimal pair, and we always work with it. We write $t(c-)$ for the left limit of $t$ at $c$. A \emph{jump}
of $t$ is a point $c$ with $t(c-)<t(c)$, and the difference $t(c)-t(c-)$ is the \emph{height} of the jump.

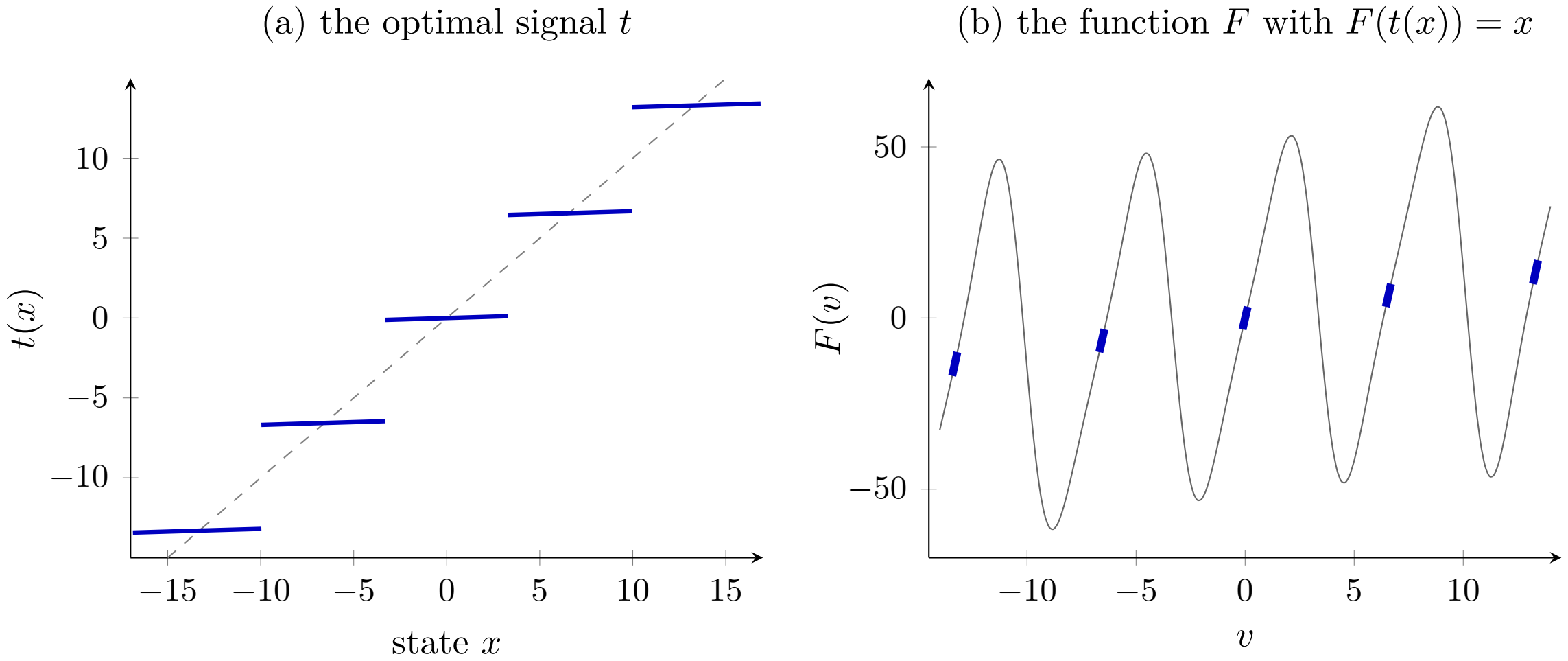
\begin{figure}[t]
\centering
\begin{tikzpicture}
\begin{axis}[name=left,width=0.48\textwidth,height=6.2cm,xmin=-17,xmax=17,ymin=-15,ymax=15,
  xlabel={state $x$},ylabel={$t(x)$},ylabel shift=-6pt,title={(a) the optimal signal $t$},
  tick label style={font=\footnotesize},title style={font=\small},label style={font=\small},
  axis lines=left,xtick={-15,-10,...,15},ytick={-10,-5,0,5,10}]
\addplot[gray,dashed,thin] coordinates {(-15,-15)(15,15)};
\addplot[blue!75!black,very thick] coordinates {(-16.872,-13.431)(-13.462,-13.313)(-9.964,-13.196)};
\addplot[blue!75!black,very thick] coordinates {(-9.964,-6.686)(-6.652,-6.569)(-3.295,-6.452)};
\addplot[blue!75!black,very thick] coordinates {(-3.295,-0.117)(0,0)(3.295,0.117)};
\addplot[blue!75!black,very thick] coordinates {(3.295,6.452)(6.652,6.569)(9.964,6.686)};
\addplot[blue!75!black,very thick] coordinates {(9.964,13.196)(13.462,13.313)(16.872,13.431)};
\end{axis}
\begin{axis}[at={(left.east)},anchor=west,xshift=1.6cm,width=0.48\textwidth,height=6.2cm,
  xmin=-14.5,xmax=14.5,ymin=-70,ymax=70,xlabel={$v$},ylabel={$F(v)$},ylabel shift=-8pt,
  title={(b) the function $F$ with $F(t(x))=x$},tick label style={font=\footnotesize},title style={font=\small},
  label style={font=\small},axis lines=left,xtick={-10,-5,0,5,10},ytick={-50,0,50}]
\newcommand{\Fcurve}{(0,0)(0.2,5.64)(0.4,11.35)(0.6,17.18)(0.8,23.15)(1,29.22)(1.2,35.29)(1.4,41.11)(1.6,46.32)
(1.8,50.44)(2,52.89)(2.2,53.09)(2.4,50.54)(2.6,44.93)(2.8,36.30)(3,25.04)(3.2,11.90)(3.4,-2.06)(3.6,-15.65)
(3.8,-27.75)(4,-37.43)(4.2,-44.09)(4.4,-47.56)(4.6,-47.98)(4.8,-45.82)(5,-41.67)(5.2,-36.18)(5.4,-29.91)
(5.6,-23.32)(5.8,-16.74)(6,-10.32)(6.2,-4.14)(6.4,1.80)(6.6,7.54)(6.8,13.17)(7,18.75)(7.2,24.34)(7.4,29.99)
(7.6,35.70)(7.8,41.42)(8,47.03)(8.2,52.28)(8.4,56.80)(8.6,60.13)(8.8,61.69)(9,60.92)(9.2,57.32)(9.4,50.65)
(9.6,40.94)(9.8,28.64)(10,14.54)(10.2,-0.24)(10.4,-14.47)(10.6,-26.95)(10.8,-36.73)(11,-43.20)(11.2,-46.19)
(11.4,-45.91)(11.6,-42.87)(11.8,-37.77)(12,-31.32)(12.2,-24.15)(12.4,-16.79)(12.6,-9.55)(12.8,-2.63)(13,3.92)
(13.2,10.10)(13.4,15.99)(13.6,21.65)(13.8,27.18)(14,32.65)}
\addplot[gray!80!black,thin,smooth] coordinates {\Fcurve};
\addplot[gray!80!black,thin,smooth,x filter/.expression={-x},y filter/.expression={-y}] coordinates {\Fcurve};
\addplot[blue!75!black,line width=2.2pt] coordinates {(-13.431,-16.872)(-13.196,-9.964)};
\addplot[blue!75!black,line width=2.2pt] coordinates {(-6.686,-9.964)(-6.452,-3.295)};
\addplot[blue!75!black,line width=2.2pt] coordinates {(-0.117,-3.295)(0.117,3.295)};
\addplot[blue!75!black,line width=2.2pt] coordinates {(6.452,3.295)(6.686,9.964)};
\addplot[blue!75!black,line width=2.2pt] coordinates {(13.196,9.964)(13.431,16.872)};
\end{axis}
\end{tikzpicture}
\caption{Numerically computed optimal signal for $k=0.2$, $\sigma=5$ and the corresponding function $F$ defined in
\eqref{eq:F}. The graph of $t$ is obtained from the thick parts of the graph of $F$ by interchanging the axes. The thin
parts of the graph of $F$ correspond to the intervals that are skipped by $t$ at its jumps.}
\label{fig:stairs}
\end{figure}

Figure~\ref{fig:stairs}(a) shows a numerically computed optimal signal for the benchmark parameters $k=0.2$ and
$\sigma=5$. Its graph has the form of a staircase with slightly increasing steps. The first controller concentrates the
state in well separated clusters, which the second controller can distinguish in spite of the noise.

A nonexistence result requires a precise notion of a closed-form expression, and it is strongest if the class of admitted
expressions is large. We use the following class. A \emph{building block} is a single-valued analytic function on the complex
plane with at most countably many singular points. A function is called \emph{simple}\footnote{In measure theory, a simple
function is a measurable function with finitely many values. The term is not used in this sense here.} if it can be obtained
from building blocks by finitely many additions, subtractions, multiplications, divisions, compositions, differentiations,
integrations and solutions of polynomial equations. The last operation leads from functions $a_0,\dots,a_n$, which are not all zero, to a function
$g$ with $a_0g^n+a_1g^{n-1}+\dots+a_n=0$. The precise definition, which takes into account that functions such as $\sqrt x$ and $\log x$ are multivalued in
the complex plane, is given in Definition~\ref{def:simple}. The class of simple functions contains
\begin{itemize}[nosep]
\item all polynomials and rational functions, the functions $e^x$, $\sin x$, $\cos x$, $\tanh x$, the Gaussian distribution
function, Euler's Gamma function, the Bessel functions $J_n$ with $n\in\Z$, and more generally all \emph{entire functions} (functions that are analytic
on the whole complex plane) and all \emph{meromorphic functions} (quotients of two entire functions), since these are building blocks;
\item the logarithm $\log x=\int dx/x$, the powers $x^\alpha=e^{\alpha\log x}$, in particular all roots $x^{1/n}$, and the
inverse trigonometric functions, for example $\arctan x=\int dx/(1+x^2)$;
\item all \emph{algebraic functions}, that is, all solutions $g$ of an equation $P(x,g(x))=0$ with a polynomial $P\ne0$, for example the
solution $g$ of $g^5+g=x$, which cannot be expressed in terms of roots;
\item all functions that are given by a formula composed of finitely many functions of this kind.
\end{itemize}
In particular, the class contains all \emph{elementary functions} in the sense of Liouville \cite{Liouville1837}. These are the functions that are
obtained from the variable $x$ and complex constants by finitely many algebraic operations, exponentials and logarithms, where an algebraic operation is an arithmetic operation
or the solution of a polynomial equation. The class also contains the antiderivatives of elementary functions, which need not be elementary. Our main result is the following theorem.

\begin{theorem}[First controller]\label{thm:first}
Let $k,\sigma>0$, let $t$ be an optimal signal, and let $u_1(x)=t(x)-x$ be the corresponding first controller. If $u_1$ is not affine, then
there is no nonempty open interval on which $t$ or $u_1$ agrees with a simple function. In particular, $u_1$ is then not an elementary function on any interval.
\end{theorem}

The theorem requires no assumption on the parameters $k$ and $\sigma$. The affine case cannot be excluded, since affine controllers are optimal for certain parameters. The following
threshold was found by Lu and Li \cite{LuLi2026v1}. For $\sigma>\frac12$ let $q_\sigma\in(0,1)$ be the solution of the first of the equations
\begin{equation}\label{eq:ksigma}
\sigma^2q_\sigma(2-q_\sigma)(1+q_\sigma)^2=1,\qquad\qquad k_\sigma=(2-q_\sigma)\sqrt{1-q_\sigma^2},
\end{equation}
and let $k_\sigma$ be defined by the second equation. The solution $q_\sigma$ exists and is unique, because the function $q\mapsto q(2-q)(1+q)^2$ increases strictly from $0$ to $4$ on the interval $[0,1]$. For $\sigma\le\frac12$ let $k_\sigma=0$. For $\sigma=5$ we have $k_\sigma\approx1.98$, and $k_\sigma$ increases to $2$ as $\sigma\to\infty$.
Lu and Li \cite[Theorem~1]{LuLi2026v2} state that a pair of affine controllers is optimal if and only if $k\ge k_\sigma$, and that this pair is then the only optimal pair up to modifications on null sets. In
Section~\ref{sec:gain} we prove that an optimal first controller is not affine if $0<k<k_\sigma$. The converse is not used in this paper.

Optimal controllers are determined only up to modifications on
null sets. We therefore state the consequence of Theorem~\ref{thm:first} in a form that does not depend on the choice of a
version.

\begin{corollary}\label{cor:range}
Let $0<k<k_\sigma$, and let $(u_1,u_2)$ be an optimal pair. Let $I$ be a nonempty open interval, and let
$g:I\to\R$ be a function that agrees with a simple function on $I$. Then $u_1(x)\ne g(x)$ for almost every $x\in I$.
\end{corollary}

The benchmark parameters $k=0.2$ and $\sigma=5$ belong to this range. Together with the theorem of Lu and Li we obtain a dichotomy. For $k\ge k_\sigma$ the optimal first controller is linear, and for $0<k<k_\sigma$ an optimal first
controller does not agree with a simple function on any interval.

Theorem~\ref{thm:first} extends to other control problems. Section~\ref{sec:general} contains a general version, Theorem~\ref{thm:general}, and two applications. Theorem~\ref{thm:several} is the analogue of Theorem~\ref{thm:first} for systems with an arbitrary number of controllers. Theorem~\ref{thm:nongaussian} concerns the
problem \eqref{eq:cost} with an initial state that is not Gaussian. If its distribution has a finite second moment and no atoms, then an optimal first controller is not affine for any $k>0$, and it does not agree with a simple function on any interval that contains $X$ with positive probability.

The optimal second controller is the conditional mean of $S$ given $Y$. In Section~\ref{sec:facts} we recall that it has a continuous version, which
is a quotient of two entire functions. We always work with this version. It is a building block, and a statement such as Theorem~\ref{thm:first} cannot
hold for it. We prove a weaker result, which concerns the representation of $u_2$ on half-lines by classical formulas.

\begin{definition}\label{def:L}
Let $\cL$ be the smallest set of real-valued functions, each defined on some half-line $(y_0,\infty)$, with the following
properties, where functions may be restricted to smaller half-lines whenever this is necessary.
\begin{enumerate}[label=(\roman*),nosep]
\item The set $\cL$ contains the real constants and the function $y\mapsto y$.
\item If $f,g\in\cL$, then $f+g$, $f-g$, $fg$ and $e^f$ belong to $\cL$. If, in addition, $g$ has no zeros on some half-line,
then $f/g\in\cL$.
\item If $f\in\cL$ is positive on some half-line, then $\log f\in\cL$, and $f^\alpha\in\cL$ for every $\alpha\in\R$.
\end{enumerate}
\end{definition}

Thus $\cL$ consists of the functions that are given for large $y$ by a formula composed of real constants, the variable $y$,
arithmetic operations, real powers, exponentials and logarithms, where all intermediate results are real. These functions were
studied by Hardy \cite{Hardy1912}. The condition on the intermediate results is essential, since otherwise trigonometric functions could be produced, for example
$\cos y=\frac12\bigl(e^{\sqrt{-y^2}}+e^{-\sqrt{-y^2}}\bigr)$.

\begin{theorem}[Second controller]\label{thm:second}
Let $0<k<k_\sigma$, and let $u_2$ be an optimal second controller. Then there is no half-line $(y_0,\infty)$ on which $u_2$ coincides with a function in $\cL$.
\end{theorem}

The theorem also holds for the function $y\mapsto u_2(-y)$, that is, for half-lines $(-\infty,y_0)$. Indeed, since the distributions of $X$ and $Z$ are symmetric, the pair of the controllers $-u_1(-x)$ and $-u_2(-y)$ is optimal as well, and $f\in\cL$ implies $-f\in\cL$. A more general version is
Theorem~\ref{thm:hardy}. It also excludes expressions that contain solutions of polynomial equations and antiderivatives, as long as all intermediate results are real; see Remark~\ref{rem:hardyalg}. Expressions that contain trigonometric functions are not excluded. For such
expressions we refer to the result of Ganz in Section~\ref{sec:related}.

The proof of Theorem~\ref{thm:first} relies on a result on entire functions which does not involve the control problem. A number $w$ is a \emph{critical value} of an
entire function $F$ if $w=F(p)$ for some $p\in\C$ with $F'(p)=0$. A \emph{local inverse} of $F$ is an analytic function $g$,
defined on some nonempty connected open subset of $\C$, with $F(g(x))=x$.

\begin{theorem}[Entire functions]\label{thm:entire}
Let $F$ be a nonconstant entire function. If some local inverse of $F$ is simple, then $F$ has only finitely many critical values.
\end{theorem}

This theorem is of independent interest. A quantitative version is Theorem~\ref{thm:count}. In the application to the control problem, the function $F$ is not known explicitly, but its growth can be estimated. We therefore use the following consequence.

\begin{corollary}[Entire functions of polynomial growth on a half-line]\label{cor:poly}
Let $F$ be an entire function that is real-valued and unbounded on the half-line $(0,\infty)$. Suppose that there are constants $C,m,\rho>0$ with
\begin{equation}\label{eq:polygrowth}
|F(v)|\le C(1+v^m)\quad\text{for all }v>0\qquad\text{and}\qquad|F(v)|\le C\,e^{|v|^\rho}\quad\text{for all }v\in\C .
\end{equation}
If some local inverse of $F$ is simple, then $F$ is a polynomial.
\end{corollary}

Conversely, all local inverses of a nonconstant polynomial are simple by definition. Corollary~\ref{cor:poly} is proved in Section~\ref{sec:growth}.

\subsection{Outline of the proof}\label{sec:outline}

The proof of Theorem~\ref{thm:first} consists of three steps.
\begin{enumerate}[label=\textbf{Step \arabic*.},wide,labelindent=0pt]
\item \emph{The optimal signal is locally the inverse of an entire function.} Let $R(v)$ denote the conditional mean squared
error of the optimal second controller, given that the state has been moved to $v$. If the first controller observes $x$ and
moves the state to $v$, the conditional expected cost is $K(v-x)^2+R(v)$. The minimizer $v=t(x)$ satisfies the first-order
condition $2K(v-x)+R'(v)=0$, which can be written as
\begin{equation}\label{eq:F}
F(v)=x,\qquad\text{where}\quad F(v)=v+\frac{R'(v)}{2K}.
\end{equation}
The function $F$ extends to an entire function. This step is carried out in Sections~\ref{sec:facts}--\ref{sec:signal}. The relation is known; see
Section~\ref{sec:related}.
\item \emph{If $t$ is not affine, then $F$ has infinitely many critical values.} The origin of the critical values can be seen at the jumps of $t$. Let $c$ be a jump. Both one-sided limits $a=t(c-)$ and $b=t(c)$
minimize the conditional expected cost for $x=c$. This implies that $F(a)=F(b)=c$ and that the mean value of $F-c$ over $[a,b]$
is zero. Consequently, $F$ has a critical value larger than $c$ and a critical value smaller than $c$; see Section~\ref{sec:jumps}. However, it is known only for a part of the parameters that $t$ has infinitely many jumps.
We therefore use a different argument, which is based on the growth of $F$. Since the optimal second controller satisfies $|u_2(y)|\le2|y|+2\sigma$, the function $|F(v)|$ grows at most like $v^2$ on the real axis. We show in Section~\ref{sec:growth} that an entire function with this kind of growth is a polynomial if it has only finitely many critical
values. If $F$ is a polynomial, then the growth of $R$ implies that $F$ has degree one, and hence $t$ is affine; see Lemma~\ref{lem:affine}.
\item \emph{An entire function with a simple local inverse has only finitely many critical values.} If the right-hand side $x$ of
the equation $F(v)=x$ moves along a closed path in the complex plane, the solutions $v$ are permuted. The permutations that arise
in this way form a group, the \emph{monodromy group} of $F^{-1}$. By a theorem of Khovanskii \cite{Khovanskii1995}, this group has a special structure if some local inverse of $F$ is
simple. One can pass from the whole group to a group of permutations that all fix a given solution in finitely many steps, each of which corresponds to an abelian group or to a finite group. Abelian groups arise from integrations, and finite
groups from polynomial equations. If polynomial equations are not used, the monodromy group is \emph{solvable}. We prove that this structure implies that the number of critical values is
finite. The concepts are introduced in Section~\ref{sec:monodromy}, and the proof is given in Section~\ref{sec:solvable}. A self-contained proof of Khovanskii's
theorem for the case considered here is given in Appendix~\ref{app:khovanskii}.
\end{enumerate}
If $t$ or $u_1$ agrees with a simple function on some interval, then $F$ has a simple local inverse by Step~1, and it has only finitely many critical values by Step~3. By Step~2, $t$ is then affine.

The state $x$ is a real variable. Nevertheless, complex values of $x$ are essential for the proof. On a single interval of continuity, for
example on one step of the staircase in Figure~\ref{fig:stairs}(a), the graph of $t$ is a smooth curve whose shape does not indicate whether $t$ agrees with a simple function. However,
the values of an analytic function on an arbitrarily small interval determine all its analytic continuations to complex arguments. The
number and the arrangement of the different branches that are obtained in this way contain the information that is needed to exclude simple
functions.

Equation \eqref{eq:F} is of the same type as Kepler's equation $v-\varepsilon\sin v=x$, which determines the position of a planet
on its orbit as a function of time. Liouville \cite{Liouville1837,Liouville1838} proved that the solution $v$ of Kepler's equation
is not an elementary function of $x$. Theorem~\ref{thm:first} is an analogue of this result for Witsenhausen's counterexample.

\subsection{Remarks on the scope of the results}\label{sec:scope}

\begin{remark}[Local character]
If $u_1$ has jumps, then it is obvious that it cannot be described by a single analytic expression on the whole real line.
Theorem~\ref{thm:first} is a much stronger statement. It excludes expressions that are valid only on one interval of continuity of
$u_1$, or on an arbitrarily small part of such an interval, even if the expression and its parameters may depend on the interval.
\end{remark}

\begin{remark}[Expressions in terms of the second controller]
For a given second controller, the optimal first controller is obtained by a one-dimensional minimization for each $x$. One may
ask whether $u_1$ has a closed-form expression in terms of $u_2$. By Theorem~\ref{thm:first}, the answer is negative unless $u_1$ is affine. Since $u_2$ is a building block, every function that is obtained from $u_2$ and other building blocks by
the operations listed above is simple.
\end{remark}

\begin{remark}[Nonsmooth expressions and parametric families]\label{rem:nonsmooth}
Expressions for quantizers and other nonsmooth controllers may contain absolute values, maxima and minima, rounding, or case
distinctions, where the conditions in the case distinctions are finitely many equations and inequalities between expressions of the same kind.
Let $g$ be a function on an interval that is defined by an expression with finitely many operations of this kind and
finitely many of the operations listed above. By passing to a smaller interval finitely many times, one can replace each absolute
value $|f|$ by $f$ or $-f$, each maximum or minimum by one of its arguments, each rounded quantity by a constant, and each case
distinction by one of the cases. Hence $g$ agrees with a simple function on some nonempty open subinterval, and
Theorem~\ref{thm:first} applies. In particular, if $u_1$ is not affine, then it is not given on any interval by a piecewise affine function, by a finite
combination of Gaussian radial basis functions, or by a feedforward neural network with finitely many units and activation functions
such as the hyperbolic tangent, the logistic function or $\max\{0,\cdot\}$, regardless of the values of the parameters. Networks of
this type have been used to approximate optimal controllers numerically \cite{Baglietto2001}.
\end{remark}

\begin{remark}[Limitations]\label{rem:limits}
(a) The results concern exact representations. They do not imply that controllers with an explicit formula are far from optimal in terms of the cost.
For example, let $k=0.2$, $\sigma=5$, let $c(x)$ be the integer multiple of $6.685$ closest to $x$, and put
$t(x)=c(x)+(x-c(x))/26$. This signal, together with the corresponding conditional mean as second controller, has cost $0.1673$,
whereas the optimal cost is $0.1669$ and the best affine pair has cost $0.96$. (b) The results do not contradict the algorithms in
\cite{AstraZhang2026,Ganz2026,LiChatGPT2026}, which compute optimal controllers as limits. (c) There are multivalued functions which are not simple. An example is
the Lambert function, that is, the solution $v$ of $ve^v=x$; see Example~\ref{ex:lambert}. The results make no statement about
expressions that contain such functions; see Section~\ref{sec:conclusions}.
\end{remark}

\subsection{Related work}\label{sec:related}

\emph{Structure of optimal controllers.} Wu and Verd\'u \cite{WuVerdu2011} proved that an optimal signal is strictly increasing and
has a real analytic left inverse. They concluded that an optimal first controller is not piecewise affine unless it is affine, and they mention without proof that every polynomial solution of the first-order condition is affine. The formula \eqref{eq:F} for this left inverse and the fact that $F$ is entire can be found in
\cite[Appendix~A.2]{AstraZhang2026}, \cite[Section~13.5]{Ganz2026} and, in a different normalization, in \cite[Section~2]{LiChatGPT2026}. Lu and Li \cite[Theorem~1]{LuLi2026v2} describe the parameters for which affine controllers are optimal, as stated above. For all other
parameters, the ratio $t(x)/x$ has no limit as $x\to\infty$. This is stated in the first version of their manuscript \cite[Theorem~1]{LuLi2026v1}. Ganz \cite[Theorem~13.2]{Ganz2026} states a quantitative version of this result for both controllers. We need the corresponding property of the ratio $u_2(y)/y$ and give a short proof, which follows these two works; see Section~\ref{sec:gain}.
Zhang \cite[Theorem~4.2]{AstraZhang2026} states that every optimal signal has infinitely many jumps if $0<k\le0.21$ and $\sigma\ge4.99$. Ganz \cite[Theorem~6.1]{Ganz2026} states the same property for all $\sigma>1$ and $0<k^2\le q(1+q)^2$, where
$q=(1-\sigma^{-2})^{1/2}$. For $\sigma=5$ this condition means that $0<k\le k_0$ with $k_0\approx1.9597$. In \cite[Section~6.8]{Ganz2026} the result is extended to small weights for all $\sigma>\frac12$. The results of the present paper do not depend on the number of jumps.

\emph{Expressions for optimal controllers.} The following results exclude certain expressions for optimal controllers.
\begin{itemize}[nosep]
\item If an optimal signal satisfies a polynomial equation $P(x,t(x))=0$ on a set of positive probability, where $P\ne0$, then it is
affine \cite[Theorem~A.1]{AstraZhang2026}. This result holds for all $k$ and $\sigma$. It excludes algebraic expressions. Theorem~\ref{thm:first} has the same form and covers a larger class of expressions.
\item Lu and Li \cite[Corollary~1]{LuLi2026v1} state that, outside the region of optimality of linear controllers, an optimal signal
does not coincide almost everywhere on a half-line with a function that is definable in an \emph{o-minimal} expansion of the real
field. An o-minimal expansion of the real field is a collection of subsets of the spaces $\R^n$ which contains all semialgebraic sets,
is closed under finite unions, complements, products and projections, and has the property that all its members in $\R$ are finite unions
of points and intervals. A function is definable if its graph belongs to the collection. Definable functions of one variable are
monotone near infinity. The statement therefore concerns the behavior of $t$ for large $|x|$, whereas Theorem~\ref{thm:first}
concerns arbitrary intervals. The statement is contained in the first version of the manuscript, but not in the second version \cite{LuLi2026v2}.
\item Ganz \cite[Theorem~13.1]{Ganz2026} states the following result for all $0<k<k_\sigma$. Neither controller of an optimal pair agrees on a set of positive Lebesgue measure
with an elementary function on an interval. Here elementary functions are defined as in Section~\ref{sec:results}, so that solutions of polynomial equations are admitted. The same is stated for functions that can be continued analytically along all paths which avoid a fixed finite set of complex
points, in particular for solutions of homogeneous linear differential equations with polynomial coefficients. The proof uses estimates for the growth of entire functions and differential algebra, that is, the algebraic theory of fields of functions that are closed under differentiation.
\end{itemize}
For the first controller, Corollary~\ref{cor:range} covers the same parameters as the last result, and it contains the statement on elementary functions. The class of simple functions is larger than the class of elementary functions. It also contains the antiderivatives of elementary functions, as well as all
expressions composed of elementary functions and arbitrary entire or meromorphic functions, for example the Gaussian
distribution function, the Gamma function, the Bessel functions $J_n$ or the optimal second controller. It does not contain all functions with the continuation property mentioned above; an exception is the Lambert function, see Example~\ref{ex:lambert}. Corollary~\ref{cor:range} can also be derived from the statement of Ganz on such functions, if it is combined with
Theorem~\ref{thm:entire} and with the Denjoy--Carleman--Ahlfors theorem quoted in Section~\ref{sec:growth}. For the second controller, the statement of Ganz on elementary functions
is stronger than Theorem~\ref{thm:second}, since it also covers bounded intervals and expressions with trigonometric functions.

The main part of our proof is based on a different method, namely on topological Galois theory. It leads to Theorem~\ref{thm:entire}, which is a general statement on entire functions and requires no assumption on their growth. Other steps of the proof follow \cite{Ganz2026}. This concerns the estimates for the growth of $F$ (Lemma~\ref{lem:F}), the
proof that $u_2(y)/y$ has no limit (Proposition~\ref{prop:gain}), the use of univalent functions in the proof that $F$ has infinitely many critical values (Proposition~\ref{prop:growth}), the conclusion that $t$ is affine if $F$ is a polynomial (Lemma~\ref{lem:affine}), which is also contained in the proof of
\cite[Theorem~A.1]{AstraZhang2026}, and the passage from sets of positive measure to intervals (Corollary~\ref{cor:range}). Complete proofs are included, so that the present paper does not depend on the recent manuscripts mentioned in this section.

\emph{Solvability in finite terms.} We use the topological version of Galois theory that goes back to Arnold and was developed by
Khovanskii \cite{Khovanskii1995,Khovanskii2014}. By this method it was shown that particular equations, such as $\tan v-v=x$, cannot be
solved in elementary functions \cite{BelovKanel2020,Allemand2026}. In \cite{BelovKanel2020}, elementary functions are understood in a narrower sense, without solutions of polynomial equations. Two general results are related to Theorem~\ref{thm:entire}.
\begin{itemize}[nosep]
\item Zelenko \cite{Zelenko2021} considers entire functions $F$ of finite order (this means that $|F(v)|\le e^{|v|^\rho}$ for some $\rho$ and all large
$|v|$) that attain every complex value and have infinitely many critical points, where all critical points are nondegenerate and have pairwise different critical
values. For such functions the equation $F(v)=x$ is not solvable by quadratures, that is, by finitely many arithmetic operations, differentiations, exponentiations and
integrations, even if solutions of polynomial equations are admitted in addition.
\item Marinov and Veselinov \cite{MarinovVeselinov2026} state that $F(v)=x$ is not solvable in elementary functions if $F$ is an
elementary meromorphic function with infinitely many critical values. Here, too, elementary functions are understood in the narrower sense.
\end{itemize}
Neither result is directly applicable to Witsenhausen's counterexample, because the function $F$ is defined by means of the unknown
optimal second controller. It is not known whether its critical points are nondegenerate, whether its critical values are pairwise
different, or whether it is elementary. Theorem~\ref{thm:entire} does not require any of these properties. We are not aware of an earlier
reference for it. Elementary functions with elementary inverses were studied by Ritt \cite{Ritt1925}. Rosenlicht \cite{Rosenlicht1969} proved Liouville's result on Kepler's equation and related results by means of differential algebra. The polynomials whose inverse functions can be expressed by radicals were determined by Ritt \cite{Ritt1922}. Burda and
Khovanskii \cite{BurdaKhovanskii2012} describe conditions on the orders of the permutations at the branch points under which a monodromy group is solvable.

\subsection{Prerequisites, notation and organization}\label{sec:notation}

We assume that the reader is familiar with probability theory and with the basic facts on analytic functions of one complex variable.
The following concepts are introduced when they are needed: germs and analytic continuation (Section~\ref{sec:germs}), monodromy groups
(Section~\ref{sec:follow}), solvable groups and almost solvable pairs of groups (Section~\ref{sec:groups}), functions of finite order and univalent functions (Section~\ref{sec:growth}), simple groups (Section~\ref{sec:chains}), Riemann surfaces (Section~\ref{sec:layers}) and Hardy fields
(Section~\ref{sec:hardy}). An elementary introduction to solvable groups, Riemann surfaces and monodromy is the book \cite{Alekseev2004}.

Section~\ref{sec:inverse} treats the optimal signal and the function $F$, and it contains the proof that affine controllers are not optimal for $0<k<k_\sigma$. Section~\ref{sec:monodromy} introduces simple functions and
monodromy groups, and reduces Theorems~\ref{thm:first} and~\ref{thm:entire} to a statement on the number of critical values of an entire function.
This statement is Theorem~\ref{thm:count}. It is proved in Section~\ref{sec:solvable}, which can be skipped on a first reading. Section~\ref{sec:second} treats the second controller. Section~\ref{sec:general} contains the extensions to other control problems. Section~\ref{sec:numerics}
contains a numerical illustration, and Section~\ref{sec:conclusions} concludes the paper. The appendices contain the proofs of Khovanskii's theorem and of four auxiliary results.
Appendix~\ref{app:simple} is needed only for expressions that contain solutions of polynomial equations. A reader who is mainly interested in expressions without this operation can restrict attention to solvable groups throughout. Table~\ref{tab:notation} lists the main notation.

\begin{table}[htb]
\centering\small
\begin{tabular}{@{}l@{\hspace{1.2em}}p{0.75\textwidth}@{}}
\toprule
$X,\ S,\ Y,\ Z$ & initial state, state after the first action, observation $Y=S+Z$, noise\\
$K=k^2$ & weight of the first cost term\\
$q_\sigma$, $k_\sigma$ & numbers defined in \eqref{eq:ksigma}; affine controllers are not optimal for $0<k<k_\sigma$\\
$t(x)=x+u_1(x)$, $t(c-)$ & optimal signal (right-continuous version), its left limit at $c$\\
$h$, $\varphi$ & optimal second controller, standard normal density\\
$R$, $F$ & conditional estimation error (in Section~\ref{sec:general}: remaining cost), and $F(v)=v+R'(v)/(2K)$\\
$A$ & set of all critical values and finite asymptotic values of $F$\\
$x_0$, $\Omega$ & base point $x_0\notin A$, set of all solutions of $F(v)=x_0$\\
$\Gamma$, $\Gamma_\omega$ & monodromy group, subgroup of all elements that fix $\omega\in\Omega$\\
$\Gamma^{(i)}$, $\ell$ & derived series of $\Gamma$, derived length of $\Gamma$ if $\Gamma$ is solvable\\
$\Lambda_i$ & chain of subgroups $\Gamma=\Lambda_0\supset\Lambda_1\supset\dots\supset\Lambda_k=\Gamma_{\omega_0}$ with a fixed $\omega_0\in\Omega$\\
$\cS_i$, $H_i$ & Riemann surfaces and holomorphic maps with $F=H_1\circ\dots\circ H_k$\\
$H:\cS'\to\cS$, $B$ & one of the maps $H_i$, and the corresponding exceptional set in $\cS$\\
$q$, $O$, $Q$, $N$ & base point in $\cS$, set $H^{-1}(q)$, permutation group of $O$, normal subgroup of $Q$\\
$w_j$, $\Delta_j$, $\lambda_j$, $s_j$ & critical values of $H$, discs around them, arcs from $q$ to the discs, elements of $Q$\\
$\cyc_E(s)$, $\ind_E(s)$ & number of cycles of $s$ that meet $E$, and $\ind_E(s)=|E|-\cyc_E(s)$\\
\bottomrule
\end{tabular}
\caption{Notation.}
\label{tab:notation}
\end{table}

\section{Properties of the optimal controllers}\label{sec:inverse}

\subsection{The optimal second controller}\label{sec:facts}

Let $(u_1,u_2)$ be an optimal pair, and put $S=X+u_1(X)$ and $Y=S+Z$. For a fixed first controller, the cost \eqref{eq:cost} is minimized by the conditional mean of $S$ given $Y$. Therefore $u_2$
coincides almost everywhere with the function
\begin{equation}\label{eq:h}
h(y)=\E[S\mid Y=y]=\frac{\E[S\,\varphi(y-S)]}{\E[\varphi(y-S)]},\qquad y\in\R,
\end{equation}
where $\varphi(y)=(2\pi)^{-1/2}e^{-y^2/2}$ is the standard normal density. From now on we identify $u_2$ with the continuous
function $h$.

For complex $y$ and real $s$ we have $|\varphi(y-s)|\le\varphi(0)\,e^{(\operatorname{Im}y)^2/2}$. Since $\E|S|<\infty$, the
numerator and the denominator in \eqref{eq:h} extend to entire functions of $y$. Hence $h$ extends to a quotient of two entire
functions, that is, to a meromorphic function. The only singular points of $h$ are the poles of this quotient, which are isolated.

\begin{lemma}\label{lem:h}
For all $y\in\R$ we have $h'(y)=\Var(S\mid Y=y)$ and $|h(y)|\le2|y|+2\sigma$.
\end{lemma}
\begin{proof}
Since $\varphi'(z)=-z\varphi(z)$, differentiation of \eqref{eq:h} yields
\[
h'(y)=\E[S(S-y)\mid Y=y]-h(y)\,\E[S-y\mid Y=y]=\E[S^2\mid Y=y]-h(y)^2=\Var(S\mid Y=y).
\]
The pair that consists of $u_1(x)=-x$ and $u_2=0$ has the cost $K\sigma^2$. Hence the optimal first controller satisfies $\E[u_1(X)^2]\le\sigma^2$, and therefore
$\E[S^2]^{1/2}\le\E[X^2]^{1/2}+\E[u_1(X)^2]^{1/2}\le2\sigma$. The conditional distribution of $S$ given $Y=y$ has a density with respect to the distribution of $S$, which is
proportional to $\varphi(y-s)$ and hence a decreasing function of $(s-y)^2$. So the conditional expectation of $(S-y)^2$ is at most its expectation. We obtain
\[
|h(y)-y|\le\E\bigl[(S-y)^2\mid Y=y\bigr]^{1/2}\le\E\bigl[(S-y)^2\bigr]^{1/2}\le2\sigma+|y| ,
\]
which implies the second assertion.
\end{proof}

\subsection{\texorpdfstring{The function $F$}{The function F}}\label{sec:F}

Suppose that the first controller observes $X=x$ and moves the state to $v\in\R$, and that the second controller uses $h$. Then the
conditional expected cost is
\begin{equation}\label{eq:row}
K(v-x)^2+R(v),\qquad\text{where}\quad R(v)=\E\bigl[(v-h(v+Z))^2\bigr].
\end{equation}
The function $R$ is the conditional mean squared error of the second controller, given that the state has been moved to $v$.

\begin{lemma}\label{lem:F}
The function $R$ extends to an entire function. Consequently, the function $F(v)=v+R'(v)/(2K)$ is entire. Moreover, there is a constant $C$ with
\begin{equation}\label{eq:Fgrowth}
|R(v)|+|F(v)|\le C(1+v^2)\quad\text{for all }v\in\R\qquad\text{and}\qquad|F(v)|\le C\,e^{|v|^2}\quad\text{for all }v\in\C .
\end{equation}
\end{lemma}
\begin{proof}
The substitution $y=v+z$ gives
\[
R(v)=\int_{-\infty}^{\infty}(v-h(y))^2\varphi(y-v)\,dy
\]
for real $v$. We use this formula to define $R(v)$ for $v\in\C$. Let $r>0$ and $|v|\le r$. Then
\[
|\varphi(y-v)|=\varphi(y-\operatorname{Re}v)\,e^{(\operatorname{Im}v)^2/2}\le e^{r^2/2}\,\varphi\bigl(\max\{|y|-r,\,0\}\bigr)\qquad\text{for all }y\in\R,
\]
and $|v-h(y)|\le r+2|y|+2\sigma$ by Lemma~\ref{lem:h}. So the integrand is bounded by an integrable function of $y$ that does not depend on
$v$. Since the integrand is an entire function of $v$ for every $y$, it follows from the theorems of Fubini and Morera that $R$ is analytic in the disc $|v|<r$. As $r$ is
arbitrary, $R$ is entire, and so are $R'$ and $F$.

In the rest of the proof, $C$ denotes constants that depend only on $K$ and $\sigma$ and may be different in each occurrence. First let $v$ be real. By Lemma~\ref{lem:h}, $|v-h(v+Z)|\le3|v|+2|Z|+2\sigma$, and hence $R(v)\le C(1+v^2)$. Differentiation under the integral sign gives
\[
R'(v)=\int_{-\infty}^{\infty}\bigl(2(v-h(y))+(y-v)(v-h(y))^2\bigr)\varphi(y-v)\,dy=\E\bigl[2(v-h(v+Z))+Z\,(v-h(v+Z))^2\bigr] .
\]
Therefore $|R'(v)|\le C(1+v^2)$, which implies the first estimate in \eqref{eq:Fgrowth}. For $v\in\C$ we have $|v-h(y)|\le|v|+2|y|+2\sigma$ and thus
\[
|R(v)|\le e^{(\operatorname{Im}v)^2/2}\,\E\bigl[\bigl(|v|+2|\operatorname{Re}v+Z|+2\sigma\bigr)^2\bigr]\le C(1+|v|^2)\,e^{|v|^2/2} .
\]
Cauchy's estimate for the circle of radius $1$ around $v$ yields $|R'(v)|\le C\bigl(1+(|v|+1)^2\bigr)e^{(|v|+1)^2/2}\le C\,e^{|v|^2}$. This implies the second estimate.
\end{proof}

\subsection{The optimal signal}\label{sec:signal}

\begin{proposition}\label{prop:facts}
Let $(u_1,u_2)$ be an optimal pair. There is a unique right-continuous function $t:\R\to\R$ with $t(x)=x+u_1(x)$ for almost all $x\in\R$. It has the following properties.
\begin{enumerate}[label=\textup{(P\arabic*)},nosep]
\item\label{P1} The function $t$ is strictly increasing and unbounded in both directions.
\item\label{P2} On every bounded interval, $t$ has only finitely many jumps, and it is real analytic outside a finite set.
\item\label{P3} For every $x\in\R$, both $t(x)$ and the left limit $t(x-)$ minimize the function \eqref{eq:row} over all $v\in\R$.
\item\label{P4} We have $F(t(x))=F(t(x-))=x$ for all $x\in\R$. In particular, $F$ is not constant.
\end{enumerate}
\end{proposition}

These properties are known. The monotonicity of the signal goes back to \cite{Witsenhausen1968,WuVerdu2011}, and proofs of all statements can be found in \cite[Lemma~2.2 and Appendix~A]{AstraZhang2026}. We include a short proof in order to
make the present paper independent of recent manuscripts.

\begin{proof}
\emph{Step 1: Minimizers.} For $x\in\R$ let $V_x(v)=K(v-x)^2+R(v)$, and let $M(x)\subset\R$ be the set of all points at which $V_x$ attains its minimum over $\R$. Since $R$ is continuous and nonnegative, $M(x)$ is nonempty and compact. If $v\in M(x)$, then
$V_x'(v)=2K(F(v)-x)=0$, and hence $F(v)=x$. In particular, $F$ is not constant, and the sets $M(x)$ and $M(x')$ are disjoint for $x\ne x'$. Let $x<x'$, $v\in M(x)$ and $v'\in M(x')$. If we add the inequalities $V_x(v)\le V_x(v')$ and $V_{x'}(v')\le V_{x'}(v)$, we obtain
$(v'-v)(x'-x)\ge0$. Since $v\ne v'$, it follows that $v<v'$. Finally, if $x_n\to x$ and $v_n\in M(x_n)$ converges to $v$, then $v\in M(x)$ by continuity.

\emph{Step 2: Definition of $t$.} Let $t(x)=\max M(x)$. By Step~1, $t$ is strictly increasing, and its one-sided limits at $x$ belong to $M(x)$. The limit from the right is at least $t(x)$ and belongs to $M(x)$. So it is equal to $t(x)$, and $t$ is right-continuous. This proves \ref{P3}, and
\ref{P4} follows from Step~1. By monotonicity, every element of $M(x)$ lies between $t(x-)$ and $t(x)$. Hence $M(x)=\{t(x)\}$ at every point $x$ at which $t$ is continuous. This is the case for all but countably many $x$.

\emph{Step 3: The function $t$ is the signal of $u_1$.} We have $J(u_1,h)=\E[V_X(X+u_1(X))]$. The first controller $x\mapsto t(x)-x$ together with $h$ has the cost $\E[\min_vV_X(v)]$. Since the pair $(u_1,h)$ is optimal, the two costs are equal. Hence $x+u_1(x)\in M(x)$ for almost all $x$, and by
Step~2 we have $x+u_1(x)=t(x)$ for almost all $x$. Two right-continuous functions which coincide almost everywhere are equal, so $t$ is unique.

\emph{Step 4: Proof of \textup{\ref{P1}} and \textup{\ref{P2}}.} If $t$ were bounded from above, then $t(x)$ would converge to a number $L$ as $x\to\infty$, and $x=F(t(x))$ would converge to $F(L)$, which is impossible. In the same way one sees that $t$ is not bounded from below. Now consider a bounded interval. The values
$t(x)$ and $t(x-)$ for $x$ in this interval lie in a bounded interval, which contains only finitely many zeros of the entire function $F'\ne0$. If $c$ is a jump, then $F(t(c-))=F(t(c))$, and by Rolle's theorem $F'$ has a zero in the interval $(t(c-),t(c))$. These intervals are pairwise disjoint. So there are only
finitely many jumps. If $t$ is continuous at $x$ and $F'(t(x))\ne0$, then in a neighborhood of $x$ the function $t$ coincides with the real analytic local inverse of $F$ that has the value $t(x)$ at $x$. Hence $t$ is real analytic near all but finitely many points of the interval.
\end{proof}

Property \ref{P4} states that the optimal signal is a solution $v=t(x)$ of the equation
\[
v+\frac{R'(v)}{2K}=x ,
\]
which is the first-order optimality condition of the first controller. On every interval on which $t$ is analytic, $t$ is a local
inverse of $F$. The contribution of the present paper is the analysis of
the local inverses of $F$ in the complex plane by means of topological Galois theory.

\subsection{Parameters for which affine controllers are not optimal}\label{sec:gain}

In this subsection we show that affine controllers are not optimal for $0<k<k_\sigma$, where $k_\sigma$ is defined in \eqref{eq:ksigma}. This is a consequence of a more general statement, which is also the basis of the result on the
second controller in Section~\ref{sec:second}. It concerns the ratio $u_2(y)/y$, which can be regarded as the gain of the second controller at the observation $y$.

\begin{proposition}[Asymptotic gain]\label{prop:gain}
Let $(u_1,u_2)$ be an optimal pair. If $u_2(y)/y$ has a limit as $y\to\infty$, then $k\ge k_\sigma$.
\end{proposition}

\begin{corollary}\label{cor:nonaffine}
Let $0<k<k_\sigma$, and let $(u_1,u_2)$ be an optimal pair. Then neither the optimal signal $t$ nor the function $u_2$ is affine.
\end{corollary}
\begin{proof}
If $t$ is affine, then $S=t(X)$ and $Y=S+Z$ are jointly Gaussian, and hence the conditional mean $u_2$ is affine. If $u_2$ is affine, then $u_2(y)/y$ has a limit as $y\to\infty$. This contradicts Proposition~\ref{prop:gain}.
\end{proof}

Corollary~\ref{cor:nonaffine} is one part of the theorem of Lu and Li \cite[Theorem~1]{LuLi2026v2}. Proposition~\ref{prop:gain} is contained in \cite[Theorem~13.2]{Ganz2026}. The following proof is a combination of the arguments in \cite[Lemmas~3 and~4]{LuLi2026v1}, where the
ratio $t(x)/x$ is considered, and in \cite[Section~13.1]{Ganz2026}. The idea is as follows. If $u_2(y)/y$ has a limit, then the optimal pair behaves for large $x$ and $y$ like a pair of linear controllers. We compare it with a pair which moves all states $x$ of a short interval $[r,r+1]$ to a single point $rw$, and
which uses the estimate $rw$ whenever the observation is close to $rw$. For the states in $[r,r+1]$, the second controller then makes almost no error. For the other states, the error can increase only if the observation is close to $rw$. For suitable $w$, this event has a much smaller probability than the
event $r\le X\le r+1$. The optimality of the original pair therefore implies an inequality between the parameters, which is violated for $k<k_\sigma$.

\begin{proof}[Proof of Proposition~\ref{prop:gain}]
Let $t$ be the optimal signal, let $h=u_2$, and suppose that $h(y)/y\to\beta$ as $y\to\infty$. By Lemma~\ref{lem:h}, $\beta$ is a real number. For $x\in\R$ let $V_x(v)=K(v-x)^2+R(v)$, as in the proof of Proposition~\ref{prop:facts}. We denote by $o(1)$ quantities that tend to zero if
the variable $v$, $x$, $y$ or $r$ in the respective formula tends to $\infty$.

\emph{Step 1: The gain of the first controller.} By Lemma~\ref{lem:h}, $|h(v+Z)|/v\le2+2|Z|+2\sigma$ for $v\ge1$. Moreover, $h(v+Z)/v\to\beta$ almost surely as $v\to\infty$. By dominated convergence,
\begin{equation}\label{eq:Rlimit}
\frac{R(v)}{v^2}=\E\Bigl[\Bigl(1-\frac{h(v+Z)}{v}\Bigr)^2\Bigr]\longrightarrow(1-\beta)^2\qquad(v\to\infty).
\end{equation}
Let $\psi(\theta)=K(\theta-1)^2+(1-\beta)^2\theta^2$. By \eqref{eq:Rlimit}, $V_x(\theta x)/x^2\to\psi(\theta)$ as $x\to\infty$, uniformly for $\theta$ in every compact subset of $(0,\infty)$. The minimum of $\psi$ over $\R$ is attained only at the point
\[
\alpha=\frac{K}{K+(1-\beta)^2}\in(0,1],\qquad\text{and}\qquad\psi(\alpha)=K(1-\alpha).
\]
We claim that $t(x)/x\to\alpha$ as $x\to\infty$. By \ref{P3}, $t(x)$ minimizes $V_x$. Hence $K(t(x)-x)^2\le V_x(t(x))\le V_x(x)=R(x)$, and $t(x)/x$ is bounded for large $x$ by \eqref{eq:Rlimit}. Let $x_n\to\infty$ be a sequence for which $t(x_n)/x_n$ converges to a number $\theta$. Then $\theta\ge0$ by \ref{P1}. If
$\theta>0$, then
\[
\psi(\theta)=\lim_{n\to\infty}\frac{V_{x_n}(t(x_n))}{x_n^2}\le\lim_{n\to\infty}\frac{V_{x_n}(\alpha x_n)}{x_n^2}=\psi(\alpha),
\]
and hence $\theta=\alpha$. If $\theta=0$, then $V_{x_n}(t(x_n))\ge K(t(x_n)-x_n)^2$ implies in the same way that $K\le\psi(\alpha)$. This is impossible, since $\psi(\alpha)=K(1-\alpha)<K$. So the claim is proved, and we also obtain
\begin{equation}\label{eq:Vmin}
V_x(t(x))=x^2\bigl(K(1-\alpha)+o(1)\bigr)\qquad(x\to\infty).
\end{equation}

\emph{Step 2: The density of the observation.} Let $p(y)=\E[\varphi(y-S)]$ be the density of $Y$, and let $L=1/(1+\sigma^2\alpha^2)$. We show that
\begin{equation}\label{eq:density}
\log p(y)=-\tfrac12\bigl(L+o(1)\bigr)y^2\qquad(y\to\infty).
\end{equation}
If $t(x)=\alpha x$ for all $x$, then $1/L$ is the variance of $Y$, and $u_2$ has the constant gain $1-L$. So the statement means that the observation has the same behavior for large values as in the linear case.
For the lower bound, let $x_y=\sigma^2\alpha Ly$. By Step~1, $y-t(x)=\bigl(1-\sigma^2\alpha^2L+o(1)\bigr)y=\bigl(L+o(1)\bigr)y$ uniformly for $x\in[x_y,x_y+1]$. It follows that
\[
p(y)\ge\Prob(x_y\le X\le x_y+1)\min_{x_y\le x\le x_y+1}\varphi(y-t(x))=\exp\Bigl(-\frac{x_y^2}{2\sigma^2}-\frac{L^2y^2}{2}+o(1)\,y^2\Bigr),
\]
where $x_y^2/\sigma^2+L^2y^2=(\sigma^2\alpha^2+1)L^2y^2=Ly^2$. For the upper bound, let $0<\varepsilon<1$ and $a=\alpha+\varepsilon$. Since $t$ is increasing and $t(x)/x\to\alpha$, there is a constant $D_1$ with $t(x)\le a|x|+D_1$ for all $x\in\R$. For $y>D_1$ this implies
$\varphi(y-t(x))\le\varphi\bigl(\max\{y-D_1-a|x|,0\}\bigr)$. The function
\[
\kappa(x)=\max\{y-D_1-a|x|,0\}^2+\frac{x^2}{\sigma^2}
\]
has the minimum $(y-D_1)^2/(1+\sigma^2a^2)$. Hence $\kappa(x)\ge(1-\varepsilon)(y-D_1)^2/(1+\sigma^2a^2)+\varepsilon x^2/\sigma^2$, and we obtain
\[
p(y)\le\frac{1}{2\pi\sigma}\int_{-\infty}^{\infty}e^{-\kappa(x)/2}\,dx\le D_2\exp\Bigl(-\frac{(1-\varepsilon)(y-D_1)^2}{2(1+\sigma^2a^2)}\Bigr)
\]
with a constant $D_2$ that does not depend on $y$. Since $\varepsilon$ is arbitrary, \eqref{eq:density} follows.

On the other hand, \eqref{eq:h} yields $p'(y)=\E[(S-y)\varphi(y-S)]=(h(y)-y)\,p(y)$. So the derivative of $\log p$ is $h(y)-y=(\beta-1+o(1))\,y$, and by integration we obtain $\log p(y)=-\frac12(1-\beta+o(1))\,y^2$. A comparison with \eqref{eq:density} shows that $1-\beta=L$. Therefore
\begin{equation}\label{eq:alphaL}
\alpha=\frac{K}{K+L^2}\qquad\text{with}\qquad L=\frac{1}{1+\sigma^2\alpha^2} .
\end{equation}
In particular, $0<\alpha<1$.

\emph{Step 3: Comparison with a modified pair.} Let $s=\sqrt{1-\alpha}\in(0,1)$. We show that
\begin{equation}\label{eq:necessary}
\frac{1}{\sigma\sqrt L}\ge1+s .
\end{equation}
Suppose that this inequality is violated. Then there are numbers $w$ and $\eta>0$ with
\[
1-s<w<1+s\qquad\text{and}\qquad w-\eta>\frac{1}{\sigma\sqrt L} .
\]
For $r\ge1$ we consider the pair of controllers with the signal $t_r$ and the second controller $h_r$, where
\[
t_r(x)=\begin{cases}rw&\text{if }r\le x\le r+1,\\t(x)&\text{otherwise},\end{cases}\qquad\qquad
h_r(y)=\begin{cases}rw&\text{if }|y-rw|\le\eta r,\\h(y)&\text{otherwise}.\end{cases}
\]
We compare the cost of this pair with the cost of the optimal pair. Let $m_r=\Prob(r\le X\le r+1)$.

First consider the event $r\le X\le r+1$. By \eqref{eq:Vmin}, the conditional expected cost of the optimal pair, given $X=x\in[r,r+1]$, is $V_x(t(x))=r^2(Ks^2+o(1))$. For the modified pair, it is the sum of $K(rw-x)^2=r^2\bigl(K(w-1)^2+o(1)\bigr)$ and of
\[
\E\bigl[(rw-h_r(rw+Z))^2\bigr]\le\E\bigl[(3rw+2|Z|+2\sigma)^2\,\mathbf 1_{\{|Z|>\eta r\}}\bigr]=o(1),
\]
where we used Lemma~\ref{lem:h} again. So the contribution of this event to the cost changes by $m_rr^2\bigl(K(w-1)^2-Ks^2+o(1)\bigr)$.

Now consider the complementary event. Here the two pairs lead to the same state $S$, and the estimates differ only if $|Y-rw|\le\eta r$. Hence the contribution of this event to the cost increases at most by $\E\bigl[(S-rw)^2\,\mathbf 1_{\{|Y-rw|\le\eta r\}}\bigr]$, where $S$ and $Y$ are the random variables that belong to the
optimal pair. In the proof of Lemma~\ref{lem:h} we have seen that $\E[(S-y)^2\mid Y=y]\le(2\sigma+|y|)^2$. For $|y-rw|\le\eta r$ it follows that
\[
\E\bigl[(S-rw)^2\mid Y=y\bigr]\le2(2\sigma+|y|)^2+2\eta^2r^2\le D_3r^2
\]
with a constant $D_3$ that does not depend on $r$ and $y$. By \eqref{eq:density}, $\Prob(|Y-rw|\le\eta r)\le\exp\bigl(-\frac12L(w-\eta)^2r^2+o(1)\,r^2\bigr)$, whereas $m_r=\exp\bigl(-\frac12\sigma^{-2}r^2+o(1)\,r^2\bigr)$. Since $L(w-\eta)^2>\sigma^{-2}$, the increase is at most $m_r\,o(1)$.

Altogether, the cost of the modified pair minus the cost of the optimal pair is at most $m_rr^2\bigl(K(w-1)^2-Ks^2+o(1)\bigr)$. This is negative for large $r$, because $|w-1|<s$. So $(u_1,u_2)$ is not optimal. This contradiction proves \eqref{eq:necessary}.

\emph{Step 4: Conclusion.} If $\sigma\le\frac12$, then $k_\sigma=0$, and there is nothing to prove. Let $\sigma>\frac12$. By \eqref{eq:necessary}, $\sigma^{-2}+\alpha^2=1/(\sigma^2L)\ge(1+s)^2$. Since $\alpha=1-s^2$ and
$(1+s)^2-(1-s^2)^2=(1+s)^2\bigl(1-(1-s)^2\bigr)=s(2-s)(1+s)^2$, this means that
\[
\sigma^2s(2-s)(1+s)^2\le1 .
\]
By the definition of $q_\sigma$, it follows that $s\le q_\sigma$. We also obtain
\[
\frac1L=1+\sigma^2(1-s)^2(1+s)^2\le1+\frac{(1-s)^2}{s(2-s)}=\frac{1}{s(2-s)}
\]
and hence $L\ge s(2-s)$. Now \eqref{eq:alphaL} yields
\[
k^2=K=\frac{\alpha L^2}{1-\alpha}=\frac{(1-s^2)L^2}{s^2}\ge(1-s^2)(2-s)^2\ge(1-q_\sigma^2)(2-q_\sigma)^2=k_\sigma^2 ,
\]
because $(1-s^2)(2-s)^2$ is a decreasing function of $s\in(0,1)$.
\end{proof}

\subsection{Critical values generated by jumps}\label{sec:jumps}

A point $p\in\C$ with $F'(p)=0$ is called a \emph{critical point} of the entire function $F$. As defined in Section~\ref{sec:results}, the number $F(p)$ is then a \emph{critical value} of $F$.

If the optimal signal has jumps, the existence of critical values of the function $F$ can be shown by an elementary argument. We present it as an illustration. The results of this subsection are not used in the proofs of the main results.

\begin{lemma}[Equal areas]\label{lem:areas}
Let $c$ be a jump of $t$, and let $a=t(c-)$ and $b=t(c)$. Then
\begin{equation}\label{eq:areas}
F(a)=F(b)=c\qquad\text{and}\qquad\int_a^b\bigl(F(v)-c\bigr)\,dv=0 .
\end{equation}
Moreover, $F$ has critical points $p_1,p_2\in(a,b)$ with $F(p_1)>c$ and $F(p_2)<c$.
\end{lemma}
\begin{proof}
The first statement in \eqref{eq:areas} is contained in \ref{P4}. By \ref{P3}, both $a$ and $b$ minimize the function
$V(v)=K(v-c)^2+R(v)$ over $\R$. Therefore $V(a)=V(b)$. Since $V'(v)=2K(F(v)-c)$, we obtain
\[
0=V(b)-V(a)=2K\int_a^b\bigl(F(v)-c\bigr)\,dv .
\]
The function $F-c$ does not vanish identically on $(a,b)$, since $F$ is analytic and not constant. As its integral is zero, it
attains positive and negative values on $(a,b)$. It vanishes at $a$ and at $b$. Hence its maximum and its minimum over $[a,b]$ are
attained at interior points $p_1$ and $p_2$, and $F'(p_1)=F'(p_2)=0$.
\end{proof}

\begin{figure}[t]
\centering
\begin{tikzpicture}
\begin{axis}[width=0.82\textwidth,height=6.6cm,xmin=-0.9,xmax=7.6,ymin=-68,ymax=66,axis lines=left,
  xlabel={$v$},ylabel={$F(v)$},xtick={0.117,6.452},xticklabels={$a$,$b$},ytick={3.295},yticklabels={$c$},
  label style={font=\small},clip=false]
\addplot[draw=none,fill=blue!18] coordinates {(0.117,3.29)(0.275,7.78)(0.434,12.32)(0.592,16.94)(0.75,21.66)
(0.909,26.45)(1.067,31.27)(1.226,36.05)(1.384,40.65)(1.542,44.90)(1.701,48.56)(1.859,51.36)(2.017,53.01)(2.097,53.31)
(2.176,53.21)(2.334,51.71)(2.492,48.33)(2.651,43.02)(2.809,35.84)(2.968,27.01)(3.126,16.92)(3.284,6.05)
(3.324,3.29)} -- cycle;
\addplot[draw=none,fill=orange!25] coordinates {(3.324,3.29)(3.443,-5.03)(3.601,-15.72)(3.759,-25.46)(3.918,-33.79)
(4.076,-40.34)(4.234,-44.92)(4.393,-47.49)(4.551,-48.14)(4.71,-47.08)(4.868,-44.60)(5.026,-41.01)(5.185,-36.63)
(5.343,-31.74)(5.501,-26.59)(5.66,-21.34)(5.818,-16.14)(5.977,-11.06)(6.135,-6.13)(6.293,-1.35)(6.452,3.29)}
-- cycle;
\addplot[gray,dashed] coordinates {(-0.7,3.295)(7.3,3.295)};
\addplot[black,thick,smooth] coordinates {(-0.6,-17.18)(-0.4,-11.35)(-0.2,-5.64)(0,0)(0.117,3.29)(0.275,7.78)
(0.434,12.32)(0.592,16.94)(0.75,21.66)(0.909,26.45)(1.067,31.27)(1.226,36.05)(1.384,40.65)(1.542,44.90)(1.701,48.56)
(1.859,51.36)(2.017,53.01)(2.097,53.31)(2.176,53.21)(2.334,51.71)(2.492,48.33)(2.651,43.02)(2.809,35.84)(2.968,27.01)
(3.126,16.92)(3.284,6.05)(3.443,-5.03)(3.601,-15.72)(3.759,-25.46)(3.918,-33.79)(4.076,-40.34)(4.234,-44.92)
(4.393,-47.49)(4.551,-48.14)(4.71,-47.08)(4.868,-44.60)(5.026,-41.01)(5.185,-36.63)(5.343,-31.74)(5.501,-26.59)
(5.66,-21.34)(5.818,-16.14)(5.977,-11.06)(6.135,-6.13)(6.293,-1.35)(6.452,3.29)(6.6,7.54)(6.8,13.17)(7,18.75)
(7.2,24.34)};
\addplot[only marks,mark=*,mark size=1.6pt] coordinates {(0.117,3.295)(6.452,3.295)(2.117,53.32)(4.529,-48.16)};
\node[font=\small,anchor=south] at (axis cs:2.117,53.6) {critical value $F(p_1)>c$};
\node[font=\small,anchor=north] at (axis cs:4.529,-48.6) {critical value $F(p_2)<c$};
\end{axis}
\end{tikzpicture}
\caption{The function $F$ near the first positive jump for $k=0.2$, $\sigma=5$ (numerical result). The jump is located at
$c\approx3.295$, and the one-sided limits of $t$ are $a\approx0.117$ and $b\approx6.452$. The two shaded regions have the same area.}
\label{fig:areas}
\end{figure}
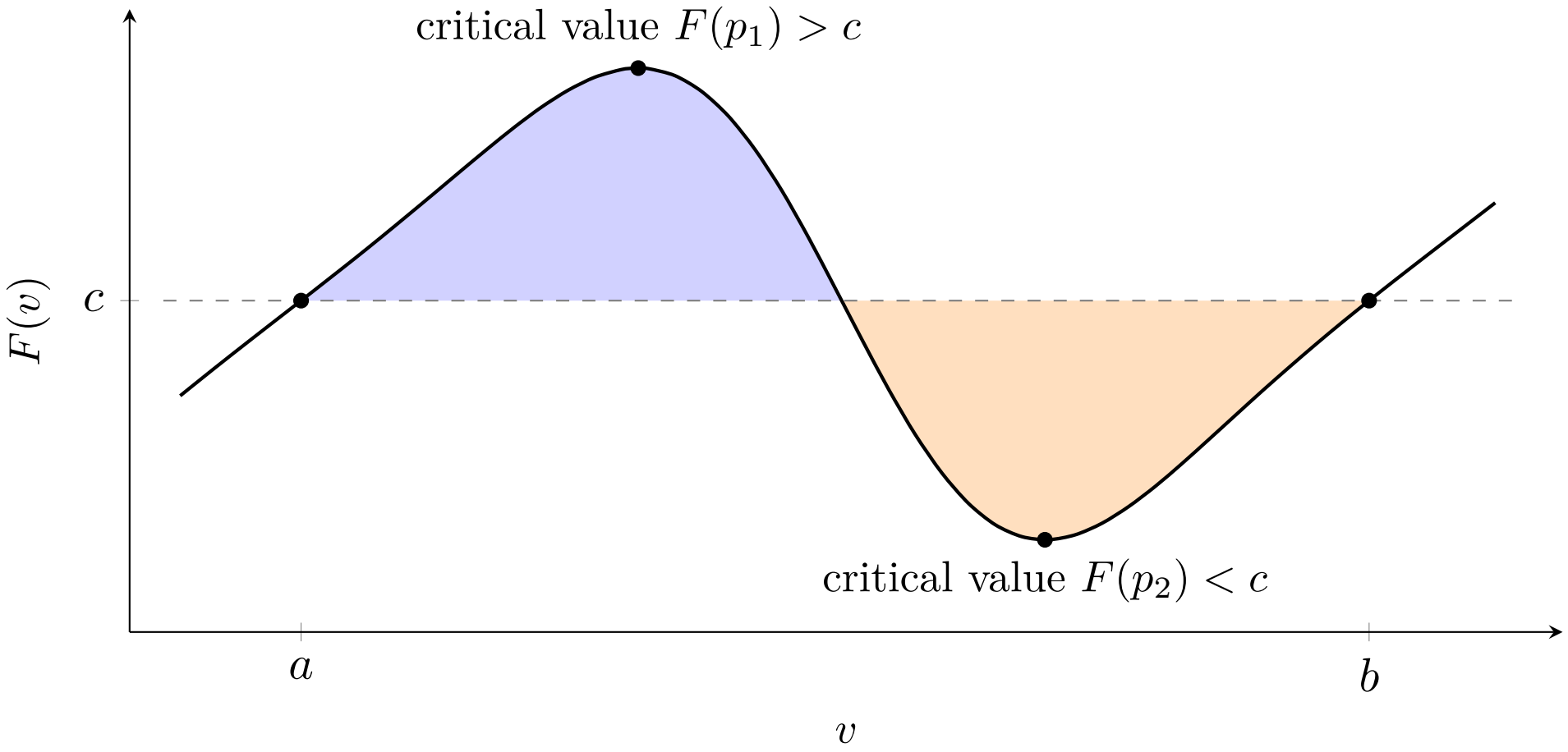

The second equation in \eqref{eq:areas} means that the graph of $F$ encloses regions of equal area above and below the level $c$; see
Figure~\ref{fig:areas}. It is formally the same as Maxwell's equal-area rule for phase transitions in thermodynamics.

\begin{corollary}\label{cor:many}
If $t$ has infinitely many jumps, then $F$ has infinitely many critical values.
\end{corollary}
\begin{proof}
By \ref{P2} there is a sequence of jumps $c_1,c_2,\dots$ with $c_n\to\infty$ or $c_n\to-\infty$. By Lemma~\ref{lem:areas}, $F$ has a
critical value larger than $c_n$ and a critical value smaller than $c_n$ for every $n$. Hence the set of critical values is unbounded.
\end{proof}

The assumption of Corollary~\ref{cor:many} has been verified only for a part of the parameters; see Section~\ref{sec:related}. By a different method we show in Lemma~\ref{lem:affine} that $F$ has infinitely many critical values whenever $t$ is not affine.

\section{Simple functions and monodromy}\label{sec:monodromy}

In this section we define simple functions, introduce the monodromy group of the inverse of an entire function, and state the theorem of
Khovanskii on which our proof is based. At the end of the section, Theorems~\ref{thm:first} and~\ref{thm:entire} are reduced to a statement
on the number of critical values of an entire function.

\subsection{Germs and analytic continuation}\label{sec:germs}

The inverse of a function that is not injective has several branches. The following notions are used to describe such branches precisely.

\begin{definition}[Germ]
Let $x_0\in\C$. Two analytic functions that are defined in neighborhoods of $x_0$ are called equivalent if they coincide in some
neighborhood of $x_0$. The equivalence classes are called \emph{germs} at $x_0$.
\end{definition}

A germ at $x_0$ can be identified with a power series $\sum_{n\ge0}a_n(x-x_0)^n$ with positive radius of convergence. In particular, a germ
has a value and derivatives at $x_0$. A \emph{path} is a continuous map $\gamma:[0,1]\to\C$. It is called \emph{closed} if
$\gamma(0)=\gamma(1)$.

\begin{definition}[Analytic continuation]
Let $\gamma$ be a path, and let $g$ be a germ at $\gamma(0)$. We say that $g$ \emph{can be continued along} $\gamma$ if there are germs
$g_\tau$ at the points $\gamma(\tau)$, $0\le\tau\le1$, with $g_0=g$ and the following property. For every $\tau_0\in[0,1]$ there is an analytic
function, defined in a neighborhood of $\gamma(\tau_0)$, whose germ at $\gamma(\tau)$ is $g_\tau$ for all $\tau$ sufficiently close to $\tau_0$.
The germ $g_1$ is called the \emph{continuation} of $g$ along $\gamma$.
\end{definition}

By the identity theorem for analytic functions, the germs $g_\tau$ are uniquely determined by $g$ and $\gamma$. The set of all germs that are
obtained from $g$ by continuation along all possible paths is called the \emph{multivalued analytic function} generated by $g$, and its
elements are called \emph{branches}.

\begin{example}
Let $g$ be the germ of the real logarithm at $x_0=1$, and let $\gamma(\tau)=e^{2\pi i\tau}$. Then $g_\tau$ has the value $2\pi i\tau$ at
$\gamma(\tau)$. The continuation along the closed path $\gamma$ is therefore $g+2\pi i$, which is a different branch.
\end{example}

\subsection{Simple functions}\label{sec:simple}

\begin{definition}[Simple functions]\label{def:simple}
(a) A \emph{building block} is an analytic function $b:\C\setminus P\to\C$, where $P$ is a closed subset of $\C$ that is finite or countable.

(b) A germ $g$ is called \emph{simple} if there is a finite sequence of germs $g_1,\dots,g_m$ with $g_m=g$ such that every $g_i$ has at least one of
the following properties:
\begin{enumerate}[label=(\roman*),nosep]
\item $g_i$ is the germ of a building block at some point of its domain;
\item $g_i$ is the sum, the difference, the product or the quotient of two earlier germs in the sequence at the same point, where the
denominator of a quotient does not vanish at this point;
\item $g_i=g_j\circ g_l$ with $j,l<i$, where $g_j$ is a germ at the point $g_l(x_0)$ if $g_l$ is a germ at $x_0$;
\item $g_i$ is the derivative of an earlier germ in the sequence, or the derivative of $g_i$ is an earlier germ in the sequence;
\item\label{Sv} there are earlier germs $a_0,\dots,a_n$ in the sequence at the same point as $g_i$, not all equal to zero, such that $a_0g_i^n+a_1g_i^{n-1}+\dots+a_n=0$.
\end{enumerate}

(c) Let $I\subset\R$ be a nonempty open interval. We say that a function $g:I\to\R$ \emph{agrees with a simple function on} $I$ if $g$ is real
analytic on $I$ and there is a point of $I$ at which the germ of $g$ is simple.
\end{definition}

In part (c), the germ of a real analytic function at a point is the germ of its analytic extension to a complex neighborhood of this point. Since
simplicity is required only at one point of $I$, the class of admitted functions is as large as possible.

\begin{example}\label{ex:simple}
(a) The function $\sqrt{1+x^2}=\exp(\frac12\log(1+x^2))$ is simple. A sequence as in part (b) of the definition for its germ at $0$ consists of the germs of the following functions: $g_1(x)=1+x^2$ at $0$, $g_2(x)=1/x$ at $1$, $g_3(x)=\log x$ at $1$, $g_4=g_3\circ g_1$ at $0$,
the constant $g_5=\frac12$ at $0$, $g_6=g_5g_4$ at $0$, $g_7(x)=e^x$ at $0$, and $g_8=g_7\circ g_6$ at $0$. Here $g_1$, $g_2$, $g_5$ and $g_7$ are germs of building blocks, and the derivative of $g_3$ is $g_2$.

(b) Let $g$ be the germ at $0$ of the real function that satisfies $g(x)^5+g(x)=x$. This germ is simple by property~\ref{Sv}, since it satisfies the equation $a_0g^5+a_1g^4+\dots+a_5=0$ with the constants
$a_0=a_4=1$ and $a_1=a_2=a_3=0$ and with $a_5(x)=-x$.

(c) In the same way one sees that the functions listed in Section~\ref{sec:results} are simple.
\end{example}

In the terminology of \cite{Khovanskii1995}, simple functions are the functions that can be represented by generalized quadratures and compositions via
single-valued functions with at most countably many singular points. A \emph{quadrature} is the computation of an antiderivative, and the word \emph{generalized} indicates that solutions of polynomial equations are admitted.

\subsection{\texorpdfstring{Continuation of the solutions of $F(v)=x$}{Continuation of the solutions of F(v)=x}}\label{sec:follow}

Let $F$ be a nonconstant entire function. We study the solutions $v$ of the equation $F(v)=x$ as functions of the complex parameter $x$.

\begin{remark}[Relation to the root locus]
The situation is familiar from the root locus method. Let $L$ be a rational loop transfer function. For a gain $x\ne0$, the closed-loop poles satisfy
$1+xL(v)=0$, that is, $F(v)=x$ with $F=-1/L$. The branches of the root locus describe the motion of the solutions when $x$ varies on the positive real
axis. Two branches can meet only at a breakaway or break-in point, where $F'(v)=0$. In the present section, $x$ is allowed to move along arbitrary paths in the
complex plane, and we are interested in the permutation of the solutions that results when $x$ returns to its initial position.
\end{remark}

\begin{definition}[Asymptotic value]\label{def:asymptotic}
A number $a\in\C$ is called a \emph{finite asymptotic value} of $F$ if there is a continuous curve $\beta:[0,1)\to\C$ with $|\beta(\tau)|\to\infty$ and
$F(\beta(\tau))\to a$ as $\tau\to1$. We denote by $A$ the set of all critical values and all finite asymptotic values of $F$.
\end{definition}

For example, $0$ is a finite asymptotic value of $F(v)=e^v$, because $e^v\to0$ as $v\to-\infty$ along the real axis. Polynomials of positive degree have no
finite asymptotic values. The set $A$ contains all values of $x$ near which the solutions of $F(v)=x$ cannot be followed individually. At a critical value two
or more solutions coincide, and near an asymptotic value a solution may tend to infinity.

The set of critical values is finite or countable, because the zeros of $F'$ are isolated. \emph{In the rest of this subsection and in Section~\ref{sec:solvable} we
assume that the set $A$ is finite or countable.} In the situation of Theorem~\ref{thm:entire} this assumption is satisfied; see Theorem~\ref{thm:khovanskii}.

\begin{lemma}\label{lem:countable}
Let $D\subset\C$ be open and connected, and let $P\subset\C$ be finite or countable. Let $\gamma$ be a path in $D$ whose initial and end point do not belong to $P$, and let $\varepsilon>0$. Then there is a path $\gamma'$ in $D\setminus P$ with the same initial point and
the same end point such that $|\gamma'(\tau)-\gamma(\tau)|<\varepsilon$ for all $\tau\in[0,1]$. In particular, any two points of $D\setminus P$ can be joined by a path in $D\setminus P$.
\end{lemma}
\begin{proof}
Two distinct points in an open disc can be joined by uncountably many circular arcs in this disc which have pairwise only the end points in
common. If the two points do not belong to $P$, then at most countably many of these arcs meet $P$. So the two points can be joined by an arc that does not meet $P$. In the general case, we divide $[0,1]$ into finitely many intervals which are mapped by $\gamma$ into discs in $D$ with radius less than
$\varepsilon/2$, choose points outside $P$ in the intersections of consecutive discs, and join consecutive points in the corresponding discs.
\end{proof}

\begin{lemma}[Lifting of paths]\label{lem:follow}
Let $\gamma$ be a path in $\C\setminus A$, and let $v_0\in\C$ satisfy $F(v_0)=\gamma(0)$. Then there is a unique path $\tilde\gamma$ in $\C$ with
$\tilde\gamma(0)=v_0$ and $F(\tilde\gamma(\tau))=\gamma(\tau)$ for all $\tau\in[0,1]$.
\end{lemma}

The path $\tilde\gamma$ is called the \emph{lift} of $\gamma$ with initial point $v_0$. It describes the motion of the solution $v$ of $F(v)=x$ when $x$ moves along
$\gamma$. Equivalently, the local inverse of $F$ with value $v_0$ at $\gamma(0)$ can be continued along $\gamma$, and the continuation has the value
$\tilde\gamma(\tau)$ at $\gamma(\tau)$.

\begin{proof}
No point $\gamma(\tau)$ is a critical value. Hence $F$ is locally invertible at every solution of $F(v)=\gamma(\tau)$. This implies uniqueness, and it shows that the
set of all $\tau^*$ for which a lift exists on $[0,\tau^*]$ is open in $[0,1]$. Suppose that a lift $\tilde\gamma$ exists on $[0,\tau^*)$ but not on $[0,\tau^*]$.

First assume that there is a sequence $\tau_n\to\tau^*$ for which $\tilde\gamma(\tau_n)$ converges to a point $p\in\C$. Then $F(p)=\gamma(\tau^*)$, and $F$ has an analytic inverse $g$ from a disc around $\gamma(\tau^*)$ to a neighborhood of $p$. For large $n$, the path
$\tau\mapsto g(\gamma(\tau))$ is a lift of $\gamma$ on $[\tau_n,\tau^*]$ with initial point $\tilde\gamma(\tau_n)$. So $\tilde\gamma$ can be extended to $[0,\tau^*]$, which contradicts the assumption.

If there is no such sequence, then $\tilde\gamma(\tau)\to\infty$ as $\tau\to\tau^*$. Then $\gamma(\tau^*)$ is a finite asymptotic value of $F$. This contradicts the assumption that $\gamma$ avoids $A$.
\end{proof}

Now fix a value $x_0\notin A$ of $F$, and let $\Omega=\{\omega\in\C:F(\omega)=x_0\}$ be the set of all solutions for the right-hand side $x_0$. Let $\gamma$ be a closed
path in $\C\setminus A$ with initial and end point $x_0$. For $\omega\in\Omega$ let $\gamma\cdot\omega$ be the end point of the lift of $\gamma$ with initial point
$\omega$. This is again an element of $\Omega$. The reversed path yields the inverse map, so that $\omega\mapsto\gamma\cdot\omega$ is a permutation of $\Omega$. If two
closed paths are traversed one after the other, the corresponding permutations are composed. Hence the permutations obtained from all closed paths of this kind form a
group.

\begin{definition}[Monodromy group]
The group $\Gamma$ of all permutations $\omega\mapsto\gamma\cdot\omega$ of $\Omega$, where $\gamma$ is a closed path in $\C\setminus A$ with initial and end point $x_0$, is
called the \emph{monodromy group} of $F^{-1}$.
\end{definition}

A different choice of $x_0$ leads to an isomorphic group, that is, to a group with the same structure; see Section~\ref{sec:groups}. A group of permutations of a set is called \emph{transitive} if, for any two elements $\omega,\omega'$ of the set,
it contains a permutation that maps $\omega$ to $\omega'$. The \emph{stabilizer} of $\omega\in\Omega$ in $\Gamma$ is the subgroup
\[
\Gamma_\omega=\{g\in\Gamma:g(\omega)=\omega\} .
\]

\begin{lemma}\label{lem:transitive}
The monodromy group $\Gamma$ is transitive on $\Omega$.
\end{lemma}
\begin{proof}
Let $\omega,\omega'\in\Omega$. The set $F^{-1}(A)$ is finite or countable. By Lemma~\ref{lem:countable}, there is a path $\beta$ from $\omega$ to $\omega'$ in
$\C\setminus F^{-1}(A)$. Then $\gamma=F\circ\beta$ is a closed path in $\C\setminus A$, its lift with initial point $\omega$ is $\beta$, and
$\gamma\cdot\omega=\omega'$.
\end{proof}

If $\omega'=g(\omega)$ with $g\in\Gamma$, then $\Gamma_{\omega'}=g\Gamma_\omega g^{-1}$. By Lemma~\ref{lem:transitive}, the stabilizers of any two elements of $\Omega$ are related in this way.

\begin{example}[Square root and logarithm]\label{ex:sqrt}
For $F(v)=v^2$ we have $A=\{0\}$. If $x$ moves once around $0$, the two solutions $\pm\sqrt{x}$ are interchanged, and $\Gamma$ has two elements. For $F(v)=e^v$ we also have
$A=\{0\}$. If $x$ moves once around $0$, every solution $v$ is moved to $v+2\pi i$. Hence $\Gamma$ is isomorphic to the additive group $\Z$.
\end{example}

\begin{figure}[htb]
\centering
\begin{tikzpicture}[every node/.style={font=\small},>={Stealth[length=2mm]},
  pt/.style={circle,fill=black,inner sep=1.3pt},cv/.style={circle,draw=black,fill=white,inner sep=1.5pt}]
\begin{scope}
\draw[gray!60] (-2.5,0)--(2.5,0);
\draw[blue!75!black,thick] (0,0)--(1.05,0) (1.55,0) circle (0.5);
\draw[orange!85!black,thick] (0,0)--(-1.05,0) (-1.55,0) circle (0.5);
\draw[blue!75!black,thick,->] (1.55,0.5)--(1.45,0.5);
\draw[orange!85!black,thick,->] (-1.55,0.5)--(-1.65,0.5);
\node[cv] at (1.55,0) {}; \node[cv] at (-1.55,0) {}; \node[pt] at (0,0) {};
\node[below=2pt] at (0,0) {$x_0$}; \node[below=14pt] at (1.55,0) {$1$}; \node[below=14pt] at (-1.55,0) {$-1$};
\node at (0,-1.6) {(a) the $x$-plane};
\end{scope}
\begin{scope}[shift={(7.4,0)}]
\draw[gray!60] (-3.9,0)--(3.9,0);
\foreach \p/\n in {-3/{$-2\pi+v_0$},-1/{$-v_0$},1/{$v_0$},3/{$2\pi-v_0$}} {\node[pt] at (\p,0) {}; \node at (\p,-0.85) {\n};}
\draw[blue!75!black,thick,->] (-0.93,0.09) to[bend left=50] (0.93,0.09);
\draw[blue!75!black,thick,->] (0.93,-0.09) to[bend left=50] (-0.93,-0.09);
\draw[orange!85!black,thick,->] (1.07,0.09) to[bend left=50] (2.93,0.09);
\draw[orange!85!black,thick,->] (2.93,-0.09) to[bend left=50] (1.07,-0.09);
\draw[orange!85!black,thick,->] (-2.93,0.09) to[bend left=50] (-1.07,0.09);
\draw[orange!85!black,thick,->] (-1.07,-0.09) to[bend left=50] (-2.93,-0.09);
\node at (0,-1.6) {(b) the $v$-plane};
\end{scope}
\end{tikzpicture}
\caption{Monodromy of the inverse cosine (schematic). If $x$ moves along the closed path on the right in (a), which encircles the critical value $1$, the solutions of $\cos v=x$
move along the blue arrows in (b). If $x$ moves along the closed path on the left, which encircles the critical value $-1$, they move along the orange arrows.}
\label{fig:cos}
\end{figure}
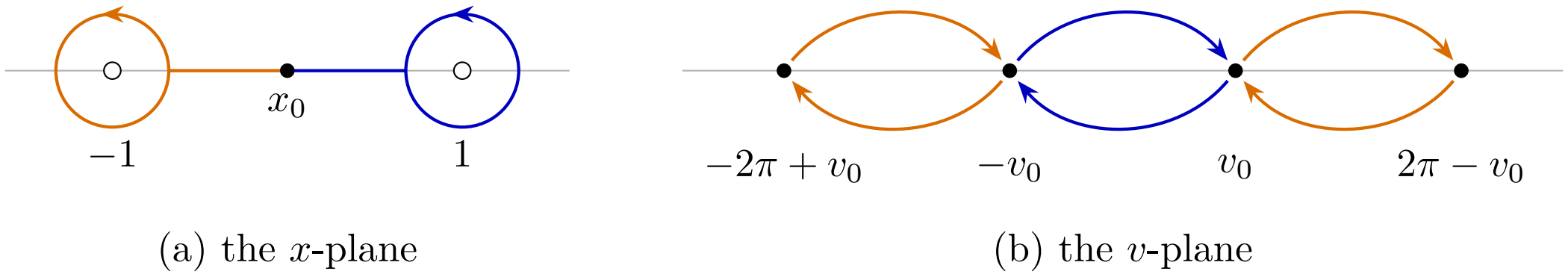

\begin{example}[Inverse cosine]\label{ex:cos}
For $F(v)=\cos v$ we have $A=\{1,-1\}$. Let $x_0=\cos v_0$ with $0<v_0<\pi$. The elements of $\Omega$ are the real numbers
\[
\dots,\ -v_0,\ v_0,\ 2\pi-v_0,\ 2\pi+v_0,\ 4\pi-v_0,\ \dots .
\]
If $x$ moves from $x_0$ along the real axis towards $1$, then once around $1$ on a small circle and back to $x_0$, neighboring solutions are interchanged in pairs:
$-v_0\leftrightarrow v_0$, $2\pi-v_0\leftrightarrow2\pi+v_0$, and so on. The analogous path around $-1$ interchanges the other pairs of neighbors:
$v_0\leftrightarrow2\pi-v_0$, $2\pi+v_0\leftrightarrow4\pi-v_0$, and so on; see Figure~\ref{fig:cos}. These two permutations generate $\Gamma$, that is, every element of $\Gamma$ is a composition of finitely many of these permutations and their inverses. Their composition moves the
solutions $\pm v_0+2\pi n$ with one sign by $2\pi$ and those with the other sign by $-2\pi$. In particular, $\Gamma$ is not commutative.
\end{example}

\subsection{Solvable groups and almost solvable pairs}\label{sec:groups}

We recall some notions from group theory. Let $G$ be a group with neutral element $1$. The \emph{commutator} of $g,h\in G$ is the element
$ghg^{-1}h^{-1}$. It is equal to $1$ if and only if $gh=hg$. The group is called \emph{abelian} if $gh=hg$ for all $g,h\in G$. The subgroup \emph{generated} by a subset of $G$ consists of all finite products of elements of this subset and their inverses. The elements
$hgh^{-1}$ with $h\in G$ are called the \emph{conjugates} of $g$. A subgroup $N$ of
$G$ is called \emph{normal} if it contains all conjugates of its elements. In this case the cosets $gN=\{gn:n\in N\}$ form a group with the product $(gN)(hN)=ghN$. This group is
called the \emph{quotient} of $G$ by $N$ and is denoted by $G/N$.

A \emph{homomorphism} from $G$ to a group $G'$ is a map $f:G\to G'$ with $f(gh)=f(g)f(h)$ for all $g,h\in G$. Its \emph{kernel} is the normal subgroup of all $g\in G$ with $f(g)=1$. The homomorphism is called trivial if its kernel is equal to $G$. Two groups are called \emph{isomorphic} if there
is a bijective homomorphism from one to the other. For example, the image $f(G)$ is isomorphic to the quotient of $G$ by the kernel of $f$. A group $G$ \emph{acts} on a set $O$ if a homomorphism from $G$ to the group of all permutations of $O$ is given. The image of $o\in O$ under the permutation assigned to
$g\in G$ is then denoted by $g(o)$. Different elements of $G$ may be assigned the same permutation.

\begin{definition}[Solvable group]
Let $G^{(0)}=G$, and for $i\ge1$ let $G^{(i)}$ be the subgroup of $G^{(i-1)}$ that consists of all finite products of commutators of elements of
$G^{(i-1)}$. The sequence $G^{(0)}\supset G^{(1)}\supset G^{(2)}\supset\dots$ is called the \emph{derived series} of $G$. The group $G$ is called
\emph{solvable} if $G^{(\ell)}=\{1\}$ for some $\ell\ge0$. The smallest $\ell$ with this property is called the \emph{derived length} of $G$.
\end{definition}

Every $G^{(i)}$ is a normal subgroup of $G$, and every quotient $G^{(i-1)}/G^{(i)}$ is abelian. In this sense, a solvable group is composed of
finitely many abelian groups. Subgroups and quotients of solvable groups are solvable.

\begin{example}\label{ex:solvable}
(a) The groups in Example~\ref{ex:sqrt} are abelian, and their derived length is $1$. (b) Let $\Gamma$ be the monodromy group in
Example~\ref{ex:cos}, and let $g_0$ be the composition of the two generating permutations. One verifies that all commutators of elements of $\Gamma$ are
powers of $g_0^2$. In particular, the commutators commute with each other, and the derived length of $\Gamma$ is $2$. (c) The group $\Sym(n)$ of all permutations of
$n$ objects is solvable if and only if $n\le4$. This is the reason why the solutions of general polynomial equations of degree five or more cannot be expressed
by radicals.
\end{example}

\begin{remark}[Analogy with switched linear systems]
Solvable Lie algebras are defined in the same way, with Lie brackets in place of commutators. They are known in control theory from the stability analysis of switched
linear systems. If the Lie algebra generated by a finite family of Hurwitz matrices is solvable, then the corresponding switched system is exponentially
stable for arbitrary switching, because the matrices can be transformed simultaneously to triangular form \cite{Liberzon1999}. In both situations, solvability is
a weak form of commutativity which permits a reduction to finitely many simpler problems.
\end{remark}

If solutions of polynomial equations are admitted, finite groups occur which need not be solvable; see Example~\ref{ex:solvable}(c). The following notion of Khovanskii takes this into account; see
\cite[Section~9]{Khovanskii2019}. It refers to a group together with a subgroup. In our application, these are the monodromy group $\Gamma$ and the stabilizer $\Gamma_\omega$.

\begin{definition}[Almost solvable pair]\label{def:pair}
Let $U$ be a subgroup of a group $G$. The pair $(G,U)$ is called \emph{almost solvable} if there is a finite chain of subgroups
\begin{equation}\label{eq:tower}
G=K_0\supset K_1\supset\dots\supset K_m\qquad\text{with}\qquad K_m\subset U
\end{equation}
such that, for $i=1,\dots,m$, the group $K_i$ is a normal subgroup of $K_{i-1}$ and the quotient $K_{i-1}/K_i$ is abelian or finite.
\end{definition}

Here and below, the notation $\supset$ includes the case that two consecutive groups are equal, and the group $\{1\}$ is regarded as an abelian group. If $G$ is solvable or finite, then the pair $(G,U)$ is almost solvable for every subgroup $U$. For a solvable group one can take $K_i=G^{(i)}$, and for a finite group the chain $G\supset\{1\}$. The groups $K_2,\dots,K_m$ need not be normal subgroups of
$G$. If the pair $(\Gamma,\Gamma_\omega)$ is almost solvable for one $\omega\in\Omega$, then it is almost solvable for every $\omega\in\Omega$, because the stabilizers are related by $\Gamma_{g(\omega)}=g\Gamma_\omega g^{-1}$.

\begin{example}\label{ex:wreath}
Let $F(v)=e^{v^5+v}$ and $x_0=e^{z_0}$. The set $\Omega$ is the union of the sets $\Omega_n=\{v\in\C:v^5+v=z_0+2\pi in\}$ with $n\in\Z$. If $x$ moves along a closed path which runs $a$ times around $0$, then $\log x$ is increased by $2\pi ia$, and each set
$\Omega_n$ is mapped to $\Omega_{n+a}$. Let $K_1$ be the subgroup of all elements of $\Gamma$ which map each of the sets $\Omega_n$ to itself. This is a normal subgroup of $\Gamma$, and $\Gamma/K_1$ is isomorphic to $\Z$. Let $K_2$ be the subgroup of all elements of $K_1$ which
fix the five elements of $\Omega_0$. This is a normal subgroup of $K_1$, and $K_1/K_2$ is isomorphic to a subgroup of $\Sym(5)$. For $\omega\in\Omega_0$ we have $K_2\subset\Gamma_\omega$. Hence the pair $(\Gamma,\Gamma_\omega)$ is almost solvable.

In this example there is no chain as in \eqref{eq:tower} which ends with the trivial group. To see this, let $\mathrm{Alt}(\Omega_n)$ be the group of all permutations of $\Omega$ which act on $\Omega_n$ as an even permutation and fix all other elements of $\Omega$. This group is contained in $\Gamma$ for every $n$.
Indeed, the four critical values of $v^5+v$ have the absolute value $\frac45\,5^{-1/4}<1$. So no two of them differ by a nonzero multiple of $2\pi i$, and a small circle around a critical value of $F$ corresponds to a circle around a critical value of $v^5+v$ for only one branch of $\log x$. A path that runs from $x_0$ to such a
circle, once around it and back therefore interchanges two elements of one of the sets $\Omega_n$ and fixes all other elements of $\Omega$. For every $n$, the interchanges in $\Omega_n$ obtained in this way generate all permutations of $\Omega_n$; see Example~\ref{ex:quintic}. The group $\mathrm{Alt}(\Omega_n)$ is not abelian, and it is well known that $\{1\}$ and the whole group are its only normal subgroups. Suppose that $K_{i-1}$ contains $\mathrm{Alt}(\Omega_n)$ for all but finitely many $n$. For each of these $n$,
the image of $\mathrm{Alt}(\Omega_n)$ in $K_{i-1}/K_i$ is either trivial or isomorphic to $\mathrm{Alt}(\Omega_n)$. If the quotient is abelian, the second case is impossible. If the quotient is finite, the second case occurs only for finitely many $n$, because the nonabelian images for different $n$ commute with each other and are therefore different subgroups. So $K_i$ also contains
$\mathrm{Alt}(\Omega_n)$ for all but finitely many $n$, and $K_m$ is not trivial. For this reason, the definition refers to the pair $(\Gamma,\Gamma_\omega)$ and not only to the group $\Gamma$.
\end{example}

\subsection{Khovanskii's theorem}\label{sec:khovanskii}

The following theorem connects simple functions with the notions of the preceding section. It corresponds to the classical theorem of Galois. This theorem states that a polynomial equation can be solved by radicals, that is, by arithmetic operations and roots, if and only if a certain group of permutations of its solutions, the \emph{Galois group}, is solvable. Here the
monodromy group takes the place of the Galois group. An analytic function on a connected open subset of $\C$ is called simple if its germ at some point of this set is simple.

\begin{theorem}[Khovanskii]\label{thm:khovanskii}
Let $F$ be a nonconstant entire function. If some local inverse of $F$ is simple, then the set $A$ of critical values and finite asymptotic values of $F$ is finite or
countable, and the pair $(\Gamma,\Gamma_\omega)$ that consists of the monodromy group $\Gamma$ of $F^{-1}$ and the stabilizer of an element $\omega\in\Omega$ is almost solvable.
\end{theorem}

This theorem is a special case of the results in \cite[Sections~2.2 and~5.2]{Khovanskii1995}, which are formulated for a larger class of multivalued functions. For the convenience of the reader, a self-contained proof of the special case is given in
Appendix~\ref{app:khovanskii}. The idea is as follows. Consider the sequence of germs $g_1,\dots,g_m$ in Definition~\ref{def:simple}. Building blocks are single-valued. Hence their continuation along a closed path leads back to
the initial germ. If $g_i$ is obtained from earlier germs by an arithmetic operation or a differentiation, then the continuation of $g_i$ along a closed path is
determined by the continuations of the earlier germs. An integration can create new branches. However, two antiderivatives of the same germ differ by a constant, and additions of
constants commute. Therefore an integration adds at most one abelian quotient to the chain \eqref{eq:tower}. A polynomial equation of degree $n$ has at most $n$ solutions. Therefore it adds at most one finite quotient. For a composition $g_j\circ g_l$, the chains for $g_j$ and $g_l$ can be
combined. Since the sequence is finite, a finite chain is sufficient for $g_m$.

\begin{example}[An equation of degree five]\label{ex:quintic}
Let $F(v)=v^5+v$. The critical points of $F$ are the four solutions of $5v^4=-1$, and the critical values $\frac45v$ at these points are pairwise different. A closed path around one of
the critical values therefore interchanges two of the five solutions of $F(v)=x_0$ and fixes the other three. These interchanges
generate $\Gamma$. A transitive group of permutations of $n$ objects which is generated by interchanges of two objects contains all $n!$ permutations. Hence $\Gamma=\Sym(5)$. This group is not solvable. Since it is finite, the pair $(\Gamma,\Gamma_\omega)$ is almost solvable. This is in accordance
with Theorem~\ref{thm:khovanskii}, because the local inverses of $F$ are simple by property~\ref{Sv} of Definition~\ref{def:simple}. They cannot be obtained without this property; see Remark~\ref{rem:explicit}.
\end{example}

The following lemma is used to show that a function is not simple.

\begin{lemma}\label{lem:notalmost}
Let $\Gamma$ be a group of permutations of a set $\Omega$, and let $\omega\in\Omega$. Suppose that there are arbitrarily large finite sets $E\subset\Omega$ with $\omega\in E$ such that every even permutation of $E$ is the restriction of an element of $\Gamma$. Then the pair
$(\Gamma,\Gamma_\omega)$ is not almost solvable.
\end{lemma}
\begin{proof}
Suppose that there is a chain $\Gamma=K_0\supset\dots\supset K_m$ as in \eqref{eq:tower} with $K_m\subset\Gamma_\omega$. We choose a set $E$ as in the assumption which has at least five elements and is so large that the group $\mathrm{Alt}(E)$ of all even permutations of $E$ has more elements than each of the finite quotients
$K_{i-1}/K_i$. For $0\le i\le m$ let $\widehat K_i$ be the
group of all permutations of $E$ which are restrictions of elements $g\in K_i$ with $g(E)=E$. Then $\widehat K_i$ is a normal subgroup of $\widehat K_{i-1}$, and the quotient $\widehat K_{i-1}/\widehat K_i$ is abelian or has fewer elements than $\mathrm{Alt}(E)$. It is well known that $\mathrm{Alt}(E)$ is not abelian and that its only
normal subgroups are $\{1\}$ and the whole group, because $E$ has at least five elements. So a homomorphism from $\mathrm{Alt}(E)$ to another group is injective or trivial. A homomorphism to $\widehat K_{i-1}/\widehat K_i$ is not injective, and hence it is trivial. So $\mathrm{Alt}(E)\subset\widehat K_{i-1}$ implies $\mathrm{Alt}(E)\subset\widehat K_i$. By assumption,
$\mathrm{Alt}(E)\subset\widehat K_0$, and by induction we obtain $\mathrm{Alt}(E)\subset\widehat K_m$. This is a contradiction, because the elements of $K_m$ fix $\omega$.
\end{proof}

\begin{example}[Lambert function]\label{ex:lambert}
Let $F(v)=ve^v$. The local inverses of $F$ are the branches $W_n$, $n\in\Z$, of the Lambert function \cite{Corless1996}. The only critical value is $F(-1)=-1/e$, and the only finite
asymptotic value is $0$. Let $-1/e<x_0<0$. The closed path that runs from $x_0$ along the real axis to a small circle around $-1/e$, once around this circle and back to $x_0$ interchanges
$W_0$ and $W_{-1}$ and fixes all other branches. The circle $|x|=|x_0|$, traversed counterclockwise, fixes $W_0$ and shifts the other branches according to
\[
\cdots\to W_{-2}\to W_{-1}\to W_1\to W_2\to\cdots .
\]
Hence $\Gamma$ contains the interchange of $W_0$ and $W_n$ for every $n\ne0$. These interchanges generate all permutations of finitely many branches. By Lemma~\ref{lem:notalmost}, the pair
$(\Gamma,\Gamma_\omega)$ is not almost solvable. By Theorem~\ref{thm:khovanskii}, the Lambert function is not simple. Since $F$ has only one critical value, this
example also shows that the converse of Theorem~\ref{thm:entire} is false.
\end{example}

\subsection{Entire functions with a simple local inverse}\label{sec:mainproofs}

In Section~\ref{sec:solvable} we prove the following theorem. It is the main technical result of this paper.

\begin{theorem}[Number of critical values]\label{thm:count}
Let $F$ be a nonconstant entire function for which the set $A$ is finite or countable, and let $\Gamma$ be the monodromy group of $F^{-1}$.
\begin{enumerate}[label=\textup{(\alph*)},nosep]
\item\label{Ca} If $\Gamma$ is solvable with derived length $\ell$, then $F$ has at most $4\ell$ critical values.
\item\label{Cb} If the pair $(\Gamma,\Gamma_\omega)$ is almost solvable for some $\omega\in\Omega$, then $F$ has only finitely many critical values.
\end{enumerate}
\end{theorem}

Theorem~\ref{thm:entire} is a consequence of this theorem.

\begin{proof}[Proof of Theorem~\ref{thm:entire}]
If some local inverse of $F$ is simple, then $A$ is finite or countable and the pair $(\Gamma,\Gamma_\omega)$ is almost solvable by Theorem~\ref{thm:khovanskii}. By Theorem~\ref{thm:count}\ref{Cb}, $F$ has only finitely many critical values.
\end{proof}

\begin{example}[Kepler's equation]\label{ex:kepler}
Let $F(v)=v-\varepsilon\sin v$ with $\varepsilon\ne0$. The critical points of $F$ are the numbers $\pm\theta+2\pi n$ with $n\in\Z$, where $\theta\in\C$ is a solution of $\cos\theta=1/\varepsilon$.
The critical values $\pm(\theta-\varepsilon\sin\theta)+2\pi n$ form an infinite set. By Theorem~\ref{thm:entire}, the solution $v$ of Kepler's equation is not a simple function of $x$. For
elementary functions, this is Liouville's theorem \cite[p.~539]{Liouville1838}. The class of simple functions is larger, because it contains, for example, all entire functions and is closed under integration.
\end{example}

\subsection{Entire functions with finitely many critical values}\label{sec:growth}

By Theorem~\ref{thm:entire}, an entire function with infinitely many critical values has no simple local inverse. For the function $F$ in \eqref{eq:F}, the critical values are not known explicitly. In this subsection we show that the
existence of infinitely many critical values follows from estimates of the growth of $F$. An entire function $F$ is said to be of \emph{finite order} if there are constants $C,\rho>0$ with $|F(v)|\le C\,e^{|v|^\rho}$ for all $v\in\C$.

\begin{proposition}\label{prop:growth}
Let $F$ be an entire function of finite order that is real-valued and unbounded on the half-line $(0,\infty)$. Suppose that there are constants $C,m>0$ with $|F(v)|\le C(1+v^m)$ for all $v>0$. If $F$ has only finitely many critical values, then $F$ is a polynomial.
\end{proposition}

A typical function to which the proposition applies is $v-\varepsilon\sin v$ with real $\varepsilon\ne0$. It is not a polynomial, and hence it has infinitely many critical values. The following examples show that none of the assumptions on the growth of $F$ can be omitted.
\begin{itemize}[nosep]
\item The function $e^v$ has no critical values. It grows faster than every polynomial on $(0,\infty)$.
\item The entire function $\cos\sqrt v=\sum_{n\ge0}(-1)^nv^n/(2n)!$ has only the critical values $1$ and $-1$. It is bounded on $(0,\infty)$.
\item The function $F(v)=\int_0^v\exp(-e^{-\xi})\,d\xi$ has no critical points, because its derivative has no zeros. It is unbounded on $(0,\infty)$, and $0<F(v)<v$ for all $v>0$. It is not of finite order.
\end{itemize}
The assumption that $F$ is real-valued on $(0,\infty)$ is needed as well. The function $F(v)=ve^{iv}$ is of finite order and satisfies $|F(v)|=v$ for $v>0$, and its only critical value is $i/e$.

We need two classical theorems of complex analysis. The first one is the \emph{Denjoy--Carleman--Ahlfors theorem}: an entire function of finite order has only finitely many finite asymptotic values \cite{Ahlfors1930}; see also \cite[Section~V.1]{GarnettMarshall2005}. The
second one concerns \emph{univalent} functions, that is, injective analytic functions. If $f$ is univalent on the unit disc $\{z\in\C:|z|<1\}$, then
\begin{equation}\label{eq:univalent}
|f(z)-f(0)|\le|f'(0)|\,\frac{|z|}{(1-|z|)^2}\qquad\text{for }|z|<1 .
\end{equation}
This is the \emph{growth theorem} for univalent functions \cite[Chapter~2]{Duren1983}.

The idea of the proof is as follows. If $F$ has only finitely many critical values, then the set $A$ is bounded. We consider the branch $v=F^{-1}(w)$ that is real and positive for large real $w$. It can be continued along all paths in the set of all complex $w$ with sufficiently large absolute value. After the substitution $w=e^u$, it becomes a
single-valued analytic function $H(u)$ on a half-plane. If $H$ is univalent, then \eqref{eq:univalent} shows that $H(u)$ grows at most like $u^2$. Consequently, $F(v)$ grows at least like $e^{c\sqrt v}$ with some $c>0$ as $v\to\infty$ on the real axis, which contradicts the assumption. If $H$ is not univalent, then it is periodic, and we show
that $F$ is a polynomial.

The substitution $w=e^u$ is known as the \emph{logarithmic change of variable}. It was used systematically by Eremenko and Lyubich \cite[Section~2]{EremenkoLyubich1992} for entire functions whose critical values and finite asymptotic values form a bounded set. Proposition~\ref{prop:growth} can also be derived from their results; the sharp
form of the required estimate is due to Rempe \cite{Rempe2021}. For the function $F$ of Witsenhausen's problem, Ganz \cite[Section~13.6]{Ganz2026} used the argument described above under the assumption that some local inverse of $F$ can be continued along all paths that avoid a given finite set. We include a complete proof.

\begin{proof}[Proof of Proposition~\ref{prop:growth}]
Suppose that $F$ has only finitely many critical values. By the Denjoy--Carleman--Ahlfors theorem, the set $A$ of critical values and finite asymptotic values of $F$ is finite. We may assume that $F$ is not bounded from above on $(0,\infty)$, since otherwise we can replace $F$ by $-F$. We choose a number $D>1$ with $D>|F(0)|$ and with
$|w|<D$ for all $w\in A$.

\emph{Step 1: A real branch of $F^{-1}$.} Let $v_1>0$ be a point with $F(v_1)>D$, and let $(a,b)$ be the largest open interval in $(0,\infty)$ that contains $v_1$ and on which $F>D$. Since $F(0)<D$, we have $a>0$ and $F(a)=D$. If $b$ were finite, then $F(b)=D$, and $F$ would attain its maximum over $[a,b]$ at a point of $(a,b)$. This
point would be a critical point with a critical value larger than $D$, in contradiction to the choice of $D$. Hence $b=\infty$. For the same reason, $F'$ has no zeros on $(a,\infty)$. So $F$ is strictly increasing on $(a,\infty)$, and it maps this interval onto $(D,\infty)$, because it is not bounded from above.

\emph{Step 2: Continuation to a half-plane.} Let $U=\{u\in\C:\operatorname{Re}u>\log D\}$. For real $u>\log D$ let $H(u)\in(a,\infty)$ be the solution of $F(H(u))=e^u$. By Step~1, $H$ is well defined and real analytic. Let $\gamma$ be a path in $U$ whose initial point $u_0$ is real. The path $\tau\mapsto e^{\gamma(\tau)}$ lies in the
set $\{w\in\C:|w|>D\}$, which contains no element of $A$. By Lemma~\ref{lem:follow}, it has a lift with initial point $H(u_0)$. Hence the germ of $H$ at $u_0$ can be continued along $\gamma$. The half-plane $U$ is simply connected, that is, every closed path in $U$ can be contracted to a point within $U$. In this case the result of the continuation does not depend on the path. This is the monodromy theorem \cite[Section~7]{Forster1981}. So the germs obtained in this way are the germs of a single
analytic function on $U$, which we denote by $H$ again. It satisfies
\begin{equation}\label{eq:FH}
F(H(u))=e^u\qquad\text{for all }u\in U .
\end{equation}
For real $u>\log D$, the assumption on $F$ implies $e^u\le C(1+H(u)^m)$. Hence there is a constant $c>0$ with
\begin{equation}\label{eq:Hlower}
H(u)\ge c\,e^{u/m}\qquad\text{for all sufficiently large real }u .
\end{equation}

\emph{Step 3: The function $H$ is not univalent.} The map $z\mapsto\log D+(1+z)/(1-z)$ is a bijection from the unit disc onto $U$. Suppose that $H$ is univalent. Then the function $f(z)=H\bigl(\log D+(1+z)/(1-z)\bigr)$ is univalent on the unit disc. The real number $u=\log D+\xi$ with $\xi>1$ corresponds to $z=(\xi-1)/(\xi+1)$, and $1-z=2/(\xi+1)$.
Therefore \eqref{eq:univalent} yields
\[
|H(\log D+\xi)-f(0)|\le|f'(0)|\,\frac{(\xi+1)^2}{4}\qquad\text{for all }\xi>1 .
\]
This contradicts \eqref{eq:Hlower}.

\emph{Step 4: Conclusion.} By Step~3, there are points $u_1\ne u_2$ in $U$ with $H(u_1)=H(u_2)$. By \eqref{eq:FH}, $e^{u_1}=e^{u_2}$, and we may assume that $u_2=u_1+2\pi in$ with an integer $n\ge1$. Let $p=H(u_1)$. Since $F(p)=e^{u_1}\notin A$, the function $F$ is injective in a neighborhood of $p$. If $u$ is
sufficiently close to $u_1$, then $H(u)$ and $H(u+2\pi in)$ belong to this neighborhood, and $F$ has the same value $e^u$ at both points. So $H(u+2\pi in)=H(u)$ for all $u$ close to $u_1$, and by the identity theorem for all $u\in U$. Consequently, there is an analytic function $Q$ on the set $\{\zeta\in\C:|\zeta|>D^{1/n}\}$ with
$H(u)=Q(e^{u/n})$ for $u\in U$, and \eqref{eq:FH} becomes
\[
F(Q(\zeta))=\zeta^n\qquad\text{for }|\zeta|>D^{1/n} .
\]
In particular, $F(Q(\zeta))\to\infty$ and hence $|Q(\zeta)|\to\infty$ as $\zeta\to\infty$. So the function $z\mapsto1/Q(1/z)$ extends analytically to $z=0$ with the value $0$, and it is not constant. Its values near $z=0$ are bounded by a multiple of $|z|$, and by the open mapping theorem they cover a neighborhood of $0$. This
implies that there are constants $c_1>0$ and $r_1\ge D^{1/n}$ with the following two properties. We have $|Q(\zeta)|\ge c_1|\zeta|$ for $|\zeta|>r_1$, and every $v\in\C$ of sufficiently large absolute value is of the
form $v=Q(\zeta)$ with $|\zeta|>r_1$. For these $v$ we obtain $|F(v)|=|\zeta|^n\le(|v|/c_1)^n$. By Liouville's theorem, $F$ is a polynomial.
\end{proof}

The proof shows that the bound $C(1+v^m)$ in Proposition~\ref{prop:growth} can be replaced by the weaker condition that $\log(1+|F(v)|)/\sqrt v\to0$ as $v\to\infty$. The function $\cosh\sqrt v=\sum_{n\ge0}v^n/(2n)!$, which has only the critical values $1$ and $-1$, shows that this condition is sharp.

\begin{proof}[Proof of Corollary~\ref{cor:poly}]
If some local inverse of $F$ is simple, then $F$ has only finitely many critical values by Theorem~\ref{thm:entire}. By \eqref{eq:polygrowth}, the assumptions of Proposition~\ref{prop:growth} are satisfied. Hence $F$ is a polynomial.
\end{proof}

\subsection{Proofs of the results on the first controller}\label{sec:firstproofs}

The results on the first controller are based on the following lemma.

\begin{lemma}\label{lem:affine}
Let $t$ be the optimal signal of an optimal pair, and let $F$ be the corresponding function \eqref{eq:F}.
\begin{enumerate}[label=\textup{(\alph*)},nosep]
\item\label{Aa} If $F$ has only finitely many critical values, then $t$ is affine.
\item\label{Ab} If some local inverse of $F$ is simple, then $t$ is affine.
\end{enumerate}
\end{lemma}
\begin{proof}
(a) We verify the assumptions of Proposition~\ref{prop:growth}. The function $F$ is real-valued on $\R$. By Lemma~\ref{lem:F}, it is of finite order and satisfies $|F(v)|\le C(1+v^2)$ for $v>0$. By \ref{P1} and \ref{P4}, $t(x)\to\infty$ as $x\to\infty$ and $F(t(x))=x$. So $F$ is unbounded on $(0,\infty)$. By Proposition~\ref{prop:growth}, $F$ is a polynomial. Then $R'(v)=2K(F(v)-v)$ and $R$ are
polynomials as well. By \eqref{eq:Fgrowth}, the degree of $R$ is at most $2$, and hence the degree of $F$ is at most $1$. Since $F$ is not constant and $F(t(x))=x$ for all $x\in\R$, the function $t$ is affine.

(b) By Theorem~\ref{thm:entire}, $F$ has only finitely many critical values, and the assertion follows from~\ref{Aa}.
\end{proof}

\begin{proof}[Proof of Theorem~\ref{thm:first}]
Suppose that $t$ agrees with a simple function on a nonempty open interval $I$. By Definition~\ref{def:simple}(c), $t$ is real analytic
on $I$, and there is a point $x_1\in I$ at which the germ $g$ of $t$ is simple. By \ref{P4}, $F(t(x))=x$ for all $x\in I$, and hence $F(g(x))=x$ in a complex
neighborhood of $x_1$. So $F$ has a simple local inverse, and $t$ is affine by Lemma~\ref{lem:affine}\ref{Ab}. If $u_1$ agrees with a simple function on $I$, then so does $t(x)=x+u_1(x)$, and the same conclusion holds. In both cases, $u_1(x)=t(x)-x$ is affine.
\end{proof}

\begin{proof}[Proof of Corollary~\ref{cor:range}]
Let $t$ be the optimal signal of the pair. Suppose that the set of all $x\in I$ with $u_1(x)=g(x)$ has positive Lebesgue measure. For almost all $x$ in this set we have $x+g(x)=t(x)$, and hence $F(x+g(x))=x$ by \ref{P4}. So the real analytic function $F(x+g(x))-x$ has uncountably many zeros in $I$. These zeros have an accumulation point in $I$, and
by the identity theorem $F(x+g(x))=x$ for all $x\in I$. Let $x_1\in I$ be a point at which the germ of $g$ is simple. Then the germ of the function $x+g(x)$ at $x_1$ is simple, and it is a local inverse of $F$. By
Lemma~\ref{lem:affine}\ref{Ab}, $t$ is affine. This contradicts Corollary~\ref{cor:nonaffine}.
\end{proof}

The assumption $0<k<k_\sigma$ is used only in the last step. So the assertion of Corollary~\ref{cor:range} holds for every optimal pair whose optimal signal is not affine.

\section{The number of critical values}\label{sec:solvable}

In this section we prove Theorem~\ref{thm:count}. Throughout the section, $F$ is a nonconstant entire function, and the set $A$ of its critical values and finite asymptotic values is finite or
countable. We use the notation $x_0$, $\Omega$ and $\Gamma$ of Section~\ref{sec:follow}. We fix an element $\omega_0\in\Omega$ and assume that the pair $(\Gamma,\Gamma_{\omega_0})$ is almost solvable. This includes the case that $\Gamma$ is solvable.

If $\Gamma$ is trivial, then the function $F$ attains every value outside $A$ at most once, since $\Gamma$ is transitive on $\Omega$ for every admissible base point $x_0$. A function with a critical point
$p$ attains all values close to $F(p)$, except $F(p)$ itself, at least twice. Hence $F$ has no critical points, and Theorem~\ref{thm:count} holds. We assume from now on that $\Gamma$ is not trivial.

\subsection{Index of a permutation and strategy of the proof}\label{sec:strategy}

Let $s$ be a permutation of a finite or infinite set $O$. The \emph{cycle} of $o\in O$ under $s$ is the set $\{s^m(o):m\in\Z\}$. The cycles form a partition of $O$. They can be infinite. An element with $s(o)=o$ forms a cycle
of length one.

\begin{definition}[Index]
For a finite set $E\subset O$ let $\cyc_E(s)$ be the number of cycles of $s$ that contain at least one element of $E$. The number
\[
\ind_E(s)=|E|-\cyc_E(s)
\]
is called the \emph{index} of $s$ with respect to $E$.
\end{definition}

To explain the significance of the index, we consider the case that $F$ is a polynomial of degree $n$ with critical values $w_1,\dots,w_r$. Let $s_j$ be the permutation of the $n$ solutions of $F(v)=x_0$ which is induced by a closed path that leads
from $x_0$ to a point near $w_j$, once around $w_j$ on a small circle, and back to $x_0$. If $x$ approaches $w_j$, the solutions form clusters, and each cluster converges to one solution $p$ of $F(v)=w_j$. The number $e$ of
solutions in the cluster is the multiplicity of the zero $p$ of $F-w_j$. So $p$ is a zero of $F'$ of multiplicity $e-1$. The permutation $s_j$ permutes the elements of each cluster cyclically. Therefore $\ind_\Omega(s_j)$ is
the number of critical points of $F$ with critical value $w_j$, counted with multiplicity. Since $F'$ has $n-1$ zeros, we obtain
\begin{equation}\label{eq:RH}
\sum_{j=1}^r\ind_\Omega(s_j)=n-1 .
\end{equation}
This is a special case of the Riemann--Hurwitz formula. If the index of every $s_j$ were at least $n/4$, it would follow that $r\le3$, regardless of the degree~$n$. In general there is no lower bound of this kind, since the
interchange of two solutions has index~$1$. However, we will see that $F$ can be decomposed into finitely many simpler maps for which such bounds hold. If $F$ is not a polynomial, then $\Omega$ can be infinite, and we
have to work with finite subsets $E$. The proof consists of the following parts.
\begin{enumerate}[label=(\arabic*),nosep]
\item We choose a suitable chain of subgroups between $\Gamma$ and $\Gamma_{\omega_0}$ (Section~\ref{sec:chains}) and decompose $F$ into a composition of maps, one for each step of the chain (Section~\ref{sec:layers}).
\item For each of these maps, we choose closed paths around its critical values (Section~\ref{sec:paths}) and prove that the sum of the indices of the corresponding permutations is at most $|E|$ for every
finite set $E$ (Section~\ref{sec:upper}).
\item We prove that, for a suitable finite set $E$, each of the indices is at least $\bigl(\frac1{2c}-\delta\bigr)|E|$, where $\delta>0$ is arbitrarily small and $c$ is a constant (Section~\ref{sec:lower}). Hence each of the maps has at most $2c$ critical
values. If $\Gamma$ is solvable, then $c=2$.
\end{enumerate}

\subsection{Chains of subgroups}\label{sec:chains}

Let
\begin{equation}\label{eq:chain}
\Gamma=\Lambda_0\supset\Lambda_1\supset\dots\supset\Lambda_k=\Gamma_{\omega_0}
\end{equation}
be a chain of subgroups. For $1\le i\le k$ let $\Lambda_{i-1}/\Lambda_i$ be the set of all cosets $g\Lambda_i$ with $g\in\Lambda_{i-1}$. We do not assume that $\Lambda_i$ is a normal subgroup of $\Lambda_{i-1}$, so this is in general only a set and not a group. Every $g\in\Lambda_{i-1}$ defines a permutation
$g'\Lambda_i\mapsto gg'\Lambda_i$ of this set. The group of all these permutations is denoted by $Q_i$. It is transitive on $\Lambda_{i-1}/\Lambda_i$. If $k=1$, then $Q_1$ describes the action of $\Gamma$ on $\Omega$, since the coset $g\Gamma_{\omega_0}$ can be identified with the element $g(\omega_0)$ of $\Omega$. In general, the
chain splits the action of $\Gamma$ on $\Omega$ into $k$ steps.

We choose the chain such that every step is of one of two types. To describe them, we need two notions from the theory of finite groups. A group $T\ne\{1\}$ is called \emph{simple}\footnote{This is the established term. It has no relation to the notion of a simple function.} if $\{1\}$ and $T$ are its only normal subgroups. The abelian simple groups are the groups
whose order is a prime number. For $n\ge5$, the group $\mathrm{Alt}(n)$ of all even permutations of $n$ objects is a nonabelian simple group. Every finite group is composed of simple groups in the following sense: it has a chain of subgroups which ends with $\{1\}$, such that each subgroup is normal in the preceding one and the quotients are simple.

Let $T$ be a finite nonabelian simple group. We call a group $N$ a \emph{subdirect power} of $T$ if there is a nonempty, possibly infinite family of surjective homomorphisms $p_\xi:N\to T$, $\xi\in\Xi$, such that the identity is the only element $n\in N$ with $p_\xi(n)=1$ for all $\xi\in\Xi$. So every element $n$ is determined by its components
$p_\xi(n)\in T$. For example, the group of all $m$-tuples of elements of $T$ is a subdirect power of $T$.

\begin{lemma}[Choice of the chain]\label{lem:chain}
\begin{enumerate}[label=\textup{(\alph*)},nosep]
\item\label{chaina} If $\Gamma$ is solvable with derived length $\ell$, then there is a chain \eqref{eq:chain} with $k=\ell$ such that, for $i=1,\dots,k$, the group $Q_i$ has an abelian normal subgroup $N_i$ which is transitive on $\Lambda_{i-1}/\Lambda_i$.
\item\label{chainb} In general, there is a chain \eqref{eq:chain} such that, for $i=1,\dots,k$, the group $Q_i$ has a normal subgroup $N_i$ which is transitive on $\Lambda_{i-1}/\Lambda_i$ and which is abelian or a subdirect power of a finite nonabelian simple group.
\end{enumerate}
\end{lemma}
\begin{proof}
We prove part~\ref{chaina}. The proof of part~\ref{chainb} is given in Appendix~\ref{app:chain}. Let $\Lambda_i$ be the set of all products $gh$ with $g\in\Gamma^{(i)}$ and $h\in\Gamma_{\omega_0}$. This is a subgroup of $\Gamma$, because $\Gamma^{(i)}$ is a normal subgroup. We have $\Lambda_0=\Gamma$ and $\Lambda_\ell=\Gamma_{\omega_0}$. Let $N_i$ be the group of all permutations
of $\Lambda_{i-1}/\Lambda_i$ which are defined by the elements of $\Gamma^{(i-1)}\subset\Lambda_{i-1}$. It is a normal subgroup of $Q_i$, because $\Gamma^{(i-1)}$ is a normal subgroup of $\Gamma$. It is transitive, because every coset in $\Lambda_{i-1}/\Lambda_i$ has the form $gh\Lambda_i=g\Lambda_i$ with $g\in\Gamma^{(i-1)}$ and
$h\in\Gamma_{\omega_0}\subset\Lambda_i$. If $g\in\Gamma^{(i)}$ and $g'\in\Lambda_{i-1}$, then $g'^{-1}gg'\in\Gamma^{(i)}\subset\Lambda_i$ and hence $gg'\Lambda_i=g'(g'^{-1}gg')\Lambda_i=g'\Lambda_i$. So the elements of $\Gamma^{(i)}$ define the identity. Therefore $N_i$ is isomorphic to a quotient of the abelian group
$\Gamma^{(i-1)}/\Gamma^{(i)}$, and hence it is abelian.
\end{proof}

\begin{example}\label{ex:chain}
(a) For $F(v)=v^5+v$ we have $\Gamma=\Sym(5)$. We can choose $k=1$ and $N_1=\mathrm{Alt}(5)$. (b) For the function $F(v)=e^{v^5+v}$ in Example~\ref{ex:wreath} and $\omega_0\in\Omega_0$ we can choose $k=2$ and $\Lambda_1=K_1$. The elements of $\Lambda_0/\Lambda_1$ correspond to the sets $\Omega_n$, and $Q_1$ is isomorphic to $\Z$. The elements of
$\Lambda_1/\Lambda_2$ correspond to the five elements of $\Omega_0$, and we have $Q_2=\Sym(5)$ and $N_2=\mathrm{Alt}(5)$.
\end{example}

\subsection{\texorpdfstring{Decomposition of $F$}{Decomposition of F}}\label{sec:layers}

The maps in the decomposition are defined on Riemann surfaces. A \emph{Riemann surface} is a connected two-dimensional manifold on which the notion of an analytic function is defined. More precisely, it is a connected
Hausdorff space (a topological space in which different points have disjoint neighborhoods) which is covered by open sets that are identified with open subsets of $\C$ by homeomorphisms, called \emph{local coordinates}, such that the transition from one local coordinate to another
is given by an analytic function. A map between Riemann surfaces is called \emph{holomorphic} if it is analytic in local coordinates. Two Riemann surfaces are called \emph{isomorphic} if there is a bijective holomorphic map between
them.

Up to isomorphism, only two Riemann surfaces are needed here: the plane $\C$ and the punctured plane $\Cs=\C\setminus\{0\}$. The latter is obtained, for example, if points of $\C$ whose difference is an integer multiple of $2\pi i$ are identified with
each other; the identification is given by the map $v\mapsto e^v$. As a manifold, $\Cs$ is a cylinder, like the state space of a pendulum.

Let $H:\cS'\to\cS$ be a nonconstant holomorphic map between Riemann surfaces, and let $p\in\cS'$. There are local coordinates near $p$ and near $H(p)$, equal to zero at these points, in which $H$ has the form
\begin{equation}\label{eq:normal}
z\mapsto z^e
\end{equation}
with an integer $e\ge1$. The coordinate near $H(p)$ can be prescribed. The number $e$ is called the \emph{multiplicity} of $H$ at $p$. The point $p$ is a \emph{critical point} of $H$ if $e\ge2$, and $H(p)$ is then a \emph{critical value}. For entire functions this agrees with
the previous definition.

\begin{proposition}[Decomposition]\label{prop:layers}
Let a chain \eqref{eq:chain} with $k\ge1$ be given. There are Riemann surfaces $\cS_0,\dots,\cS_k$ with $\cS_k=\C$ and $\cS_0=F(\C)$, and surjective holomorphic maps $H_i:\cS_i\to\cS_{i-1}$ for $i=1,\dots,k$, such that
\[
F=H_1\circ H_2\circ\dots\circ H_k
\]
and the following properties hold for $i=1,\dots,k$.
\begin{enumerate}[label=\textup{(\alph*)},nosep]
\item\label{La} Each of the surfaces $\cS_0,\dots,\cS_k$ is isomorphic to $\C$ or to $\Cs$.
\item\label{Lb} There is a finite or countable set $B_i\subset\cS_{i-1}$ which contains all critical values of $H_i$ and has the following property. For every path $\gamma$ in $\cS_{i-1}\setminus B_i$ and every
$u\in\cS_i$ with $H_i(u)=\gamma(0)$, there is a unique path $\tilde\gamma$ in $\cS_i$ with $\tilde\gamma(0)=u$ and $H_i\circ\tilde\gamma=\gamma$.
\item\label{Lc} There is a point $q\in\cS_{i-1}\setminus B_i$ with the following property. Let $O=H_i^{-1}(q)$, and let $Q$ be the group of all permutations of $O$ that are induced by closed paths in $\cS_{i-1}\setminus B_i$ with
initial and end point $q$. Then there is a bijective map from $\Lambda_{i-1}/\Lambda_i$ to $O$ which transforms the group $Q_i$ into the group $Q$.
\end{enumerate}
\end{proposition}

In \ref{Lc}, the permutation induced by a closed path $\gamma$ maps $o\in O$ to the end point of the lift of $\gamma$ with initial point $o$, as in Section~\ref{sec:follow}. The proof of Proposition~\ref{prop:layers} is given in
Appendix~\ref{app:layers}. Its idea is as follows. Two solutions $\omega,\omega'\in\Omega$ are called equivalent at level $i$ if there is a $g\in\Gamma$ such that $g(\omega)$ and $g(\omega')$ both belong to the set $\{h(\omega_0):h\in\Lambda_i\}$. At level $0$ all solutions are equivalent, since
$\Gamma$ is transitive. At level $k$ different solutions are not equivalent, since the elements of $\Lambda_k$ fix $\omega_0$. This equivalence relation can be extended from $\Omega$ to the whole $v$-plane, and $\cS_i$ is obtained from the plane by
identifying all points that are equivalent at level $i$. Property~\ref{La} follows from Liouville's theorem on bounded entire functions.

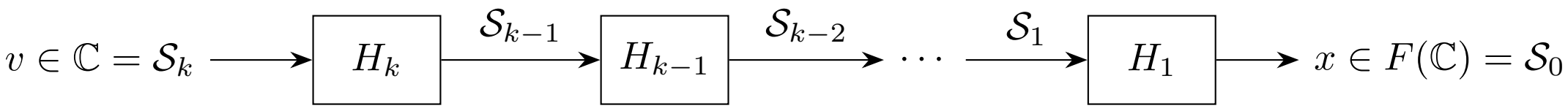
\begin{figure}[htb]
\centering
\begin{tikzpicture}[>={Stealth[length=2mm]},every node/.style={font=\small},block/.style={draw,minimum width=1.15cm,minimum height=0.8cm}]
\node (v) at (0,0) {$v\in\C=\cS_k$};
\node[block] (a) at (2.5,0) {$H_k$};
\node[block] (b) at (5.1,0) {$H_{k-1}$};
\node (d) at (7.45,0) {$\cdots$};
\node[block] (e) at (9.5,0) {$H_1$};
\node (x) at (12.1,0) {$x\in F(\C)=\cS_0$};
\draw[->] (v)--(a); \draw[->] (a)--node[above]{$\cS_{k-1}$}(b); \draw[->] (b)--node[above]{$\cS_{k-2}$}(d); \draw[->] (d)--node[above]{$\cS_1$}(e); \draw[->] (e)--(x);
\end{tikzpicture}
\caption{The decomposition in Proposition~\ref{prop:layers}. The intermediate variables take values in Riemann surfaces, each of which is a plane or a punctured plane.}
\label{fig:cascade}
\end{figure}

The proposition represents $F$ as a cascade of $k$ maps; see Figure~\ref{fig:cascade}. The solutions $u$ of the equation $H_i(u)=q$ are permuted by the group $Q_i$. If the chain is chosen as in Lemma~\ref{lem:chain}, then these solutions are permuted transitively by a normal subgroup $N_i$ that is abelian or a subdirect power of a finite nonabelian simple group.

\begin{example}\label{ex:layers}
(a) For $F(v)=\cos v$ we have $\ell=2$ by Example~\ref{ex:solvable}(b). For the chain in the proof of Lemma~\ref{lem:chain}\ref{chaina}, the decomposition is
\[
\cos v=H_1(H_2(v)),\qquad H_2(v)=e^{iv/2},\qquad H_1(w)=\tfrac12\bigl(w^2+w^{-2}\bigr),\qquad \cS_1=\Cs .
\]
The surface $\cS_1$ is obtained from the plane by identifying points whose difference is an integer multiple of $4\pi$, because $\Gamma^{(1)}$ consists of the powers of $g_0^2$. The map $v\mapsto e^{iv/2}$ takes the same value at two points if and only if they are identified. The map $H_2$
has no critical values, and $H_1$ has the critical values $\pm1$. (b) For $F(v)=e^{v^5+v}$ and the chain in Example~\ref{ex:chain}(b), the decomposition is $H_1(z)=e^z$ and $H_2(v)=v^5+v$.
\end{example}

\begin{proposition}\label{prop:four}
Let $H_i$ be one of the maps in Proposition~\ref{prop:layers} for a chain as in Lemma~\ref{lem:chain}. If $N_i$ is abelian, then $H_i$ has at most four critical values. If $N_i$ is a subdirect power of a finite nonabelian simple group $T$, then $H_i$ has at most $4\,(1+\log_2|T|)$ critical values.
\end{proposition}

Theorem~\ref{thm:count} follows from Proposition~\ref{prop:four}. Indeed, let $p$ be a critical point of $F$. By the chain rule, there is an index $i$ such that $H_{i+1}\circ\dots\circ H_k$ maps $p$ to a critical point of $H_i$. Hence
$F(p)$ is the image under $H_1\circ\dots\circ H_{i-1}$ of a critical value of $H_i$. Therefore the number of critical values of $F$ is at most the sum of the numbers of critical values of $H_1,\dots,H_k$. This sum is finite, and it is at most $4\ell$ for the chain in Lemma~\ref{lem:chain}\ref{chaina}. The
remaining part of this section is devoted to the proof of Proposition~\ref{prop:four}.

\subsection{Closed paths around the critical values}\label{sec:paths}

From now on we fix a chain as in Lemma~\ref{lem:chain} and an index $i$. We write $H:\cS'\to\cS$ for the map $H_i:\cS_i\to\cS_{i-1}$ and $B$ for the set $B_i$, and we use the notation $q$, $O$ and $Q$ of Proposition~\ref{prop:layers}\ref{Lc}. Let $N$ be the subgroup of $Q$ that corresponds to $N_i$. It is a
normal subgroup of $Q$ which is transitive on $O$, and it is abelian or a subdirect power of a finite nonabelian simple group $T$. Let $w_1,\dots,w_r$ be distinct critical values of $H$. We have to find an upper bound for $r$.

Around each $w_j$ we choose a small closed disc $\Delta_j$ in a local coordinate, and we choose arcs $\lambda_j$ from $q$ to a point of the circle $\partial\Delta_j$ with the following properties; see Figure~\ref{fig:discs}(a).
\begin{itemize}[nosep]
\item The discs are pairwise disjoint and do not contain $q$.
\item Different arcs have only the point $q$ in common. The arc $\lambda_j$ meets the disc $\Delta_j$ only at its end point, and it does not meet the other discs.
\item The arcs and the circles $\partial\Delta_1,\dots,\partial\Delta_r$ do not meet the set $B$.
\end{itemize}
Such a choice is possible because $B$ is at most countable. There are uncountably many disjoint circles around $w_j$, and every arc from $q$ to $\partial\Delta_j$ can be varied in an uncountable family of arcs which pairwise have no common
point except $q$.

Let $\cX$ be the union of all discs $\Delta_j$ and all arcs $\lambda_j$. This is a compact set. It has the form of a star with discs at the ends of its rays, and it does not separate the plane. Hence $\cS\setminus\cX$ is connected. In the case
$\cS=\Cs$ we use here that an open connected subset of $\C$ remains connected if one point is removed.

Let $s_j\in Q$ be the permutation of $O$ which is induced by the closed path that runs from $q$ along $\lambda_j$, once around the circle $\partial\Delta_j$, and back to $q$ along $\lambda_j$. If the discs are sufficiently small, then
\begin{equation}\label{eq:nontrivial}
s_j\ne1\qquad\text{for } j=1,\dots,r.
\end{equation}
To see this, let $p$ be a critical point with $H(p)=w_j$, and let $e\ge2$ be the multiplicity of $H$ at $p$. By \eqref{eq:normal}, a sufficiently small disc $\Delta_j$ has the property that the connected component of $H^{-1}(\Delta_j)$ which contains
$p$ is a disc, on whose boundary $H$ acts like $z\mapsto z^e$ on the unit circle. If a point moves once around $\partial\Delta_j$, its lift to the boundary of this component covers only the fraction $1/e$ of the boundary. Therefore
$s_j$ has a cycle of length $e$.

\begin{figure}[t]
\centering
\begin{tikzpicture}[scale=1,every node/.style={font=\small},
  pt/.style={circle,fill=black,inner sep=1.5pt},
  one/.style={circle,draw=blue!70!black,fill=blue!15,minimum size=6mm,inner sep=0pt,font=\footnotesize},
  two/.style={circle,draw=orange!80!black,fill=orange!25,minimum size=6mm,inner sep=0pt,font=\footnotesize}]
\begin{scope}[shift={(0,0)}]
\node[one] (w1) at (1.5,0) {$1$}; \node[two] (w2) at (-1.5,0) {$2$}; \node[pt] (q) at (0,0) {};
\draw (q)--(w1) (q)--(w2);
\node[below=2pt] at (q) {$q$}; \node[above=1pt] at (0.62,0) {$\lambda_1$}; \node[above=1pt] at (-0.62,0) {$\lambda_2$};
\node[above=4mm] at (1.5,0) {$\Delta_1$}; \node[above=4mm] at (-1.5,0) {$\Delta_2$};
\node at (0,-1.55) {(a) discs around $w_1=2$ and $w_2=-2$};
\end{scope}
\begin{scope}[shift={(7.3,0)}]
\draw (0,0) circle (1);
\node[one] at (1,0) {$1$}; \node[two] at (-1,0) {$2$}; \node[pt] at (0,1) {}; \node[pt] at (0,-1) {};
\draw (-0.09,-0.09)--(0.09,0.09) (-0.09,0.09)--(0.09,-0.09); \node[right=1pt] at (0.02,-0.05) {$0$};
\node at (0,-1.55) {(b) preimage under $H(w)=w+1/w$};
\end{scope}
\begin{scope}[shift={(3.4,-3.1)}]
\draw (-4.2,0)--(4.2,0);
\node[two] at (-4.2,0) {$2$}; \node[pt] at (-2.8,0) {}; \node[one] at (-1.4,0) {$1$}; \node[pt] at (0,0) {};
\node[two] at (1.4,0) {$2$}; \node[pt] at (2.8,0) {}; \node[one] at (4.2,0) {$1$};
\node[below=2pt] at (-2.8,0) {$-\sqrt3$}; \node[below=2pt] at (0,0) {$0$}; \node[below=2pt] at (2.8,0) {$\sqrt3$};
\node at (0,-0.95) {(c) preimage under $H(z)=z^3-3z$};
\end{scope}
\end{tikzpicture}
\caption{The set $\cX$ and its preimage for two maps with the critical values $\pm2$ and the base point $q=0$ (schematic). In (b), the set $O$ consists of the two points $\pm i$, and each disc has one preimage, which is connected to both points.
In (c), the set $O$ consists of the three points $0$ and $\pm\sqrt3$, and each disc has two preimages. The set in (b) encloses the point $0$, which does not belong to $\Cs$. The set in (c) does not enclose any region.}
\label{fig:discs}
\end{figure}

\subsection{Upper bound for the sum of the indices}\label{sec:upper}

\begin{proposition}\label{prop:upper}
For every finite set $E\subset O$ we have
\[
\sum_{j=1}^r\ind_E(s_j)\le|E| .
\]
\end{proposition}

For $H(w)=w+1/w$ and $E=O$ in Figure~\ref{fig:discs}(b), both permutations interchange the two elements of $O$, and the inequality reads $1+1\le2$. For $H(z)=z^3-3z$ and $E=O$ in Figure~\ref{fig:discs}(c), it reads $1+1\le3$.

\begin{proof}
\emph{Step 1: Definition of a graph.} Let $\cG$ be the graph with the following vertices and edges. The vertices are the elements of $O$ and all pairs $(j,C)$, where $1\le j\le r$ and $C$ is a cycle of $s_j$. The element $o\in O$ and the pair $(j,C)$ are
connected by an edge if $o\in C$. There are no other edges. Every $o\in O$ belongs to exactly one cycle of each $s_j$, so exactly $r$ edges start at $o$. We claim that
\begin{equation}\label{eq:graph}
\text{every finite connected subgraph of }\cG\text{ has at most as many edges as vertices.}
\end{equation}

\emph{Step 2: The claim implies the proposition.} Consider the finite subgraph whose vertices are the elements of $E$ and all pairs $(j,C)$ with $C\cap E\ne\emptyset$, and whose edges are all edges of $\cG$ between elements of $E$ and these pairs. It has
$r|E|$ edges and $|E|+\sum_j\cyc_E(s_j)$ vertices. We apply \eqref{eq:graph} to each of its connected components and add the inequalities. This yields $r|E|\le|E|+\sum_j\cyc_E(s_j)$, which is equivalent to the assertion of the proposition.

\emph{Step 3: Realization of the graph on the surface $\cS'$.} Suppose that \eqref{eq:graph} is false. Then there is a finite connected subgraph $\cG_0$ with more edges than vertices. We represent $\cG_0$ by a subset of $\cS'$ as follows.
\begin{itemize}[nosep]
\item A vertex $o\in O$ is represented by the point $o\in\cS'$.
\item An edge between $o$ and $(j,C)$ is represented by the lift of the arc $\lambda_j$ with initial point $o$. The end point of this lift is mapped by $H$ to a point of the circle $\partial\Delta_j$.
\item Let $(j,C)$ be a vertex of $\cG_0$. If a point moves along the circle $\partial\Delta_j$ repeatedly, in positive or in negative direction, then its lifts show that the end points of the lifts of $\lambda_j$ with initial points in $C$ all lie on one curve
$\beta_C\subset H^{-1}(\partial\Delta_j)$. This curve is closed if $C$ is finite. If $C$ is infinite, it is an injective image of the real line. (For example, the preimage of a circle around $0$ under the map $z\mapsto e^z$ is a vertical line.) Let $P_C$ be the finite set of the end points of those lifts that represent edges of $\cG_0$
at the vertex $(j,C)$. We represent $(j,C)$ by an arc $b_C\subset\beta_C$ which contains $P_C$ and whose two end points belong to $P_C$. If $P_C$ has only one element, then $b_C$ consists of this point.
\end{itemize}
By the uniqueness of lifts, different lifts of the same arc $\lambda_j$ are disjoint, lifts of different arcs have at most their initial point in common, different curves $\beta_C$ are disjoint, and a lift of $\lambda_j$ meets the curves $\beta_C$ only at its
end point. Hence the union $\cK$ of all these points, lifts and arcs is a graph drawn on $\cS'$ without crossings, if an arc $b_C$ is regarded as a chain of $|P_C|$ vertices and $|P_C|-1$ edges. Compared to $\cG_0$, one vertex is
replaced by $|P_C|$ vertices and $|P_C|-1$ edges. So the difference between the number of edges and the number of vertices is the same for $\cK$ and for $\cG_0$.

\emph{Step 4: Existence of a bounded region.} By property~\ref{La}, we may regard $\cS'$ as the plane $\C$ or the punctured plane $\C\setminus\{0\}$. Then $\cK$ is a finite connected graph in the plane. The connected components of $\C\setminus\cK$ are called the
\emph{faces} of $\cK$. By Euler's formula,
\[
(\text{number of vertices})-(\text{number of edges})+(\text{number of faces})=2 .
\]
Since $\cK$ has more edges than vertices, it has at least three faces. Exactly one face is unbounded. So there are at least two bounded faces, and at most one of them contains the point $0$. Hence there is a bounded face $\Phi$ whose closure $\overline\Phi$ is a compact
subset of $\cS'$.

\emph{Step 5: Contradiction.} The boundary of $\Phi$ contains a point $z$ that lies on a lift of one of the arcs $\lambda_j$ and is not an end point of this lift. Otherwise the boundary of $\Phi$ would be contained in the union of the finitely many points
$o\in O$ and disjoint arcs $b_C$ that occur in $\cK$. The complement of such a union in $\C$ is connected, so $\Phi$ would be equal to this complement, which is unbounded. In a neighborhood of $z$, the set $H^{-1}(\cX)$ coincides with the lift that contains $z$, and
this lift does not meet $\Phi$. Since $z$ is a boundary point of $\Phi$, it follows that $\Phi$ contains points which do not belong to $H^{-1}(\cX)$. Let $W$ be the connected component of $\cS'\setminus H^{-1}(\cX)$ that contains such a point.
Since $\cK\subset H^{-1}(\cX)$, the set $W$ does not meet $\cK$. Hence $W\subset\Phi$, and the closure $\overline W$ is a compact subset of $\cS'$.

We show that $H(W)=\cS\setminus\cX$. The set $H(W)$ is contained in $\cS\setminus\cX$, and it is open, because nonconstant holomorphic maps are open. It is also closed in $\cS\setminus\cX$. Indeed, let $z_n\in W$ with $H(z_n)\to x\in\cS\setminus\cX$. Since
$\overline W$ is compact, we may assume that $z_n$ converges to some $z_\infty\in\overline W$. Then $H(z_\infty)=x\notin\cX$. So $z_\infty$ belongs to the open set $\cS'\setminus H^{-1}(\cX)$ and to the closure of its connected component $W$, which implies
$z_\infty\in W$ and $x\in H(W)$. Since $\cS\setminus\cX$ is connected, it has no nonempty proper subset that is both open and closed. As $H(W)$ is not empty, we obtain $H(W)=\cS\setminus\cX$.

Consequently, $\cS$ is the union of the compact sets $\cX$ and $H(\overline W)$. So $\cS$ is compact. This is a contradiction, because $\C$ and $\Cs$ are not compact. Hence \eqref{eq:graph} is true.
\end{proof}

\subsection{Lower bound for the indices}\label{sec:lower}

If $N$ is abelian, let $c=2$. If $N$ is a subdirect power of a finite nonabelian simple group $T$, let $c=2(1+\mu)$, where $\mu$ is the largest integer with $2^\mu\le|T|$.

\begin{proposition}\label{prop:lower}
For every $\delta>0$ there is a finite nonempty set $E\subset O$ such that
\[
\ind_E(s_j)\ \ge\ \Bigl(\frac1{2c}-\delta\Bigr)|E|\qquad\text{for } j=1,\dots,r .
\]
\end{proposition}

The proof is based on the following lemma. For a permutation $s$ of $O$ let $\Fix(s)=\{o\in O:s(o)=o\}$ be the set of its fixed elements.

\begin{lemma}\label{lem:shift}
For every $j$ there are elements $n_{j,1},\dots,n_{j,c}\in N$ such that no element of $O$ belongs to all of the sets $n_{j,1}(\Fix(s_j)),\dots,n_{j,c}(\Fix(s_j))$.
\end{lemma}

So the set $O$ is covered by $c$ copies of the set of all elements that are not fixed by $s_j$. For example, let $O=\Z$, let $N$ be the group of all translations, and let $s$ be the reflection $s(o)=-o$. Then $\Fix(s)=\{0\}$, and the assertion holds with $c=2$ for the identity and any other translation.

\begin{proof}
We prove the lemma for abelian $N$. The other case is treated in Appendix~\ref{app:shift}. Let $s=s_j$. We show that there is an $n_j\in N$ such that the sets $\Fix(s)$ and $n_j(\Fix(s))$ are disjoint. Then the assertion holds with $n_{j,1}=1$ and $n_{j,2}=n_j$.

If $\Fix(s)$ is empty, there is nothing to prove. Otherwise, let $o\in\Fix(s)$. Since $N$ is transitive on $O$, every element of $O$ can be written as $n(o)$ with $n\in N$. The element $n$ is uniquely determined. Indeed, if $n(o)=n'(o)$, then $n_0=n^{-1}n'$
satisfies $n_0(o)=o$. Since $N$ is abelian, it follows that $n_0(n''(o))=n''(n_0(o))=n''(o)$ for all $n''\in N$. So $n_0$ fixes every element of $O$, which means that $n_0=1$.

For $n\in N$ we have
\[
s\bigl(n(o)\bigr)=(sns^{-1})\bigl(s(o)\bigr)=(sns^{-1})(o),
\]
and $sns^{-1}\in N$, because $N$ is a normal subgroup of $Q$. By the uniqueness shown above, $s$ fixes $n(o)$ if and only if $sns^{-1}=n$. The set $D=\{n\in N:sns^{-1}=n\}$ is a subgroup of $N$, and $\Fix(s)=\{d(o):d\in D\}$. By \eqref{eq:nontrivial}, $s$ is not the
identity, and hence $D\ne N$. Choose $n_j\in N\setminus D$. Then $n_jd\notin D$ for all $d\in D$. So $n_j(\Fix(s))=\{(n_jd)(o):d\in D\}$ is disjoint from $\Fix(s)$.
\end{proof}

\begin{proof}[Proof of Proposition~\ref{prop:lower} for finite $O$]
If $O$ is finite, the assertion holds for $E=O$, even with $\delta=0$. Let $M$ be the number of elements of $O$ that are not fixed by $s_j$. By Lemma~\ref{lem:shift}, $O$ is the union of $c$ sets with $M$ elements. Hence $M\ge\frac1c|O|$. The elements that are not fixed belong to cycles of length at
least two. So there are at most $M/2$ such cycles, and
\[
\ind_O(s_j)=|O|-\cyc_O(s_j)\ \ge\ |O|-\Bigl(|O|-M+\frac M2\Bigr)=\frac M2\ \ge\ \frac1{2c}|O| .\qedhere
\]
\end{proof}

If $O$ is infinite, we replace it by a finite set $E$ that is almost invariant under finitely many elements of $Q$. For $o\in O$ let $Q_o$ be the stabilizer of $o$ in $Q$.

\begin{lemma}[Almost invariant sets]\label{lem:folner}
Let $Q$ be a group of permutations of a nonempty set $O$, and suppose that the pair $(Q,Q_o)$ is almost solvable for some $o\in O$. Let $\Sigma\subset Q$ be finite, and let $\eta>0$. Then there is a finite nonempty set $E\subset O$ such that, for every $g\in\Sigma$, at most $\eta|E|$ elements of the set $g(E)$ lie outside $E$.
\end{lemma}

For example, let $Q$ be the group of all translations $o\mapsto o+a$ of the set $O=\Z$. If $E$ is an interval of integers, then the translation by $a$ moves at most $|a|$ elements out of $E$. This is a small fraction of $|E|$ if $E$ is long. In general, sets with the property in the
lemma are called F\o lner sets. A group is called amenable if such sets exist for all $\Sigma$ and $\eta$ when the group acts on itself by left multiplication. It is well known that abelian groups and finite groups are amenable, and that a group $G$ with a normal subgroup $K$ is amenable if $K$ and $G/K$ are amenable; see \cite{Folner1955} and
\cite[Chapter~4]{CeccheriniCoornaert2010}. Appendix~\ref{app:folner} contains an elementary proof of Lemma~\ref{lem:folner}.

The assumption of the lemma is satisfied for the group $Q$ in Proposition~\ref{prop:layers}\ref{Lc}. We may replace $Q$ by $Q_i$ and $O$ by $\Lambda_{i-1}/\Lambda_i$. Let $f:\Lambda_{i-1}\to Q_i$ be the homomorphism that assigns to $g$ the permutation $g'\Lambda_i\mapsto gg'\Lambda_i$. Then $f(\Lambda_i)$ is the stabilizer of the coset $\Lambda_i$. Let
$\Gamma=K_0\supset\dots\supset K_m$ be a chain as in \eqref{eq:tower} with $K_m\subset\Gamma_{\omega_0}$. The groups $f(K_j\cap\Lambda_{i-1})$, $j=0,\dots,m$, form a chain of this kind for the pair $(Q_i,f(\Lambda_i))$, since $K_m\cap\Lambda_{i-1}\subset\Gamma_{\omega_0}\subset\Lambda_i$; see also Lemma~\ref{lem:pairs}.

\begin{proof}[Proof of Proposition~\ref{prop:lower} in the general case]
Let $\Sigma$ be the finite set that consists of all $s_j$ and all $n_{j,l}^{-1}$ with $1\le j\le r$ and $1\le l\le c$, let $\eta=\frac23\delta$, and let $E$ be the set in Lemma~\ref{lem:folner}. We fix $j$ and denote by $M$ the number of elements
of $E$ that are not fixed by $s_j$.
\begin{itemize}[nosep]
\item By Lemma~\ref{lem:shift}, for every $o\in E$ there is an index $l$ such that $n_{j,l}^{-1}(o)$ is not fixed by $s_j$. For each $l$, there are at most $M$ elements $o\in E$ for which $n_{j,l}^{-1}(o)$ is not fixed by $s_j$ and belongs to $E$, and at most $\eta|E|$ elements $o\in E$ for which
$n_{j,l}^{-1}(o)$ lies outside $E$. Hence $|E|\le c\,(M+\eta|E|)$, that is, $M\ge\bigl(\frac1c-\eta\bigr)|E|$.
\item Consider the cycles of $s_j$ that have length at least two and meet $E$. If such a cycle contains only one element $o$ of $E$, then $s_j(o)\notin E$. So there are at most $\eta|E|$ cycles of this kind. Each of the remaining cycles contains at least two of
the $M$ elements of $E$ that are not fixed by $s_j$. So there are at most $M/2$ remaining cycles.
\end{itemize}
Together with the $|E|-M$ cycles of length one we obtain $\cyc_E(s_j)\le(|E|-M)+\eta|E|+M/2$. Hence
\[
\ind_E(s_j)\ \ge\ \frac M2-\eta|E|\ \ge\ \Bigl(\frac1{2c}-\frac32\eta\Bigr)|E|=\Bigl(\frac1{2c}-\delta\Bigr)|E| .\qedhere
\]
\end{proof}

\subsection{Conclusion of the proof}\label{sec:endproof}

\begin{proof}[Proof of Proposition~\ref{prop:four}]
Let $w_1,\dots,w_r$ be distinct critical values of $H$, let $\delta>0$, and let $E$ be the set in Proposition~\ref{prop:lower}. By Proposition~\ref{prop:upper},
\[
r\Bigl(\frac1{2c}-\delta\Bigr)|E|\ \le\ \sum_{j=1}^r\ind_E(s_j)\ \le\ |E| .
\]
Hence $r\bigl(\frac1{2c}-\delta\bigr)\le1$ for every $\delta>0$, which implies $r\le2c$. If $N$ is abelian, then $2c=4$. If $N$ is a subdirect power of $T$, then $2c=4(1+\mu)\le4\,(1+\log_2|T|)$.
\end{proof}

As shown in Section~\ref{sec:layers}, this completes the proof of Theorem~\ref{thm:count}, except for four statements that are proved in the appendices: Proposition~\ref{prop:layers} (Appendix~\ref{app:layers}), Lemma~\ref{lem:folner} (Appendix~\ref{app:folner}), and Lemma~\ref{lem:chain}\ref{chainb} and Lemma~\ref{lem:shift} for nonabelian $N$ (Appendix~\ref{app:simple}).
Together with Theorem~\ref{thm:khovanskii}, which is proved in Appendix~\ref{app:khovanskii}, and with Sections~\ref{sec:mainproofs}--\ref{sec:firstproofs}, Theorems~\ref{thm:first} and~\ref{thm:entire} are proved.

\begin{remark}[Explicit bound]\label{rem:bound}
The proof yields an explicit bound in Theorem~\ref{thm:count}\ref{Cb}. Every chain \eqref{eq:tower} can be refined such that each quotient is abelian or a finite nonabelian simple group; see Appendix~\ref{app:chain}. Let $d$ be the number of quotients in such a chain for the pair $(\Gamma,\Gamma_{\omega_0})$, and suppose that the nonabelian quotients have
at most $2^\mu$ elements, where $\mu=0$ if there are no such quotients. Then the chain in Lemma~\ref{lem:chain}\ref{chainb} can be chosen with $k\le2^{d-1}$, and $F$ has at most $2^{d+1}(1+\mu)$ critical values. We do not claim that this bound is sharp.
\end{remark}

\begin{remark}[Sharpness]
The number four in Proposition~\ref{prop:four} is best possible for maps with the properties \ref{La}--\ref{Lc} and an abelian group $N_i$. Consider the map
\[
H:\Cs\to\C,\qquad H(w)=w^2+w+\frac3w+\frac1{w^2} .
\]
The set $O$ has four elements, and $H$ has four critical values. A closed path around any one of them interchanges two elements of $O$. These interchanges generate the group $\Sym(4)$. This group is solvable, and the subgroup that consists of the identity and the
three products of two disjoint interchanges (the Klein four-group) is abelian, normal and transitive. The entire function $F(v)=H(e^v)$ has four critical values and a simple local inverse, namely the logarithm of a solution of an equation of
degree four. One can verify that the derived length of its monodromy group is $4$, and that the maps in Proposition~\ref{prop:layers} for the chain in the proof of Lemma~\ref{lem:chain}\ref{chaina} are $H_1=H_2=\mathrm{id}$, $H_3=H$ and $H_4(v)=e^v$. So the bound in Proposition~\ref{prop:four} is attained.
\end{remark}

\section{The optimal second controller}\label{sec:second}

By \eqref{eq:h}, the optimal second controller $u_2=h$ is a quotient of two entire functions. It is therefore a building block, and the methods of Sections~\ref{sec:monodromy} and~\ref{sec:solvable} do not yield any information about it. In
this section we prove Theorem~\ref{thm:second}, which excludes a smaller class of expressions.

\subsection{Hardy fields}\label{sec:hardy}

We consider real functions that are defined on half-lines $(y_0,\infty)$, where $y_0$ may depend on the function. In this section, two such functions are identified if they coincide for all sufficiently large $y$. Sums, products and derivatives are defined on
smaller half-lines if necessary.

\begin{definition}[Hardy field]
A set $\cH$ of differentiable functions of this kind is called a \emph{Hardy field} if it is a field with respect to addition and multiplication and if $f'\in\cH$ for all $f\in\cH$.
\end{definition}

The rational functions form a Hardy field. The function $\sin y$ does not belong to any Hardy field. Indeed, it is not identically zero for large $y$, and hence it would have an inverse in the field. This is impossible, since $\sin y$ has arbitrarily large zeros.
The same argument yields the following property.

\begin{lemma}\label{lem:hardy}
Let $g$ be an element of a Hardy field. Then $g$ is monotone on some half-line, and $g(y)$ has a limit in $[-\infty,\infty]$ as $y\to\infty$.
\end{lemma}
\begin{proof}
The derivative $g'$ belongs to the Hardy field. If it is the zero element, then $g$ is constant for large $y$. Otherwise $1/g'$ belongs to the field, and hence $g'(y)\ne0$ for all large $y$. By the mean value theorem, $g$ is injective on some half-line. Since $g$
is continuous, it is strictly monotone there. A monotone function has a limit in $[-\infty,\infty]$.
\end{proof}

Hardy \cite{Hardy1912} proved that every function in the class $\cL$ of Definition~\ref{def:L} is either identically zero or without zeros for large $y$. Since $\cL$ is closed under arithmetic operations and differentiation, it is a Hardy field. More generally, the
functions of one variable that are definable in a fixed o-minimal expansion of the real field form a Hardy field; see the introduction of \cite{Aschenbrenner2024}.

\subsection{Nonexistence result}

\begin{theorem}\label{thm:hardy}
Let $0<k<k_\sigma$, and let $u_2$ be an optimal second controller. Then the restriction of $u_2$ to a half-line $(y_0,\infty)$ does not belong to any Hardy field.
\end{theorem}
\begin{proof}
Suppose that $u_2$ belongs to a Hardy field on some half-line. Then $u_2'$ belongs to the same Hardy field. By Lemma~\ref{lem:hardy}, $u_2'(y)$ has a limit $\beta\in[-\infty,\infty]$ as $y\to\infty$, and by l'H\^opital's rule $u_2(y)/y$ has the same limit. Since $|u_2(y)|\le2|y|+2\sigma$ by Lemma~\ref{lem:h}, $\beta$ is finite. Now
Proposition~\ref{prop:gain} yields $k\ge k_\sigma$, which contradicts the assumption.
\end{proof}

\begin{proof}[Proof of Theorem~\ref{thm:second}]
Since $\cL$ is a Hardy field, the assertion follows from Theorem~\ref{thm:hardy}.
\end{proof}

The proof shows that the obstruction to a representation of $u_2$ in the class $\cL$ is its oscillation. For $0<k<k_\sigma$, the gain $u_2(y)/y$ has no limit as $y\to\infty$, whereas $f(y)/y$ has a limit in $[-\infty,\infty]$ for every $f\in\cL$. Theorem~\ref{thm:hardy} can also be derived from \cite[Theorem~13.2]{Ganz2026}, where a
quantitative result on the oscillation of $u_2(y)/y$ is stated. It is also noted there that, for every fixed uniformly definable family of functions in an o-minimal expansion of the real field, the restriction of either controller to this family increases the optimal cost by a positive amount.

\begin{remark}[Algebraic functions and antiderivatives]\label{rem:hardyalg}
Theorem~\ref{thm:second} remains true if the class $\cL$ is enlarged by the following two operations: the formation of a continuous solution of a polynomial equation whose coefficients belong to the class and are not all zero, and the formation of an antiderivative. To see this, let $\cH$ be a Hardy field that contains the real constants and
the function $y\mapsto y$ and
that is maximal, that is, not contained in a larger Hardy field. Such a field exists by Zorn's lemma. For every $f\in\cH$, the functions $e^f$, $\log f$ (if $f>0$) and all antiderivatives of $f$ belong to $\cH$. Hence $f^\alpha=e^{\alpha\log f}$ also belongs to $\cH$ if $f>0$ and $\alpha\in\R$. Moreover, $\cH$ is \emph{real closed}. This means that
every polynomial in one variable $X$ with coefficients in $\cH$, not all of which are zero, is a product of an element of $\cH$, of factors $X-a$ and of factors $(X-a)^2+b^2$ with $a,b\in\cH$ and $b\ne0$. These facts are collected in the introduction of \cite{Aschenbrenner2025}. For large $y$, the factors of the last kind have no real zeros. So the
real zeros of the polynomial are given, for large $y$, by finitely many functions $f_1<\dots<f_p$ in $\cH$. A continuous solution of the polynomial equation coincides with one of these functions for large $y$, and hence it belongs to $\cH$. Therefore the enlarged class is contained in $\cH$,
and Theorem~\ref{thm:hardy} applies.
\end{remark}

\section{Extensions to other control problems}\label{sec:general}

The proof of Theorem~\ref{thm:first} uses only a few properties of Witsenhausen's problem. In this section we formulate a general result. We then apply it to systems with several controllers and to initial
states that are not Gaussian.

The initial state may have an arbitrary distribution in this section. A first controller is then determined only up to modifications on sets which contain $X$ with probability zero. Accordingly, we say that $u_1$ is affine if there is an affine function $\alpha$ with $u_1(X)=\alpha(X)$ almost surely.

\subsection{A general result}\label{sec:generalthm}

Consider a system in which the first controller observes the initial state $X$, a real random variable, and moves it to $X+u_1(X)$. The cost of this action is $K\,u_1(X)^2$ with $K>0$. We assume that $X$ and $u_1$ influence the rest of the system only through the new state $X+u_1(X)$. In particular, no other
controller observes $X$ directly, and all disturbances in the rest of the system are independent of $X$. Otherwise the rest of the system is arbitrary. It can contain any number of controllers, with any information structure and any cost. If the strategies of all other controllers are fixed, then the expected total cost is
\begin{equation}\label{eq:generalcost}
K\,\E\bigl[u_1(X)^2\bigr]+\E\bigl[R(X+u_1(X))\bigr],
\end{equation}
where $R(v)$ is the expected value of the remaining cost, given that the first controller has moved the state to $v$. Thus $R$ is a cost-to-go function for fixed strategies of the other controllers. For the problem \eqref{eq:cost} with a given second controller $u_2$, we have $R(v)=\E[(v-u_2(v+Z))^2]$.

\begin{theorem}[General result]\label{thm:general}
Let $K>0$, and let $R$ be an entire function that is real-valued and bounded from below on $\R$. Suppose that there are constants $C,m,\rho>0$ with
\begin{equation}\label{eq:Rgrowth}
|R(v)|\le C(1+|v|^m)\,e^{C|\operatorname{Im}v|^\rho}\qquad\text{for all }v\in\C .
\end{equation}
Suppose further that $R$ is not a polynomial. Then the following holds for every nonempty open interval $I$ and every function $g:I\to\R$ that agrees with a simple function on $I$.
\begin{enumerate}[label=\textup{(\alph*)},nosep]
\item\label{Ga} The set of all $x\in I$ for which $v=g(x)$ minimizes $K(v-x)^2+R(v)$ over all $v\in\R$ has no accumulation point in $I$. In particular, this set is finite or countable.
\item\label{Gb} Suppose that the distribution of $X$ has no atoms, that is, $\Prob(X=x)=0$ for all $x\in\R$. If the first controller $u_1$ minimizes \eqref{eq:generalcost} and the minimum is finite, then $\Prob(X\in I,\ u_1(X)=g(X))=0$.
\end{enumerate}
\end{theorem}
\begin{proof}
We first show that the function $F(v)=v+R'(v)/(2K)$ satisfies the assumptions of Corollary~\ref{cor:poly}. It is entire and real-valued on $\R$. By Cauchy's estimate, $|R'(v)|$ is at most the maximum of $|R|$ on the circle of radius $1$ around $v$. Hence \eqref{eq:Rgrowth} implies \eqref{eq:polygrowth} with other constants. If
$F$ were bounded from above by a number $B$ on $(0,\infty)$, then $R'(v)=2K(F(v)-v)\le2K(B-v)$ for all $v>0$, and $R(v)$ would tend to $-\infty$ as $v\to\infty$. This is impossible, because $R$ is bounded from below. So $F$ is unbounded on $(0,\infty)$.

(a) If $g(x)$ minimizes $K(v-x)^2+R(v)$, then the derivative $2K(F(v)-x)$ of this function vanishes at $v=g(x)$, and hence $F(g(x))=x$. Suppose that the set of all these $x$ has an accumulation point in $I$. Since $g$ is real analytic on $I$, the identity theorem yields $F(g(x))=x$ for all $x\in I$. At some point of $I$ the germ
of $g$ is simple, and this germ is a local inverse of $F$. By Corollary~\ref{cor:poly}, $F$ is a polynomial. Then $R$ is a polynomial as well, which contradicts the assumption.

(b) Let $V_x(v)=K(v-x)^2+R(v)$. Since $R$ is bounded from below, $V_x(v)\to\infty$ as $|v|\to\infty$, and the set $M(x)$ of all minimizers of $V_x$ is nonempty and compact. As in the proof of Proposition~\ref{prop:facts}, the function $x\mapsto\max M(x)$ is strictly increasing and hence Borel measurable. So there is a first controller for which
\eqref{eq:generalcost} is equal to $\E[\min_vV_X(v)]$. Since the minimum of \eqref{eq:generalcost} is finite and is attained by $u_1$, it follows that $x+u_1(x)\in M(x)$ for almost all $x$ with respect to the distribution of $X$. If $u_1(x)=g(x)$ for such a point $x\in I$, then $x+g(x)$ is a minimizer. The function $x+g(x)$ agrees with a simple function on $I$. By~\ref{Ga}, there are at most countably
many points $x\in I$ of this kind. Since the distribution of $X$ has no atoms, they form a set of probability zero.
\end{proof}

If $R$ is a polynomial, then $F$ is a polynomial, and the minimizers $v$ of $K(v-x)^2+R(v)$ are solutions of the polynomial equation $F(v)=x$. So the theorem leaves two possibilities if the distribution of $X$ has no atoms. An optimal first controller is given by solutions of a polynomial equation, or it does not agree with a simple function on any interval that contains $X$ with positive probability. The assumption on
the atoms is necessary, since for $\Prob(X=x_0)>0$ the constant function $g=u_1(x_0)$ satisfies $\Prob(u_1(X)=g(X))>0$.

The theorem does not require that the strategies of the other controllers are optimal. The following example illustrates this.

\begin{example}[Best response to a quantizer]\label{ex:quantizer}
In the problem \eqref{eq:cost}, let the second controller be a quantizer, for example $u_2(y)=1$ for $y\ge0$ and $u_2(y)=-1$ for $y<0$. More generally, let $u_2$ be a step function with finitely many steps whose value $a_+$ for large positive $y$ is different from its value $a_-$ for large negative $y$. As in the proof of Lemma~\ref{lem:F}, one sees that
$R(v)=\E[(v-u_2(v+Z))^2]$ satisfies the assumptions of Theorem~\ref{thm:general}. Moreover, $R(v)-(v-a_+)^2\to0$ as $v\to\infty$ and $R(v)-(v-a_-)^2\to0$ as $v\to-\infty$. Hence $R$ is not a polynomial. Consequently, the first controller that minimizes the cost for this fixed second controller does not agree with a simple function on any interval.
\end{example}

\subsection{Systems with several controllers}\label{sec:several}

Let $n\ge2$, and let $X,Z_2,\dots,Z_n$ be independent real random variables, where $\E[X^2]<\infty$ and $Z_2,\dots,Z_n$ are Gaussian with mean zero and positive variances. We consider the system
\begin{equation}\label{eq:several}
S_1=X+u_1(X),\qquad\qquad Y_i=S_{i-1}+Z_i,\quad S_i=S_{i-1}+u_i(Y_i)\qquad(i=2,\dots,n)
\end{equation}
with $n$ controllers. The first controller observes the initial state. The $i$th controller observes only $Y_i$, that is, the current state in the presence of noise. The strategies $u_1,\dots,u_n:\R\to\R$ are Borel measurable, and the cost is
\begin{equation}\label{eq:severalcost}
\E\Bigl[K_1u_1(X)^2+c_1S_1^2+\sum_{i=2}^n\bigl(K_iu_i(Y_i)^2+c_iS_i^2\bigr)\Bigr]
\end{equation}
with weights $K_i,c_i\ge0$ such that $K_1>0$ and $K_i+c_i>0$ for $i=2,\dots,n$. For $n=2$, $K_2=c_1=0$ and $c_2=1$ this is the problem \eqref{eq:cost}, except that the second action now has the opposite sign. For Gaussian $X$, $K_n=0$ and positive weights $K_1,\dots,K_{n-1},c_n$, the problem is the multistage extension of Witsenhausen's
counterexample introduced by Zhu and Ba\c{s}ar \cite{ZhuBasar2026}. They state that an optimal tuple of strategies exists \cite[Theorem~2.4]{ZhuBasar2026}, and they study the case where $u_1,\dots,u_{n-1}$ are linear.

\begin{theorem}[Several controllers]\label{thm:several}
Suppose that the distribution of $X$ has no atoms. Let $(u_1,\dots,u_n)$ be a tuple of strategies that minimizes the cost \eqref{eq:severalcost}. If $u_1$ is not affine, then
\[
\Prob\bigl(X\in I,\ u_1(X)=g(X)\bigr)=0
\]
for every nonempty open interval $I$ and every function $g:I\to\R$ that agrees with a simple function on $I$.
\end{theorem}
\begin{proof}
If all controllers use the strategy $0$, the cost is $\sum_ic_i\,\E[X^2]<\infty$. So the optimal cost is finite. Since $K_1>0$ and $K_i+c_i>0$ for $i\ge2$, it follows successively for $i=1,\dots,n$ that $\E[S_i^2]<\infty$. In this proof, $C$ denotes constants that do not depend on the real or complex variables $y$, $s$ and $v$ and may be different in each occurrence.

\emph{Step 1: Growth of the strategies.} Let $R_{n+1}=0$. For $i=2,\dots,n$ and $s\in\R$ let $R_i(s)\in[0,\infty]$ be the expected value of the sum of all terms $K_ju_j(Y_j)^2+c_jS_j^2$ with $j\ge i$, given that $S_{i-1}=s$. By the independence of the noise variables,
\begin{equation}\label{eq:recursion}
R_i(s)=\E\bigl[K_iu_i(s+Z_i)^2+c_i\bigl(s+u_i(s+Z_i)\bigr)^2+R_{i+1}\bigl(s+u_i(s+Z_i)\bigr)\bigr].
\end{equation}
We show by backward induction that, after a modification of $u_i$ on a null set,
\begin{equation}\label{eq:lineargrowth}
|u_i(y)|\le C(1+|y|)\quad\text{for all }y\in\R\qquad\text{and}\qquad R_i(s)\le C(1+s^2)\quad\text{for all }s\in\R .
\end{equation}
Let $R_{i+1}(s)\le C(1+s^2)$ for all $s\in\R$. The part of the cost that is influenced by $u_i$ is $\E[K_iu_i(Y_i)^2+c_iS_i^2+R_{i+1}(S_i)]$. Since the tuple is optimal, this part cannot be reduced by replacing $u_i(y)$ by $0$ for all $y$ in a set of positive Lebesgue measure. As $Y_i$ has a positive density, we obtain for almost all $y$
\begin{align*}
K_iu_i(y)^2+c_i\,\E\bigl[(S_{i-1}+u_i(y))^2\mid Y_i=y\bigr]&\le\E\bigl[c_iS_{i-1}^2+R_{i+1}(S_{i-1})\mid Y_i=y\bigr]\\
&\le C\bigl(1+\E\bigl[S_{i-1}^2\mid Y_i=y\bigr]\bigr).
\end{align*}
As in the proof of Lemma~\ref{lem:h}, we have $\E[(S_{i-1}-y)^2\mid Y_i=y]\le\E[(S_{i-1}-y)^2]\le C(1+y^2)$. So the right-hand side is at most $C(1+y^2)$. If $K_i>0$, this implies the first estimate in \eqref{eq:lineargrowth}. If $c_i>0$, the estimate follows from
$|u_i(y)|\le\E[(S_{i-1}+u_i(y))^2\mid Y_i=y]^{1/2}+\E[S_{i-1}^2\mid Y_i=y]^{1/2}$. The second estimate in \eqref{eq:lineargrowth} is a consequence of the first one and of \eqref{eq:recursion}. The modification of $u_i$ does not change $R_i$, because $s+Z_i$ has a density for every $s$.

\emph{Step 2: The function $R$.} For fixed strategies $u_2,\dots,u_n$, the cost \eqref{eq:severalcost} has the form \eqref{eq:generalcost} with $K=K_1$ and $R(v)=c_1v^2+R_2(v)$. By \eqref{eq:lineargrowth}, $0\le R(v)\le C(1+v^2)$ for all $v\in\R$. Let $\varphi_i$ be the density of $Z_i$. For $y=(y_2,\dots,y_n)$ let $a_1(y)=0$ and
$a_i(y)=u_2(y_2)+\dots+u_i(y_i)$. If $S_1=v$, then $S_i=v+a_i(Y)$ with $Y=(Y_2,\dots,Y_n)$, and the density of $Y$ is the product of the functions $\varphi_i(y_i-v-a_{i-1}(y))$. Therefore
\[
R(v)=c_1v^2+\int_{\R^{n-1}}\sum_{i=2}^n\bigl(K_iu_i(y_i)^2+c_i(v+a_i(y))^2\bigr)\prod_{i=2}^n\varphi_i\bigl(y_i-v-a_{i-1}(y)\bigr)\,dy .
\]
We use this formula to define $R(v)$ for $v\in\C$. For real $r$ we have $|(v+r)^2|=(\operatorname{Re}v+r)^2+(\operatorname{Im}v)^2$ and $|\varphi_i(r-v)|=e^{\gamma_i(\operatorname{Im}v)^2}\varphi_i(r-\operatorname{Re}v)$ with $\gamma_i=1/(2\E[Z_i^2])$. Hence the sum of $|c_1v^2|$ and the integral of the absolute value of the integrand is at most
\[
e^{\gamma(\operatorname{Im}v)^2}\Bigl(R(\operatorname{Re}v)+(\operatorname{Im}v)^2\sum_{i=1}^nc_i\Bigr)\le C(1+|v|^2)\,e^{\gamma(\operatorname{Im}v)^2},\qquad\text{where }\gamma=\sum_{i=2}^n\gamma_i .
\]
For fixed $y$, the integrand is an entire function of $v$. By Cauchy's integral formula and Fubini's theorem, $R$ is entire. Moreover, $R$ satisfies \eqref{eq:Rgrowth} with $m=\rho=2$.

\emph{Step 3: Conclusion.} Suppose that $\Prob(X\in I,\ u_1(X)=g(X))>0$ for some $I$ and $g$ as in the theorem. By Theorem~\ref{thm:general}\ref{Gb}, $R$ is a polynomial, and by Step~2 its degree is at most two. Since $R$ is bounded from below, $F(v)=v+R'(v)/(2K_1)$ is a polynomial of degree one. For almost all $x$ with respect to the distribution of $X$, the
number $x+u_1(x)$ minimizes $K_1(v-x)^2+R(v)$, and hence $F(x+u_1(x))=x$. So $u_1(X)=F^{-1}(X)-X$ almost surely, where the function $x\mapsto F^{-1}(x)-x$ is affine.
\end{proof}

The proof uses the optimality of the tuple only in the following form. The cost is finite, and no controller can reduce it by changing only its own strategy. Tuples with the second property are called \emph{person-by-person optimal}. So the theorem holds for all person-by-person optimal tuples with finite cost. It makes no
statement about the strategies $u_2,\dots,u_n$, and we do not determine the weights for which an optimal first controller is affine.

\subsection{Initial states that are not Gaussian}\label{sec:nongaussian}

We return to the problem \eqref{eq:cost} with two controllers, but we now admit an arbitrary distribution of the initial state $X$ with $\E[X^2]<\infty$. Optimal pairs exist in this generality as well \cite{Witsenhausen1968}; see also \cite[Theorem~1]{WuVerdu2011}. If $X$ is Gaussian, an optimal first controller can be affine, namely for $k\ge k_\sigma$; see Section~\ref{sec:results}. The
following theorem shows that this does not happen for any other distribution without atoms.

\begin{theorem}[Non-Gaussian initial states]\label{thm:nongaussian}
Suppose that the distribution of $X$ has a finite second moment, has no atoms and is not Gaussian. Let $k>0$, and let $(u_1,u_2)$ be an optimal pair for the problem \eqref{eq:cost} with this initial state. Then $\Prob(X\in I,\ u_1(X)=g(X))=0$ for every nonempty open interval $I$ and every function $g:I\to\R$ that agrees with a simple
function on $I$. In particular, $u_1$ is not affine.
\end{theorem}

For example, let $X$ be uniformly distributed on an interval. Then, for every $k>0$, an optimal first controller does not agree with a simple function on any subinterval. Wu and Verd\'u \cite[Section~V-D]{WuVerdu2011} proved that affine controllers are asymptotically optimal for every initial distribution if the variance of $X$ tends to zero and the shape of
the distribution is kept fixed. By Theorem~\ref{thm:nongaussian}, they are never exactly optimal if $X$ is not Gaussian and its distribution has no atoms. For a related problem, in which the second moment of $S$ is constrained and the second controller estimates $X$ instead of $S$, Akyol, Viswanatha, Rose and Ramstad \cite[Theorem~5]{Akyol2013} characterize the
distributions for which linear strategies are optimal. If the noise is Gaussian, their condition also implies that $X$ is Gaussian.

Theorem~\ref{thm:nongaussian} holds for all person-by-person optimal pairs with finite cost, because this is true for Theorem~\ref{thm:several}.

If $X$ is Gaussian with mean $\mu$ and variance $\sigma^2$, we can replace $X$, $S$, $Y$ and $u_2$ by $X-\mu$, $S-\mu$, $Y-\mu$ and $u_2-\mu$, and we obtain the problem of Section~\ref{sec:intro}. Together with Corollary~\ref{cor:range}, we arrive at the following characterization. For an initial state with a finite second moment and without atoms, an optimal first controller coincides with
a simple function on an interval with positive probability only if $X$ is Gaussian and $k\ge k_\sigma$, where $\sigma^2$ is the variance of $X$. By the theorem of Lu and Li quoted in Section~\ref{sec:results}, an optimal first controller is indeed affine in this case.

The proof of Theorem~\ref{thm:nongaussian} is based on the following proposition. It is known that the conditional mean $\E[S\mid S+Z=y]$ is an affine function of $y$ only if $S$ is Gaussian or constant. Here the assumption concerns the conditional mean squared error instead.

\begin{proposition}\label{prop:riccati}
Let $S$ be a real random variable with $\E[S^2]<\infty$ that is independent of $Z\sim\mathcal N(0,1)$. Let $h(y)=\E[S\mid S+Z=y]$ and $R(v)=\E[(v-h(v+Z))^2]$. If $R$ is a polynomial, then $S$ is Gaussian or almost surely constant.
\end{proposition}
\begin{proof}
Let $p(y)=\E[\varphi(y-S)]$ be the density of $S+Z$, and let $\eta(y)=y-h(y)$. Since $\varphi'(z)=-z\varphi(z)$, formula \eqref{eq:h} yields $p'(y)=(h(y)-y)p(y)$, that is, $\eta=-p'/p$. Let $c_S=\E[S^2]^{1/2}$. The proof of Lemma~\ref{lem:h} shows that $|\eta(y)|\le|y|+c_S$ and that $h'(y)=\Var(S\mid S+Z=y)$ lies between $0$ and $(|y|+c_S)^2$. Hence $|\eta'(y)|\le1+(|y|+c_S)^2$.

\emph{Step 1: A formula for $R$.} We have $v-h(v+Z)=\eta(v+Z)-Z$. Integration by parts gives $\E[Z\,\eta(v+Z)]=\E[\eta'(v+Z)]$. Therefore
\begin{equation}\label{eq:stein}
R(v)=1+\E[w(v+Z)],\qquad\text{where}\quad w=\eta^2-2\eta' .
\end{equation}
This is Stein's formula for the mean squared error of an estimator \cite{Stein1981}.

\emph{Step 2: A Riccati equation.} Suppose that $R$ is a polynomial. By \eqref{eq:stein} and the estimates for $\eta$ and $\eta'$, we have $|R(v)|\le C(1+v^2)$ for $v\in\R$ with a constant $C$. So $R(v)=r_2v^2+r_1v+r_0$ with real coefficients. Let $\kappa(y)=r_2(y^2-1)+r_1y+r_0-1$. Then $\E[\kappa(v+Z)]=R(v)-1=\E[w(v+Z)]$, and hence
\[
\int_{-\infty}^\infty\bigl(w(y)-\kappa(y)\bigr)e^{-y^2/2}\,e^{vy}\,dy=0\qquad\text{for all }v\in\R .
\]
By the uniqueness theorem for the two-sided Laplace transform, $w=\kappa$. Thus $\eta$ is a solution of the Riccati equation $2\eta'=\eta^2-\kappa$. As usual, such an equation is transformed into a linear differential equation of second order by the substitution $\eta=-2\psi'/\psi$. Here we can choose $\psi=\sqrt p$, and we obtain
\begin{equation}\label{eq:oscillator}
4\psi''=\kappa\,\psi,\qquad\psi>0,\qquad\int_{-\infty}^\infty\psi(y)^2\,dy=1 .
\end{equation}

\emph{Step 3: Solution of \eqref{eq:oscillator}.} Since $R\ge0$ on $\R$, we have $r_2>0$ or $r_2=r_1=0$. In the second case $\kappa$ is constant, and $\psi$ is a linear combination of two exponential functions, a linear combination of a sine and a cosine, or an affine function. No function of this kind is both positive and square integrable on $\R$. So
$r_2>0$, and we can write $\kappa(y)=4\lambda^2(y-y_0)^2+4b$ with $\lambda=\sqrt{r_2}/2$ and real numbers $y_0$ and $b$. The function $G(y)=e^{-\lambda(y-y_0)^2/2}$ satisfies $G''=(\lambda^2(y-y_0)^2-\lambda)G$. Consequently,
\[
(\psi'G-\psi G')'=\psi''G-\psi G''=(\lambda+b)\,\psi G .
\]
The function $\psi=\sqrt p$ is bounded, and $|\psi'|=\frac12|\eta|\psi\le\frac12(|y|+c_S)\psi$. Hence $\psi'G-\psi G'$ tends to zero as $|y|\to\infty$, and integration over $\R$ yields $(\lambda+b)\int\psi G\,dy=0$. Since $\psi G>0$, we conclude that $\lambda+b=0$. Then $\psi'G-\psi G'$ is constant and thus equal to zero. So $\psi/G$ is constant, and $p=\psi^2$ is a multiple of
$e^{-\lambda(y-y_0)^2}$. This means that $S+Z$ is Gaussian with mean $y_0$ and variance $1/(2\lambda)$. The characteristic function of $S$ is
\[
\E[e^{i\theta S}]=e^{\theta^2/2}\,\E[e^{i\theta(S+Z)}]=\exp\Bigl(iy_0\theta-\Bigl(\frac1{2\lambda}-1\Bigr)\frac{\theta^2}2\Bigr).
\]
Since it is bounded, $1/(2\lambda)\ge1$. Hence $S$ is Gaussian with variance $1/(2\lambda)-1$, or constant if this number is zero.
\end{proof}

\begin{proof}[Proof of Theorem~\ref{thm:nongaussian}]
By Theorem~\ref{thm:several} with $n=2$ and with $-u_2$ in place of $u_2$, it suffices to show that $u_1$ is not affine. Suppose that $u_1$ is affine. Then $S=X+u_1(X)$ satisfies $S=\beta X+\delta$ almost surely with constants $\beta$ and $\delta$. As in Step~3 of the proof of Theorem~\ref{thm:several}, $F(S)=X$ almost surely, where
$F(v)=v+R'(v)/(2K)$ is an entire function. So the equation $F(\beta x+\delta)=x$ holds for almost all $x$ with respect to the distribution of $X$. Since this distribution has no atoms, the set of these $x$ is uncountable and has an accumulation point. By the identity theorem, the equation holds for all $x$. Hence $\beta\ne0$, $F$ is affine, and $R$ is a
polynomial. The second controller $u_2$ is the conditional mean of $S$ given $Y=S+Z$. By Proposition~\ref{prop:riccati}, $S$ is Gaussian or almost surely constant, and the same holds for $X=(S-\delta)/\beta$. This contradicts the assumptions on $X$.
\end{proof}

\subsection{Further extensions and limitations}\label{sec:limitations}

Theorem~\ref{thm:several} can be extended in the following directions.
\begin{enumerate}[label=(\alph*)]
\item \emph{Other information structures.} Let the $i$th action be of the form $u_i(Y_2,\dots,Y_i)$, so that a controller can use observations of its predecessors. Theorem~\ref{thm:several} holds for every optimal tuple with at most linear growth, that is, with $|u_i(y_2,\dots,y_i)|\le C(1+|y_2|+\dots+|y_i|)$ for $i=2,\dots,n$. Indeed, if $S_1=v$, then this condition implies by induction that $|S_i|$, $|Y_i|$ and $|u_i|$ are at most
$C(1+|v|+|Z_2|+\dots+|Z_n|)$ with another constant $C$. Hence $0\le R(v)\le C(1+v^2)$, and Steps~2 and~3 of the proof remain valid with $a_i(y)=\sum_{j=2}^iu_j(y_2,\dots,y_j)$.
\item \emph{Noisy observation of the initial state.} Let $X$ be Gaussian, and let the first controller observe $Y_1=X+Z_1$ instead of $X$, where $Z_1$ is independent of $X,Z_2,\dots,Z_n$ and is Gaussian with mean zero and positive variance. The conditional mean $\hat X=\E[X\mid Y_1]$ is an invertible affine function of $Y_1$, so that $u_1(Y_1)$ can be regarded as a function of $\hat X$, and the error $\tilde X=X-\hat X$ is Gaussian and independent of $Y_1$. If $R$ is
the function in Step~2 of the proof, then the cost is $K_1\E[u_1(Y_1)^2]+\E[\hat R(\hat X+u_1(Y_1))]$ with $\hat R(v)=\E[R(v+\tilde X)]$. This expression has the form \eqref{eq:generalcost} with the initial state $\hat X$, and $\hat R$ satisfies the same estimates as $R$. So Theorem~\ref{thm:several} remains true if $X$ is replaced by $Y_1$ in the assertion.
\item \emph{Other noise distributions.} Theorem~\ref{thm:several} holds for all noise variables $Z_i$ whose densities $\varphi_i$ have the following properties. The function $\varphi_i$ extends to an entire function, $\varphi_i(z)$ is a nonincreasing function of $|z|$ for real $z$, and there are constants $C,\rho>0$ and a
function $f:\R\to[0,\infty)$ with $\int(1+z^2)f(z)\,dz<\infty$ such that $|\varphi_i(z)|\le e^{C|\operatorname{Im}z|^\rho}f(\operatorname{Re}z)$ for all $z\in\C$. Step~1 of the proof does not change; note that $\varphi_i$ has no real zeros, since otherwise it would vanish on a half-line. In Step~2, the substitution $y_i=\operatorname{Re}v+a_{i-1}(y)+z_i$ and the linear growth of the strategies show that the integral of the absolute value of the integrand is at most
$C(1+|v|^2)e^{C|\operatorname{Im}v|^\rho}$ with another constant $C$. Examples are finite mixtures of Gaussian densities with mean zero, and the densities proportional to $e^{-z^{2m}}$ with $m\in\{1,2,\dots\}$. In the second case we can choose $\rho=2m$, because $\operatorname{Re}z^{2m}\ge\frac12(\operatorname{Re}z)^{2m}-C(\operatorname{Im}z)^{2m}$ with a constant $C$.
\end{enumerate}

The following assumptions are essential for our method. The cost of the first action is quadratic. For other cost functions, the first-order condition determines $x$ in general only as a multivalued function of $v$. Furthermore, the remaining cost depends on $X$ only through $v=X+u_1(X)$. If, for example, the second controller in \eqref{eq:cost} has to estimate $X$ instead of $S$, then the
first-order condition leads to an equation $x=F_1(v)/F_2(v)$ with two entire functions $F_1$ and $F_2$, and an extension of Theorem~\ref{thm:entire} to meromorphic functions would be needed. The densities of the noise variables extend to entire functions. This excludes, for example, uniformly distributed noise. Finally, the state is a scalar. For vector-valued states, the
first-order condition is a system of equations for several complex variables. The threshold $k_\sigma$ and the results on the second controller in Section~\ref{sec:second} are specific to the problem of Section~\ref{sec:intro}.

\section{Numerical illustration}\label{sec:numerics}

The results in this section were obtained in floating-point arithmetic. They illustrate the theory and are not used in the proofs.

For $k=0.2$ and $\sigma=5$ we computed an optimal pair by alternating minimization with respect to the two controllers, where the jump positions reported in \cite{AstraZhang2026} were used as initial values. The iteration converged to a pair with cost $0.1669223100955$. This agrees in all
digits shown with the enclosure of the optimal cost in \cite[Theorem~6.1]{AstraZhang2026}. The functions $F$ and $F'$ were then evaluated by numerical integration. The equation $F(t(x))=x$ is satisfied up to an error of approximately $10^{-13}$ at all computed points with $|x|\le45$.

Table~\ref{tab:crit} contains the first six positive jumps of $t$. Their heights lie in the intervals that were computed in \cite[Section~6.3]{AstraZhang2026} by interval arithmetic, and the positions agree with the values given there up to an error of less than $10^{-5}$. In each of the six
intervals $(a,b)$ we found exactly two critical points of $F$, one maximum and one minimum. The twelve critical values are pairwise different. The absolute value of the integral in \eqref{eq:areas} is less than $2\cdot10^{-6}$ for each of the six jumps, whereas each of the two enclosed
areas is larger than $90$.

\begin{table}[htb]
\centering
\begin{tabular}{rrrr}
\toprule
jump $c$ & height $b-a$ & maximum of $F$ on $(a,b)$ & minimum of $F$ on $(a,b)$\\
\midrule
$3.2946$ & $6.3347$ & $53.321$ & $-48.156$\\
$9.9636$ & $6.5099$ & $61.740$ & $-46.443$\\
$16.8723$ & $6.8376$ & $73.131$ & $-48.319$\\
$24.1688$ & $7.2878$ & $87.309$ & $-54.099$\\
$31.9721$ & $7.8330$ & $104.209$ & $-64.341$\\
$40.3717$ & $8.4542$ & $123.823$ & $-79.824$\\
\bottomrule
\end{tabular}
\caption{The first six positive jumps of the optimal signal for $k=0.2$, $\sigma=5$, and the corresponding critical values of $F$.}
\label{tab:crit}
\end{table}

We also computed permutations of the solutions of $F(v)=x$ directly. Let $v_1<\dots<v_7$ be the seven smallest nonnegative solutions of $F(v)=0$. We followed these solutions while $x$ moves from $0$ through the upper half-plane to a circle of radius $0.05$ around a critical value, once around this
circle, and back to $0$ along the same path. For the critical values $53.321$, $-48.156$, $61.740$, $-46.443$, $73.131$ and $-48.319$ of the first three jumps, in this order, the resulting permutations interchange
\[
v_1\leftrightarrow v_2,\qquad v_2\leftrightarrow v_3,\qquad v_3\leftrightarrow v_4,\qquad v_4\leftrightarrow v_5,\qquad v_5\leftrightarrow v_6,\qquad v_6\leftrightarrow v_7,
\]
respectively, and each of them fixes the other five solutions. These permutations generate the group $\Sym(7)$. If the same pattern holds for the critical values of all positive jumps, then, for every $n$, all permutations of the $n$ smallest nonnegative solutions are restrictions of elements of the monodromy group $\Gamma$. By
Lemma~\ref{lem:notalmost}, the pair $(\Gamma,\Gamma_\omega)$ is then not almost solvable. So the numerical results indicate directly that the local inverses of $F$ are not simple.

\section{Conclusions and open problems}\label{sec:conclusions}

We have proved that an optimal first controller of Witsenhausen's counterexample is affine, or it does not agree on any interval with a function that is obtained from single-valued analytic functions with at most countably many singular points by finitely many arithmetic
operations, compositions, differentiations, integrations and solutions of polynomial equations. In the second case it is, in particular, not an elementary function on any interval. The second case occurs for all $0<k<k_\sigma$ and hence for the benchmark parameters $k=0.2$ and $\sigma=5$. For these parameters, the optimal first controller is characterized
implicitly by the equation $F(t(x))=x$, and it can be computed as a limit of approximations \cite{AstraZhang2026,Ganz2026,LiChatGPT2026}. The result does not affect the usefulness of suboptimal controllers with an explicit formula; see Remark~\ref{rem:limits}(a). For elementary functions, a nonexistence result for both controllers is also stated in \cite{Ganz2026}; see Section~\ref{sec:related}.

The proof consists of a reduction to general statements on entire functions, Theorem~\ref{thm:entire} and Corollary~\ref{cor:poly}, and a proof of these statements, where the main tool is topological Galois theory. The reduction uses only the following properties of the optimization problem. The first-order optimality condition of
the first controller has the form $F(v)=x$, where $F$ is an entire function of finite order that is real-valued, unbounded and at most of polynomial growth on the half-line $(0,\infty)$, and the function $R$ grows at most quadratically on the real axis. By Corollary~\ref{cor:poly}, a solution $v$ of such an equation can be a simple function of $x$ only if $F$ is a polynomial, and by the growth of $R$ its degree is then one. This is the basis of the extensions in Section~\ref{sec:general} to systems with several controllers and to initial states that are not Gaussian. For non-Gaussian initial states with a finite second moment and without atoms, the affine case does not occur.

All results on the first controller and Theorem~\ref{thm:entire} are proved completely in this paper, except for classical results from textbooks, among them the uniformization theorem for Riemann surfaces, the Denjoy--Carleman--Ahlfors theorem and the growth theorem for univalent functions. Theorem~\ref{thm:second} depends, in addition, on Hardy's theorem \cite{Hardy1912}, and Remark~\ref{rem:hardyalg} on properties of maximal Hardy fields quoted from \cite{Aschenbrenner2025}.
The results of the recent manuscripts \cite{AstraZhang2026,Ganz2026,LiChatGPT2026,LuLi2026v1,LuLi2026v2} are not used in the proofs. Some arguments are taken from these manuscripts, as indicated in Section~\ref{sec:related}. The statement that affine controllers are optimal for $k\ge k_\sigma$ is quoted from \cite{LuLi2026v2} and is not proved here. The existence of optimal controllers is quoted from \cite{Witsenhausen1968,WuVerdu2011,ZhuBasar2026}.

We conclude with some open problems.
\begin{enumerate}[label=(\arabic*)]
\item \emph{Entire functions with simple local inverses.} Theorem~\ref{thm:entire} gives a necessary condition, which is not sufficient; see Example~\ref{ex:lambert}. It would be interesting to determine all entire functions with a simple local inverse. All nonconstant polynomials have this property by part~\ref{Sv} of Definition~\ref{def:simple}, and so do
all compositions of polynomials, exponential functions and cosine functions. The decomposition in Proposition~\ref{prop:layers} may be a starting point.
\item \emph{Other multivalued functions.} The Lambert function is not simple; see Example~\ref{ex:lambert}. Theorem~\ref{thm:first} does not exclude expressions that contain the Lambert function or other multivalued functions which are not simple. A partial result is contained in \cite[Theorem~13.1]{Ganz2026}. It covers functions with finitely many singular points, for example the Lambert function $W(x)$ itself, but not, for example, the function $W(e^x)$.
\item \emph{The number of jumps.} It would be interesting to know whether every optimal signal that is not affine has infinitely many jumps. The results in \cite[Theorem~4.2]{AstraZhang2026} and \cite[Theorem~6.1 and Section~6.8]{Ganz2026} cover only a part of the parameters. By Lemma~\ref{lem:affine}\ref{Aa}, the function $F$ has infinitely many
critical values whenever $t$ is not affine. However, these critical values can be complex, and they need not be related to jumps.
\item \emph{The second controller on bounded intervals.} Theorem~\ref{thm:hardy} concerns the behavior of $u_2$ for large $y$. It does not exclude an expression in the class $\cL$ that is valid on a bounded interval. For example, the entire function $\sum_{n\ge0}y^n/(2n)!$ is equal to
$\cosh\sqrt y$ for $y>0$ and to $\cos\sqrt{-y}$ for $y<0$. So a function can have an expression of this kind on one interval and oscillate on another. For elementary functions, \cite[Theorem~13.1]{Ganz2026} states a nonexistence result which also covers bounded intervals. We do not know of such a result
for larger classes, for example if antiderivatives are admitted in addition.
\item \emph{Other control problems.} An extension of Theorem~\ref{thm:entire} to meromorphic functions would apply to problems in which the second controller has to estimate the initial state; see Section~\ref{sec:limitations}. For vector-valued states, one would need a corresponding result for systems of equations in several complex variables. For
systems with more than two controllers, it is open for which weights an optimal first controller is affine, and whether the strategies of the other controllers can have closed-form expressions.
\end{enumerate}

\section*{Acknowledgement}

The idea of proving a Liouville-type theorem for Witsenhausen's counterexample and its extension is due to the authors. The results were
developed with extensive use of the AI system Claude (Claude Opus 5.6, Anthropic).
\appendix
\section{Proof of Theorem~\ref{thm:khovanskii}}\label{app:khovanskii}

The proof follows the ideas of \cite{Khovanskii1995}. If $g$ is a germ, then every germ that is obtained from $g$ by analytic continuation along some path is called a \emph{branch} of $g$.

\subsection{Almost solvable pairs}

\begin{lemma}\label{lem:pairs}
Let $(G,U)$ be an almost solvable pair.
\begin{enumerate}[label=\textup{(\alph*)},nosep]
\item\label{pa} If $V$ is a subgroup of $G$ with $U\subset V$, then $(G,V)$ is almost solvable.
\item\label{pb} If $f:G'\to G$ is a homomorphism, then $(G',f^{-1}(U))$ is almost solvable.
\item\label{pc} If $f:G\to G'$ is a surjective homomorphism, then $(G',f(U))$ is almost solvable.
\item\label{pd} If $U'$ is a subgroup of $U$ such that $(U,U')$ is almost solvable, then $(G,U')$ is almost solvable.
\item\label{pe} If $V$ is a subgroup of $G$ such that $(G,V)$ is almost solvable, then $(G,U\cap V)$ is almost solvable.
\end{enumerate}
\end{lemma}
\begin{proof}
Let $G=K_0\supset\dots\supset K_m$ be a chain as in \eqref{eq:tower}. Part~\ref{pa} is obvious. For \ref{pb} and \ref{pc} we use the groups $f^{-1}(K_i)$ and $f(K_i)$, respectively. The quotient $f^{-1}(K_{i-1})/f^{-1}(K_i)$ is isomorphic to a subgroup of $K_{i-1}/K_i$, and $f(K_{i-1})/f(K_i)$ is isomorphic to a quotient of $K_{i-1}/K_i$.
Hence all these groups are abelian or finite. To prove \ref{pd}, we apply \ref{pb} to the pair $(U,U')$ and the inclusion $K_m\to U$. So the pair $(K_m,K_m\cap U')$ is almost solvable. A chain for this pair starts with $K_m$ and can be appended to the chain $K_0\supset\dots\supset K_m$. To prove \ref{pe}, we apply \ref{pb} to the pair $(G,V)$
and the inclusion $U\to G$. So the pair $(U,U\cap V)$ is almost solvable, and the assertion follows from \ref{pd}.
\end{proof}

\begin{lemma}\label{lem:dense}
Let $\Gamma$ be a group of permutations of a set $\Omega$, let $\omega\in\Omega$, and let $\Gamma'$ be a subgroup of $\Gamma$ with the following property. For every $s\in\Gamma$ and every finite set $E\subset\Omega$ there is an $s'\in\Gamma'$ which coincides with $s$ on $E$. If the pair $(\Gamma',\Gamma'_\omega)$ is almost solvable, then so is $(\Gamma,\Gamma_\omega)$.
\end{lemma}
\begin{proof}
For a subset $U$ of $\Gamma'$ let $\overline U$ be the set of all $s\in\Gamma$ such that for every finite set $E\subset\Omega$ there is an $s'\in U$ which coincides with $s$ on $E$. By assumption, $\overline{\Gamma'}=\Gamma$. Let $U$ be a normal subgroup of a subgroup $V$ of $\Gamma'$. If $s,r\in\Gamma$ are given, then on every finite set the products $sr$ and $srs^{-1}$ and the inverse
$s^{-1}$ depend only on the values of $s$, $r$ on certain finite sets. It follows that $\overline U$ and $\overline V$ are groups, that $\overline U$ is a normal subgroup of $\overline V$, and that $\overline V/\overline U$ is abelian if $V/U$ is abelian, because then the commutators of elements of $\overline V$ belong to $\overline U$.

If $V/U$ is finite, then $\overline V/\overline U$ is finite. Indeed, let $V$ be the union of the cosets $v_1U,\dots,v_pU$, and let $s\in\overline V$. Then there is an $l$ such that for every finite set $E$ there is an $s'\in v_lU$ which coincides with $s$ on $E$. Otherwise, for every $l$ there would be a finite set $E_l$ for which this is not true, and the assumption
$s\in\overline V$ would be violated for the union of $E_1,\dots,E_p$. This implies $v_l^{-1}s\in\overline U$. So $\overline V$ is the union of the cosets $v_1\overline U,\dots,v_p\overline U$.

Hence, if $\Gamma'=K_0\supset\dots\supset K_m$ is a chain as in \eqref{eq:tower} with $K_m\subset\Gamma'_\omega$, then $\Gamma=\overline{K_0}\supset\dots\supset\overline{K_m}$ is a chain of the same kind. Its last group is contained in $\Gamma_\omega$, as one sees by taking $E=\{\omega\}$.
\end{proof}

\subsection{Continuation along neighboring paths}

\begin{lemma}\label{lem:near}
Suppose that a germ $g$ can be continued along a path $\gamma$. Then there is a number $\rho>0$ with the following property. If $\gamma'$ is a path with the same initial point and the same end point as $\gamma$, and if $|\gamma'(\tau)-\gamma(\tau)|<\rho$ for all $\tau\in[0,1]$, then $g$ can be continued
along $\gamma'$, and the continuations along $\gamma$ and $\gamma'$ lead to the same germ.
\end{lemma}
\begin{proof}
Let $g_\tau$ be the germs in the definition of the continuation along $\gamma$. By compactness of $[0,1]$, there is a $\rho>0$ such that the power series of every $g_\tau$ converges in the disc with center $\gamma(\tau)$ and radius $\rho$. Let $g'_\tau$ be the germ at $\gamma'(\tau)$ of the function that is
defined in this disc by the power series of $g_\tau$. If $\tau$ and $\tau'$ are sufficiently close to each other, then the functions defined by the power series of $g_\tau$ and $g_{\tau'}$ coincide on the intersection of the two discs. Hence the germs $g'_\tau$ form a continuation of $g$ along $\gamma'$, and
$g'_1=g_1$.
\end{proof}

\begin{lemma}\label{lem:zeros}
Let $g$ be a germ, and let $c\in\C$. If $g$ is not constant with value $c$, then the set of all points at which some branch of $g$ has the value $c$ is finite or countable.
\end{lemma}
\begin{proof}
We call a point rational if its real part and its imaginary part are rational. Let $d$ be a rational point. By Lemma~\ref{lem:near}, every branch of $g$ at $d$ can be obtained by continuation along a polygonal path which starts at the initial point of $g$ and whose other vertices are rational. There are only countably many
paths of this kind. Hence there are at most countably many pairs $(d,\hat g)$ which consist of a rational point $d$ and a branch $\hat g$ of $g$ at $d$.

Now let $\tilde g$ be a branch of $g$ at a point $x$ with $\tilde g(x)=c$. Choose a rational point $d$ whose distance from $x$ is less than half the radius of convergence of the power series of $\tilde g$. The function defined by this power series has a germ $\hat g$ at $d$. This germ is a branch of $g$, and $x$ belongs to the disc
of convergence of $\hat g$. By the identity theorem, $\hat g$ is not constant with value $c$, since $g$ does not have this property. So $\hat g$ takes the value $c$ at most at countably many points of its disc of convergence. So $x$ belongs to one of countably many countable sets.
\end{proof}

\subsection{Monodromy of simple germs}

Let $P\subset\C$ be finite or countable, and let $x\in\C\setminus P$. We denote by $\mathcal O(x,P)$ the set of all germs at $x$ that can be continued along every path in $\C\setminus P$ with initial point $x$. The continuation along a closed path in $\C\setminus P$ with initial and end point $x$ maps $\mathcal O(x,P)$ to itself, and the
continuation along the reversed path is the inverse map. So every such path induces a permutation of $\mathcal O(x,P)$. These permutations form a group, which we denote by $\mathcal M(x,P)$. If two germs are continued, then their sum, their product and their derivatives are continued as well. Hence every $\psi\in\mathcal M(x,P)$ satisfies
\begin{equation}\label{eq:auto}
\psi(f_1+f_2)=\psi(f_1)+\psi(f_2),\quad\ \psi(f_1f_2)=\psi(f_1)\psi(f_2),\quad\ \psi(f')=\psi(f)',\quad\ \psi(a)=a
\end{equation}
for all $f_1,f_2,f\in\mathcal O(x,P)$ and all constants $a\in\C$. In this respect, $\mathcal M(x,P)$ is an analogue of a Galois group. For $f\in\mathcal O(x,P)$ let $\mathcal M_f(x,P)$ be the subgroup of all $\psi\in\mathcal M(x,P)$ with $\psi(f)=f$.

If $P\subset P'$ and $x\notin P'$, where $P'$ is finite or countable, then $\mathcal O(x,P)\subset\mathcal O(x,P')$. The restriction of the elements of $\mathcal M(x,P')$ to $\mathcal O(x,P)$ defines a homomorphism
\begin{equation}\label{eq:enlarge}
\mathcal M(x,P')\to\mathcal M(x,P).
\end{equation}

A path $\gamma$ is called \emph{admissible} for $P$ if $\gamma(\tau)\notin P$ for $0<\tau\le1$. The initial point $\gamma(0)$ may belong to $P$.

\begin{definition}
Let $g$ be a germ at $x_*$, and let $P\subset\C$ be finite or countable. We say that $g$ is \emph{tame outside} $P$ if the following conditions are satisfied.
\begin{enumerate}[label=\textup{(\Alph*)},nosep]
\item\label{TA} The germ $g$ can be continued along every path with initial point $x_*$ that is admissible for $P$. The germs that are obtained in this way are called the \emph{$P$-branches} of $g$.
\item\label{TB} For every $x\in\C\setminus P$ and every $P$-branch $\tilde g$ of $g$ at $x$, the pair $(\mathcal M(x,P),\mathcal M_{\tilde g}(x,P))$ is almost solvable.
\end{enumerate}
\end{definition}

By \ref{TA}, the $P$-branches at $x$ belong to $\mathcal O(x,P)$. If $g$ is tame outside $P$ and if $P\subset P'$, where $P'$ is finite or countable, then $g$ is also tame outside $P'$. Indeed, every $P'$-branch $\tilde g$ of $g$ is a $P$-branch, and $\mathcal M_{\tilde g}(x,P')$ is the preimage of $\mathcal M_{\tilde g}(x,P)$ under the homomorphism \eqref{eq:enlarge}. So
\ref{TB} follows from Lemma~\ref{lem:pairs}\ref{pb}. In particular, finitely many germs that are tame outside certain sets are tame outside the union of these sets.

\begin{proposition}\label{prop:type}
For every simple germ $g$ there is a finite or countable set $P$ such that $g$ is tame outside $P$.
\end{proposition}
\begin{proof}
We prove this successively for the germs in the sequence in Definition~\ref{def:simple}. So let $g$ be one of these germs, and suppose that the assertion holds for all earlier germs in the sequence. We consider the five cases of the definition.

(i) Let $g$ be the germ of a building block $b:\C\setminus P\to\C$. The continuation of $g$ along a path in $\C\setminus P$ consists of the germs of $b$ at the points of the path. In particular, all elements of $\mathcal M(x,P)$ fix the germ of $b$ at $x$. Hence $g$ is tame outside $P$.

(ii) Let $g$ be the sum, the difference, the product or the quotient of two earlier germs $g_1$ and $g_2$. We may assume that $g_1$ and $g_2$ are tame outside the same set $P$. In the case of a quotient, we add to $P$ all points at which some branch of the denominator $g_2$ has the value $0$. By Lemma~\ref{lem:zeros}, the resulting set is
finite or countable. Then every $P$-branch $\tilde g$ of $g$ at $x$ is obtained from $P$-branches $\tilde g_1$ and $\tilde g_2$ by the same arithmetic operation. An element of $\mathcal M(x,P)$ that fixes $\tilde g_1$ and $\tilde g_2$ also fixes $\tilde g$ by \eqref{eq:auto}. So \ref{TB} follows from Lemma~\ref{lem:pairs}\ref{pe} and~\ref{pa}.

(iii) Let $g=g_2\circ g_1$, where $g_1$ is tame outside $P_1$ and $g_2$ is tame outside $P_2$. If $g_1$ is constant, then $g$ is constant, and hence $g$ is the germ of a building block. Otherwise, let $P$ be the union of $P_1$ and the set of all points at which some branch of $g_1$ has a value in $P_2$. By Lemma~\ref{lem:zeros},
$P$ is finite or countable. We show that $g$ is tame outside $P$.

Let $\gamma$ be an admissible path for $P$ which starts at the initial point of $g_1$. The values of the continuation of $g_1$ along $\gamma$ form a path, which starts at the initial point of $g_2$ and is admissible for $P_2$. So $g_2$ can be continued along this path, and the compositions of the corresponding germs form a
continuation of $g$ along $\gamma$. This proves \ref{TA}. It also shows that every $P$-branch of $g$ at a point $x$ has the form $\tilde g=\tilde g_2\circ\tilde g_1$, where $\tilde g_1$ is a $P$-branch of $g_1$ at $x$ and $\tilde g_2$ is a $P_2$-branch of $g_2$ at $y=\tilde g_1(x)$.

Let $\mathcal K=\mathcal M_{\tilde g_1}(x,P)$. Since $g_1$ is tame outside $P$, the pair $(\mathcal M(x,P),\mathcal K)$ is almost solvable. Let $\psi\in\mathcal K$ be induced by the closed path $\alpha$. The continuation of $\tilde g_1$ along $\alpha$ leads back to $\tilde g_1$. So its values form a closed path $\alpha_*$ in $\C\setminus P_2$ with initial and end point $y$. Let
$\psi_*$ be the element of $\mathcal M(y,P_2)$ that is induced by $\alpha_*$. For every $f\in\mathcal O(y,P_2)$ the germ $f\circ\tilde g_1$ belongs to $\mathcal O(x,P)$, and
\begin{equation}\label{eq:push}
\psi(f\circ\tilde g_1)=\psi_*(f)\circ\tilde g_1 .
\end{equation}
Since $\tilde g_1$ is not constant, it maps every neighborhood of $x$ onto a neighborhood of $y$. Hence $\psi_*(f)$ is determined by \eqref{eq:push}. This shows that $\psi_*$ depends only on $\psi$ and not on the choice of the path $\alpha$, and that $\psi\mapsto\psi_*$ is a homomorphism from $\mathcal K$ to $\mathcal M(y,P_2)$. By \ref{TB} for $g_2$ and
Lemma~\ref{lem:pairs}\ref{pb}, the preimage $\mathcal K'$ of $\mathcal M_{\tilde g_2}(y,P_2)$ under this homomorphism has the property that $(\mathcal K,\mathcal K')$ is almost solvable. By \eqref{eq:push} with $f=\tilde g_2$, every element of $\mathcal K'$ fixes $\tilde g$. So \ref{TB} follows from Lemma~\ref{lem:pairs}\ref{pd} and~\ref{pa}.

(iv) If $g$ is the derivative of an earlier germ that is tame outside $P$, then $g$ is tame outside $P$ by \eqref{eq:auto} and Lemma~\ref{lem:pairs}\ref{pa}. Now let the derivative $f=g'$ be an earlier germ which is tame outside $P$. The continuation of $f$ along an admissible path can be integrated along this path. This proves \ref{TA} for $g$, and it shows that the
derivative of a $P$-branch of $g$ is a $P$-branch of $f$. Let $\tilde g$ be a $P$-branch of $g$ at $x$, and let $\mathcal K$ be the subgroup of $\mathcal M(x,P)$ that fixes $\tilde g'$. By assumption, the pair $(\mathcal M(x,P),\mathcal K)$ is almost solvable. For $\psi\in\mathcal K$ we have $\psi(\tilde g)'=\psi(\tilde g')=\tilde g'$. Hence
$\psi(\tilde g)=\tilde g+a(\psi)$ with a constant $a(\psi)\in\C$, and \eqref{eq:auto} yields $a(\psi_1\psi_2)=a(\psi_1)+a(\psi_2)$. So $a$ is a homomorphism from $\mathcal K$ to the additive group $\C$, and its kernel $\mathcal K'$ is a normal subgroup of $\mathcal K$ with abelian quotient. The elements of $\mathcal K'$ fix $\tilde g$. So \ref{TB} follows
from Lemma~\ref{lem:pairs}\ref{pd} and~\ref{pa}.

(v) Let $a_0g^n+a_1g^{n-1}+\dots+a_n=0$, where $a_0,\dots,a_n$ are earlier germs at the point $x_*$, which are not all equal to zero. We may assume that $a_0,\dots,a_n$ are tame outside the same set $P_1$. Let $\mathcal A$ be the set of all polynomial expressions in $a_0,\dots,a_n$ with complex coefficients. By (i) and (ii), its elements are tame outside $P_1$. A product
of two nonzero elements of $\mathcal A$ is not zero. There are polynomials $f(X)=b_0X^p+b_1X^{p-1}+\dots+b_p$ with coefficients in $\mathcal A$, $b_0\ne0$ and $f(g)=0$. One of them is obtained from $a_0X^n+a_1X^{n-1}+\dots+a_n$ by omitting the leading terms with coefficient zero. Among all these polynomials we choose one with the smallest possible degree $p$. Then $p\ge1$, since for $p=0$
we would have $b_0=f(g)=0$.

The polynomial $f$ and its derivative $f'$ with respect to $X$ have no common divisor of positive degree over the field of fractions of $\mathcal A$. Indeed, if $f=f_1f_2$, where $f_1$ is a common divisor of $f$ and $f'$ of positive degree, then the degrees of $f_1$ and $f_2$ are smaller than $p$, and $g$ is a zero of $f_1$ or of $f_2$. After multiplication by a common denominator of the
coefficients, this contradicts the choice of $p$. By the Euclidean algorithm, there are polynomials $e_1,e_2$ with coefficients in $\mathcal A$ and an element $d\ne0$ of $\mathcal A$ with
\begin{equation}\label{eq:bezout}
e_1f+e_2f'=d .
\end{equation}
Let $P$ be the union of $P_1$ and the set of all points at which some branch of $b_0$ or of $d$ has the value $0$. By Lemma~\ref{lem:zeros}, $P$ is finite or countable. We show that $g$ is tame outside $P$.

Let $\gamma$ be an admissible path for $P$ with initial point $x_*$. The germs $a_0,\dots,a_n$ can be continued along $\gamma$, and this yields continuations of the coefficients of $f$, $e_1$, $e_2$ and of $d$. Let $f_\tau$ be the polynomial with the continued coefficients at $\gamma(\tau)$. Let $0<\tau\le1$. The values of the continuations of $b_0$ and $d$ at $\gamma(\tau)$ are not zero. By
\eqref{eq:bezout}, which is preserved by the continuation, the polynomial $f_\tau$ has $p$ different zeros at the point $\gamma(\tau)$. By the implicit function theorem, there are exactly $p$ germs at $\gamma(\tau)$ which are zeros of $f_\tau$. They are the germs of $p$ analytic functions in a neighborhood of $\gamma(\tau)$, whose germs at $\gamma(\tau')$ are the zeros of $f_{\tau'}$ for all
$\tau'$ close to $\tau$. Hence each of these germs can be continued along $\gamma$ on the interval $(0,1]$. For small $\tau>0$, the germ of $g$ at $\gamma(\tau)$ is one of the zeros of $f_\tau$. So $g$ can be continued along $\gamma$. This proves \ref{TA}. It also shows that every $P$-branch $\tilde g$ of $g$ at a point $x$ is one of $p$ germs in $\mathcal O(x,P)$ that are the zeros of a
polynomial $\tilde f$, whose coefficients are $P$-branches of $b_0,\dots,b_p$ at $x$.

Let $\mathcal K$ be the subgroup of all elements of $\mathcal M(x,P)$ that fix the coefficients of $\tilde f$. By Lemma~\ref{lem:pairs}\ref{pe}, the pair $(\mathcal M(x,P),\mathcal K)$ is almost solvable. By \eqref{eq:auto}, the elements of $\mathcal K$ permute the $p$ zeros of $\tilde f$. The elements that fix all zeros form a normal subgroup $\mathcal K'$ of $\mathcal K$, and $\mathcal K/\mathcal K'$ is
finite, because it is isomorphic to a group of permutations of $p$ elements. Since the elements of $\mathcal K'$ fix $\tilde g$, \ref{TB} follows from Lemma~\ref{lem:pairs}\ref{pd} and~\ref{pa}.
\end{proof}

\subsection{Conclusion}

Let $g$ be a simple germ at a point $x_1$ with $F(g(x))=x$ near $x_1$, and let $v_1=g(x_1)$. Then $F'(v_1)g'(x_1)=1$, and hence $F'(v_1)\ne0$. By Proposition~\ref{prop:type}, $g$ is tame outside a finite or countable set $P$. For $v\in\C$ with $F'(v)\ne0$ let $g^v$ be the local inverse of $F$ at the point $F(v)$ with
value $v$. So $g=g^{v_1}$. If $\beta$ is a path that contains no critical points of $F$, then the germs $g^{\beta(\tau)}$ form a continuation of $g^{\beta(0)}$ along the path $F\circ\beta$.

\emph{The set $A$ is finite or countable.} There are at most countably many critical values. So it suffices to show that every finite asymptotic value $a$ of $F$ belongs to $P$. Suppose that $a\notin P$. Let $P'$ be the set of all critical points of $F$ and all points $v$ with $F(v)\in P$. This set is finite or countable. There is a continuous curve $\beta:[0,1)\to\C$ with $\beta(0)=v_1$ and
$\beta(\tau)\notin P'$ for $\tau>0$ such that $\beta(\tau)\to\infty$ and $F(\beta(\tau))\to a$ as $\tau\to1$. To obtain $\beta$, we join $v_1$ with the initial point of a curve as in Definition~\ref{def:asymptotic} and apply Lemma~\ref{lem:countable} to successive compact parts of the resulting curve, with a precision $\varepsilon$ that tends to zero sufficiently fast. The curve is not constant near $\tau=1$ and hence contains uncountably many points there. So the end points of these parts can be chosen outside $P'$. If
$v_1\in P'$, we apply the lemma to $P'\setminus\{v_1\}$ instead of $P'$ and remove the part of the curve before its last visit to $v_1$. The path $\gamma$ with $\gamma(\tau)=F(\beta(\tau))$ for $\tau<1$ and $\gamma(1)=a$ is admissible for $P$. By \ref{TA}, $g$ can be continued along $\gamma$. For $\tau<1$, the value of the continuation at $\gamma(\tau)$ is
$\beta(\tau)$. Hence $\beta(\tau)$ has a finite limit as $\tau\to1$. This is a contradiction.

\emph{The pair $(\Gamma,\Gamma_\omega)$ is almost solvable.} Let $\widehat P=A\cup P$. The germ $g$ is tame outside $\widehat P$. The assertion does not depend on the choice of the base point. Indeed, a path in $\C\setminus A$ between two base points defines a bijective map between the corresponding sets of solutions, which transforms the monodromy groups and the stabilizers into each other. So we may choose the base point $x_0\in F(\C)$ outside the finite or
countable set $\widehat P$. Let $\omega\in\Omega$. As above, there is a path $\beta$ from $v_1$ to $\omega$ such that, for $\tau>0$, $\beta(\tau)$ is not a critical point and
$F(\beta(\tau))\notin\widehat P$. The path $F\circ\beta$ is admissible for $\widehat P$. So $g^\omega$ is a $\widehat P$-branch of $g$ at $x_0$, and by \ref{TB} the pair $(\mathcal M(x_0,\widehat P),\mathcal M_{g^\omega}(x_0,\widehat P))$ is almost solvable.

Let $\Gamma'$ be the group of all elements of $\Gamma$ that are induced by closed paths in $\C\setminus\widehat P$. The continuation of $g^{\omega'}$ along a closed path $\gamma$ with initial and end point $x_0$ leads to $g^{\gamma\cdot\omega'}$ for every $\omega'\in\Omega$. Therefore every $\psi\in\mathcal M(x_0,\widehat P)$ determines an element $s\in\Gamma'$ such that
$\psi(g^{\omega'})=g^{s(\omega')}$ for all $\omega'\in\Omega$, and $\psi\mapsto s$ is a surjective homomorphism from $\mathcal M(x_0,\widehat P)$ to $\Gamma'$. The image of $\mathcal M_{g^\omega}(x_0,\widehat P)$ is $\Gamma'_\omega$. By Lemma~\ref{lem:pairs}\ref{pc}, the pair $(\Gamma',\Gamma'_\omega)$ is almost solvable.

Finally, we apply Lemma~\ref{lem:dense}. Let $s\in\Gamma$ be induced by the closed path $\gamma$ in $\C\setminus A$, and let $E\subset\Omega$ be finite. By Lemma~\ref{lem:near}, the continuation of the germs $g^{\omega'}$ with $\omega'\in E$ along every closed path with initial and end point $x_0$ that is sufficiently close to $\gamma$ leads to the same result as the continuation along $\gamma$.
By Lemma~\ref{lem:countable}, there is such a path in $\C\setminus\widehat P$. It induces an element of $\Gamma'$ that coincides with $s$ on $E$. So the assumption of Lemma~\ref{lem:dense} is satisfied, and the pair $(\Gamma,\Gamma_\omega)$ is almost solvable. This completes the proof of Theorem~\ref{thm:khovanskii}. \qed

\begin{remark}[Expressions without polynomial equations]\label{rem:explicit}
Suppose that property~\ref{Sv} of Definition~\ref{def:simple} is not used for the germ $g$. Then $\Gamma$ is solvable, and its derived length can be estimated as follows. Building blocks have the number $m=0$. An arithmetic operation leads to the maximum of the two numbers, a composition to their sum, a differentiation does not change the number, and an integration increases it by one. For example, the
logarithm and the powers $x^\alpha$ have $m=1$. The proof of Proposition~\ref{prop:type} shows that, for every $P$-branch $\tilde g$ of a germ with the number $m$, the group $\mathcal M^{(m)}(x,P)$ in the derived series of $\mathcal M(x,P)$ fixes $\tilde g$. Hence $\Gamma'^{(m)}=\{1\}$, and $\Gamma^{(m)}=\{1\}$ follows, because on every finite set each element of
$\Gamma^{(m)}$ coincides with an element of $\Gamma'^{(m)}$. By Theorem~\ref{thm:count}\ref{Ca}, a function with the number $m$ can be a local inverse only of entire functions with at most $4m$ critical values.
\end{remark}

\section{Proof of Proposition~\ref{prop:layers}}\label{app:layers}

We use the notation and the assumptions of Section~\ref{sec:solvable}. In particular, $A$ is finite or countable, and a chain of subgroups \eqref{eq:chain} with $k\ge1$ is given. A point $v\in\C$ is called \emph{regular} if $F(v)\notin A$. All points outside the countable
set $F^{-1}(A)$ are regular, and $F'(v)\ne0$ at every regular point.

\subsection{Equivalent points}

Let $0\le i\le k$, and let $\Lambda_i(\omega_0)=\{h(\omega_0):h\in\Lambda_i\}$. For $\omega,\omega'\in\Omega$ we write $\omega\sim_i\omega'$ if there is an element $g\in\Gamma$ such that $g(\omega)$ and $g(\omega')$ belong to $\Lambda_i(\omega_0)$. To study this relation, we use the following fact:
\begin{equation}\label{eq:orbit}
\text{if }g\in\Gamma\text{ maps an element of }\Lambda_i(\omega_0)\text{ to an element of }\Lambda_i(\omega_0),\text{ then }g\in\Lambda_i .
\end{equation}
Indeed, let $g(h(\omega_0))=h'(\omega_0)$ with $h,h'\in\Lambda_i$. Then $h'^{-1}gh$ belongs to $\Gamma_{\omega_0}=\Lambda_k\subset\Lambda_i$, and hence $g\in\Lambda_i$.

The relation $\sim_i$ is an equivalence relation. It is reflexive because $\Gamma$ is transitive, and it is symmetric by definition. To prove that it is transitive, let $g(\omega_1),g(\omega_2)\in\Lambda_i(\omega_0)$ and $g'(\omega_2),g'(\omega_3)\in\Lambda_i(\omega_0)$. Then $g'g^{-1}$ maps $g(\omega_2)$ to $g'(\omega_2)$. By \eqref{eq:orbit},
$g'g^{-1}\in\Lambda_i$. Hence $g'(\omega_1)=(g'g^{-1})(g(\omega_1))$ also belongs to $\Lambda_i(\omega_0)$, and $\omega_1\sim_i\omega_3$. The relation is preserved by every $g'\in\Gamma$, since $gg'^{-1}$ maps $g'(\omega)$ and $g'(\omega')$ to $g(\omega)$ and $g(\omega')$. Moreover,
\begin{equation}\label{eq:class}
\omega\sim_i\omega_0\quad\text{if and only if}\quad\omega\in\Lambda_i(\omega_0) .
\end{equation}
Indeed, if $g(\omega)$ and $g(\omega_0)$ belong to $\Lambda_i(\omega_0)$, then $g\in\Lambda_i$ by \eqref{eq:orbit}, and hence $\omega\in\Lambda_i(\omega_0)$. The converse is obvious.

We extend the relation to all regular points. Let $v$ and $v'$ be regular points with $F(v)=F(v')=x$. We choose a path in $\C\setminus A$ from $x$ to $x_0$ and consider its lifts with initial points $v$ and $v'$. Their end points $\omega$ and $\omega'$ belong to $\Omega$. We
write $v\sim_iv'$ if $\omega\sim_i\omega'$. This definition does not depend on the choice of the path, since a different path leads to the end points $g'(\omega)$ and $g'(\omega')$ with some $g'\in\Gamma$. The relation $\sim_i$ is an equivalence relation on the set of
regular points. It is preserved if $x$ moves along a path in $\C\setminus A$ and $v$, $v'$ move along the corresponding lifts.

Finally, for arbitrary points $v,v'\in\C$ we write $v\approx_iv'$ if there are sequences of regular points $v_n\to v$ and $v_n'\to v'$ with $v_n\sim_iv_n'$ for all $n$. By continuity, $v\approx_iv'$ implies $F(v)=F(v')$.

\subsection{Local description of the relation}\label{app:local}

Let $v_0,v_0'\in\C$ with $F(v_0)=F(v_0')=x$. By \eqref{eq:normal}, where we use the coordinate $x'\mapsto x'-x$ near the point $x$, there are local coordinates $z$ near $v_0$ and $z'$ near $v_0'$, equal to zero at these points, such that $F=x+z^e$ near $v_0$ and $F=x+(z')^{e'}$ near $v_0'$. For $v$ near $v_0$ and $v'$ near $v_0'$, the
equation $F(v)=F(v')$ is equivalent to $z^e=(z')^{e'}$. Let $d$ be the greatest common divisor of $e$ and $e'$. The equation $z^e=(z')^{e'}$ holds if and only if $z^{e/d}=\xi\,(z')^{e'/d}$ for one of the $d$ numbers $\xi$ with $\xi^d=1$. For fixed $\xi$, the
solutions form a disc, which is parametrized by
\[
\tau\ \mapsto\ (z,z')=\bigl(\tau^{e'/d},\ \zeta\,\tau^{e/d}\bigr),\qquad\text{where }\zeta\text{ is a number with }\zeta^{e'/d}=\xi^{-1}.
\]
Hence the pairs $(v,v')$ close to $(v_0,v_0')$ with $F(v)=F(v')$ form $d$ discs, which have only the point $(v_0,v_0')$ in common. For example, let $F(v)=(v^2-1)^2$, $v_0=1$ and $v_0'=-1$. Then $e=e'=d=2$. One disc consists of the pairs $(v,-v)$, and the other one of the pairs
$(v,-\sqrt{2-v^2})$ with $v$ close to $1$.

Consider one of these discs, and remove from it all pairs with $F(v)\in A$. These pairs form an at most countable set. By Lemma~\ref{lem:countable}, any two of the remaining pairs can be joined by a path that consists of remaining pairs. Along such a path the relation $\sim_i$ is
preserved. So the relation $v\sim_iv'$ holds either for all remaining pairs on the disc or for none of them. In the first case the disc is called \emph{good}. It follows that, for pairs close to $(v_0,v_0')$, the relation $v\approx_iv'$ holds if and only if $(v,v')$ belongs to a
good disc. This has the following consequences.
\begin{enumerate}[label=(\roman*),nosep]
\item\label{loc1} If $v$ and $v'$ are regular, then $v\approx_iv'$ is equivalent to $v\sim_iv'$. In this case $e=e'=1$, and there is only one disc.
\item\label{loc2} If $v_0\approx_iv_0'$, then for every $v$ close to $v_0$ there is a point $v'$ close to $v_0'$ with $v\approx_iv'$. Indeed, there is a good disc, and $\tau^{e'/d}$ takes all sufficiently small values.
\item\label{loc3} The set of all pairs $(v,v')$ with $v\approx_iv'$ is a closed subset of $\C\times\C$.
\end{enumerate}

The relation $\approx_i$ is an equivalence relation. Only the transitivity has to be proved. Let $v_1\approx_iv_2$ and $v_2\approx_iv_3$. By \ref{loc2}, for every regular point $u_2$ close to $v_2$ there are points $u_1$ close to $v_1$ and $u_3$ close to $v_3$ with
$u_1\approx_iu_2$ and $u_2\approx_iu_3$. Since $F(u_1)=F(u_2)=F(u_3)$, all three points are regular. By \ref{loc1} and the transitivity of $\sim_i$ we obtain $u_1\sim_iu_3$. If $u_2$ converges to $v_2$, then $u_1$ and $u_3$ converge to $v_1$ and $v_3$. Hence
$v_1\approx_iv_3$.

\subsection{\texorpdfstring{The surfaces $\cS_i$}{The surfaces}}

Let $\cS_i$ be the set of all equivalence classes of the relation $\approx_i$, and let $\pi_i:\C\to\cS_i$ be the map that assigns to every point its class. We call a subset of $\cS_i$ open if its preimage under $\pi_i$ is an open subset of $\C$. This defines a topology on $\cS_i$, the
\emph{quotient topology}, for which $\pi_i$ is continuous. It follows from \ref{loc2} that $\pi_i$ maps open sets to open sets. Together with \ref{loc3} this implies that $\cS_i$ is a Hausdorff space. Indeed, if $\pi_i(v)\ne\pi_i(v')$, then by \ref{loc3} there are neighborhoods $U$ of
$v$ and $U'$ of $v'$ such that no point of $U$ is equivalent to a point of $U'$. Then $\pi_i(U)$ and $\pi_i(U')$ are disjoint open sets. As the image of $\C$, the space $\cS_i$ is connected.

We now define local coordinates on $\cS_i$. Let $v_0\in\C$, let $z$ be a coordinate near $v_0$ with $F=x+z^e$, and let $D$ be a small disc around $v_0$ in this coordinate. If two points of $D$ with the coordinates $z$ and $z'$ are equivalent, then $z'=\zeta z$ with $\zeta^e=1$. By
Section~\ref{app:local} with $v_0'=v_0$, the set of all numbers $\zeta$ that occur does not depend on $z\ne0$. Since $\approx_i$ is an equivalence relation, this set is a group. So it consists of all $m$-th roots of unity for some divisor $m$ of $e$. Hence two points of $D$ are
equivalent if and only if they have the same value of $w=z^m$. Therefore $w$ can be used as a local coordinate on $\pi_i(D)$. In this coordinate, $\pi_i$ has the form $z\mapsto z^m$, and $F=x+w^{e/m}$.

Let $w$ and $\tilde w$ be two such coordinates which are defined on overlapping open subsets of $\cS_i$. Then $x+w^p=\tilde x+\tilde w^{\tilde p}$ on the intersection, with certain integers $p,\tilde p\ge1$. So $\tilde w$ is a continuous function of $w$, and its $\tilde p$-th power is
analytic. It follows that $\tilde w$ is an analytic function of $w$ outside the isolated zeros of $\tilde w$, and by continuity also at these zeros. Hence $\cS_i$ is a Riemann surface, and $\pi_i$ is holomorphic. Since equivalent points have the same value of $F$, there is a function
$G_i:\cS_i\to\C$ with
\[
F=G_i\circ\pi_i .
\]
In the coordinates above, $G_i=x+w^{e/m}$. So $G_i$ is holomorphic.

\emph{Proof of property \ref{La}.} We use the uniformization theorem; see, for example, \cite{Forster1981}. Its statement is as follows. For every Riemann surface $\cS$ there are a Riemann surface $\widetilde\cS$, called the \emph{universal covering} of $\cS$, in which every closed path can be contracted to a point, and a group $\Theta$ of
isomorphisms $\widetilde\cS\to\widetilde\cS$ without fixed points, except for the identity, such that $\cS$ is obtained from $\widetilde\cS$ by identifying points that are mapped to each other by elements of $\Theta$. Every point of $\widetilde\cS$ has a neighborhood which contains no two different points that are identified. The surface $\widetilde\cS$ is isomorphic to the Riemann sphere $\C\cup\{\infty\}$,
to the plane $\C$, or to the open unit disc. Moreover, every holomorphic map from $\C$ to $\cS$ is the composition of a holomorphic map from $\C$ to $\widetilde\cS$ and the projection $\widetilde\cS\to\cS$.

The surface $\cS_i$ is not compact, because $G_i$ is a nonconstant holomorphic function on it. Hence its universal covering is not the sphere. If it were the unit disc, then $\pi_i$ would be the composition of a bounded entire function and the projection. By Liouville's theorem, bounded entire
functions are constant. So $\pi_i$ would be constant, which is not the case. Therefore the universal covering is the plane. Isomorphisms of the plane without fixed points are translations. Hence $\cS_i$ is obtained from the plane by identifying points that are mapped to each other by the elements of a group of translations, and the translation vectors have no finite accumulation point. If this group is
trivial, then $\cS_i$ is isomorphic to $\C$. If it is generated by one translation $v\mapsto v+\kappa$, then $\cS_i$ is isomorphic to $\Cs$ by means of the map $v\mapsto e^{2\pi iv/\kappa}$. In the only remaining case the group is generated by two linearly independent translations, and the quotient is a
torus. This case is impossible, because a torus is compact.

\subsection{\texorpdfstring{The maps $H_i$}{The maps}}

Let $1\le i\le k$. Since $\Lambda_i\subset\Lambda_{i-1}$, points that are equivalent with respect to $\approx_i$ are also equivalent with respect to $\approx_{i-1}$. Hence there is a map
\[
H_i:\cS_i\to\cS_{i-1}\qquad\text{with}\qquad \pi_{i-1}=H_i\circ\pi_i .
\]
In the local coordinates defined above, $H_i$ has the form $w\mapsto w^p$ with an integer $p\ge1$. So it is holomorphic. It is surjective, because $\pi_{i-1}$ is surjective.

All elements of $\Omega$ are equivalent with respect to $\sim_0$, because $\Gamma$ is transitive. So $v\approx_0v'$ holds if and only if $F(v)=F(v')$. Hence we may identify $\cS_0$ with $F(\C)$ and $\pi_0$ with $F$. Different elements of $\Omega$ are not equivalent with respect to $\sim_k$, because
$\Lambda_k(\omega_0)=\{\omega_0\}$. It follows that $v\approx_kv'$ holds only for $v=v'$. Indeed, let $v_n\sim_kv_n'$ be regular points with $v_n\to v$ and $v_n'\to v'$. Then $v_n=v_n'$, and hence $v=v'$. So $\cS_k=\C$, and $\pi_k$ is the identity. We obtain
\[
F=\pi_0=H_1\circ\pi_1=H_1\circ H_2\circ\pi_2=\dots=H_1\circ H_2\circ\dots\circ H_k .
\]

\emph{Proof of property \ref{Lb}.} Let $B_i=G_{i-1}^{-1}(A)$. This is a finite or countable subset of $\cS_{i-1}$. Let $u\in\cS_i$ be a critical point of $H_i$, and choose $v$ with $\pi_i(v)=u$. Since $F=G_{i-1}\circ H_i\circ\pi_i$, the chain rule shows that $v$ is a critical point of $F$. So
$G_{i-1}(H_i(u))=F(v)\in A$, and hence $H_i(u)\in B_i$. In the same way, one sees that $G_{i-1}$ has no critical points outside $B_i$.

Let $\gamma$ be a path in $\cS_{i-1}\setminus B_i$ and let $H_i(u)=\gamma(0)$. Choose $v$ with $\pi_i(v)=u$. The path $G_{i-1}\circ\gamma$ does not meet $A$, and its initial point is $F(v)$. Let $\beta$ be its lift with respect to $F$ with $\beta(0)=v$, which exists by
Lemma~\ref{lem:follow}. We claim that $\tilde\gamma=\pi_i\circ\beta$ has the required property. The paths $H_i\circ\tilde\gamma=\pi_{i-1}\circ\beta$ and $\gamma$ have the same initial point, and $G_{i-1}$ maps both of them to the path $F\circ\beta=G_{i-1}\circ\gamma$. Since $G_{i-1}$ is
locally injective outside $B_i$, the two paths are equal. The lift $\tilde\gamma$ is unique, because $H_i$ is locally injective at all points that are not mapped to $B_i$.

\emph{Proof of property \ref{Lc}.} Let $q=\pi_{i-1}(\omega_0)$. Then $G_{i-1}(q)=F(\omega_0)=x_0$, and hence $q\notin B_i$. The set $\Omega_q=\{v\in\C:\pi_{i-1}(v)=q\}$ is a subset of $\Omega$, and by \eqref{eq:class} it is equal to $\Lambda_{i-1}(\omega_0)$. The map $\pi_i$ maps $\Omega_q$ onto $O=H_i^{-1}(q)$. Let $h,h'\in\Lambda_{i-1}$. By
\eqref{eq:class}, we have $\pi_i(h(\omega_0))=\pi_i(h'(\omega_0))$ if and only if $h^{-1}h'(\omega_0)\in\Lambda_i(\omega_0)$. By \eqref{eq:orbit}, this is equivalent to $h^{-1}h'\in\Lambda_i$. Hence
\begin{equation}\label{eq:cosets}
h\Lambda_i\ \mapsto\ \pi_i(h(\omega_0))
\end{equation}
defines a bijective map from $\Lambda_{i-1}/\Lambda_i$ to $O$.

Every $g\in\Lambda_{i-1}$ maps $\Omega_q$ to itself and induces a permutation of $O$, which maps $\pi_i(\omega)$ to $\pi_i(g(\omega))$ for $\omega\in\Omega_q$. This is well defined, because $\Gamma$ preserves the relation $\sim_i$. The map \eqref{eq:cosets} transforms the permutation $h\Lambda_i\mapsto gh\Lambda_i$ into this permutation. So it remains to prove that $Q$
consists of exactly the permutations of $O$ that are induced by the elements of $\Lambda_{i-1}$.

Let $\gamma$ be a closed path in $\cS_{i-1}\setminus B_i$ with initial and end point $q$. Then $G_{i-1}\circ\gamma$ is a closed path in $\C\setminus A$ with initial and end point $x_0$, and it defines an element $g\in\Gamma$. By the construction of the lift in the proof of property~\ref{Lb}, $g$
maps $\Omega_q$ to itself, and the permutation of $O$ induced by $\gamma$ maps $\pi_i(\omega)$ to $\pi_i(g(\omega))$. By \eqref{eq:orbit}, $g\in\Lambda_{i-1}$. Conversely, let $g\in\Lambda_{i-1}$ be defined by the closed path $\gamma'$ in $\C\setminus A$. Let $\beta$ be a lift of $\gamma'$ with initial point $\omega\in\Omega_q$. Then
$\pi_{i-1}\circ\beta$ is a closed path in $\cS_{i-1}\setminus B_i$ with initial and end point $q$, and $G_{i-1}$ maps it to $\gamma'$. By the first part of the argument, this path induces the same permutation of $O$ as $g$. This completes the proof of Proposition~\ref{prop:layers}. \qed

\section{Proof of Lemma~\ref{lem:folner}}\label{app:folner}

We first consider the action of a group on a set of cosets. Let $K$ be a subgroup of a group $G$. For $g\in G$ and a subset $U$ of $G/K$ let $gU=\{gu:u\in U\}$, where $g(g'K)=gg'K$.

\begin{lemma}\label{lem:groupfolner}
Let $G=K_0\supset K_1\supset\dots\supset K_m$ be a chain of groups such that, for $i=1,\dots,m$, $K_i$ is a normal subgroup of $K_{i-1}$ and the quotient $K_{i-1}/K_i$ is abelian or finite. Let $\Sigma\subset G$ be finite, and let $\kappa>0$. Then there is a finite nonempty set $U\subset G/K_m$ such that $|gU\setminus U|\le\kappa|U|$ for
all $g\in\Sigma$.
\end{lemma}
\begin{proof}
We use induction on $m$. For $m=0$ the set $G/K_m$ has only one element, and we choose $U=G/K_m$. We may assume that $\Sigma$ is not empty.

\emph{The case $m=1$.} If the group $G/K_1$ is finite, we choose $U=G/K_1$. Let $G/K_1$ be abelian and $\Sigma=\{g_1,\dots,g_p\}$. For $L\ge1$ let $W_L$ be the set of all elements $g_1^{a_1}g_2^{a_2}\cdots g_p^{a_p}K_1$ of $G/K_1$ with integers $0\le a_1,\dots,a_p<L$. Then $|W_1|=1$ and $|W_L|\le L^p$. There is an $L$ with
$|W_{L+1}|\le(1+\kappa)|W_L|$, since otherwise $|W_L|$ would grow at least like $(1+\kappa)^{L-1}$, which contradicts the bound $L^p$. Let $U=W_L$ for this $L$. Since $G/K_1$ is abelian, $g_lU\subset W_{L+1}$ for all $l$. As $U\subset W_{L+1}$, we obtain $|g_lU\setminus U|\le|W_{L+1}|-|W_L|\le\kappa|U|$.

\emph{Induction step.} Let $m\ge2$, and suppose that the lemma holds for all shorter chains. By the case $m=1$, there is a finite nonempty set $\overline U\subset G/K_1$ such that, for every $g\in\Sigma$, at most $\frac\kappa2|\overline U|$ elements of $g\overline U$ lie outside $\overline U$. Choose a set $V\subset G$ which contains exactly one element of each
coset in $\overline U$. If $g\in\Sigma$ and $v\in V$ satisfy $gvK_1\in\overline U$, then there are unique elements $v'\in V$ and $h(g,v)\in K_1$ with $gv=v'\,h(g,v)$. By the induction hypothesis, applied to the chain $K_1\supset\dots\supset K_m$ and the finite set of all elements $h(g,v)$, there is a finite nonempty set $W\subset K_1/K_m$ such that, for
each of these elements, at most $\frac\kappa2|W|$ elements of $h(g,v)W$ lie outside $W$.

Let $U=\{vw:v\in V,\,w\in W\}\subset G/K_m$. The coset $vw$ is a subset of the coset $vK_1$. Since different elements of $V$ belong to different cosets of $K_1$, we have $|U|=|V|\,|W|$. Let $g\in\Sigma$, and consider the elements $gvw$ of $gU$. There are at most $\frac\kappa2|V|$ elements $v\in V$ with $gvK_1\notin\overline U$. They contribute at most
$\frac\kappa2|V|\,|W|$ elements to $gU$. For all other $v$ we have $gvw=v'\,h(g,v)\,w$, and this element belongs to $U$ unless $h(g,v)w\notin W$. For each $v$ there are at most $\frac\kappa2|W|$ such elements $w$. Altogether, at most $\kappa|V|\,|W|=\kappa|U|$ elements of $gU$ lie outside $U$.
\end{proof}

\begin{proof}[Proof of Lemma~\ref{lem:folner}]
We may assume that $\Sigma$ is not empty. Let $Q=K_0\supset\dots\supset K_m$ be a chain as in \eqref{eq:tower} with $K_m\subset Q_o$, and let $U\subset Q/K_m$ be the set in Lemma~\ref{lem:groupfolner} for $\kappa=\eta/|\Sigma|$. For a coset $u=gK_m$ let $u(o)=g(o)$. This is well defined, because the elements of $K_m$ fix $o$. For $\omega\in O$ let $f(\omega)$ be the
number of elements $u\in U$ with $u(o)=\omega$, and for $n\ge1$ let
\[
E_n=\{\omega\in O:f(\omega)\ge n\} .
\]
These sets are finite, and $\sum_{n\ge1}|E_n|=\sum_{\omega\in O}f(\omega)=|U|$.

Let $g\in\Sigma$. The number of elements $u'\in gU$ with $u'(o)=\omega$ is $f(g^{-1}(\omega))$. Hence the difference $f(g^{-1}(\omega))-f(\omega)$ is at most the number of elements $u'\in gU\setminus U$ with $u'(o)=\omega$. Moreover, $\omega\in g(E_n)$ is equivalent to
$f(g^{-1}(\omega))\ge n$. We obtain
\[
\sum_{n\ge1}|g(E_n)\setminus E_n|=\sum_{\omega\in O}\max\bigl\{f(g^{-1}(\omega))-f(\omega),\,0\bigr\}\ \le\ |gU\setminus U|\ \le\ \kappa|U| .
\]
Summation over all $g\in\Sigma$ yields
\[
\sum_{n\ge1}\ \sum_{g\in\Sigma}|g(E_n)\setminus E_n|\ \le\ \kappa\,|\Sigma|\,|U|\ =\ \eta\sum_{n\ge1}|E_n| .
\]
Hence there is an $n$ with $E_n\ne\emptyset$ and $\sum_{g\in\Sigma}|g(E_n)\setminus E_n|\le\eta|E_n|$. The set $E=E_n$ has the required property.
\end{proof}

\section{Steps with finite simple groups}\label{app:simple}

This appendix contains the two parts of the proof of Theorem~\ref{thm:count}\ref{Cb} in which nonabelian finite simple groups occur. They are not needed if the monodromy group is solvable. The commutator of two elements $g$, $h$ of a group is denoted by $[g,h]=ghg^{-1}h^{-1}$.

\subsection{\texorpdfstring{Proof of Lemma~\ref{lem:chain}\ref{chainb}}{Choice of the chain}}\label{app:chain}

In this subsection, the letters $Q$, $O$, $N$, $H$ and $C$ are used in a more general sense than in Section~\ref{sec:solvable}. Let $G$ be a group with a subgroup $U$. We call a chain of subgroups $G=\Lambda_0\supset\Lambda_1\supset\dots\supset\Lambda_k=U$ \emph{suitable} if, for $i=1,\dots,k$, the group of all permutations of $\Lambda_{i-1}/\Lambda_i$ that are defined by the elements of $\Lambda_{i-1}$ has a normal subgroup which is transitive on
$\Lambda_{i-1}/\Lambda_i$ and which is abelian or a subdirect power of a finite nonabelian simple group. This is a condition on the pairs $(\Lambda_{i-1},\Lambda_i)$. So a suitable chain from $G$ to $U$ and a suitable chain from $U$ to $U'$ can be combined to a suitable chain from $G$ to $U'$. We have to find a suitable chain from $\Gamma$ to $\Gamma_{\omega_0}$.

Since the pair $(\Gamma,\Gamma_{\omega_0})$ is almost solvable, there is a chain
\begin{equation}\label{eq:refined}
\Gamma=K_0\supset K_1\supset\dots\supset K_d,\qquad K_d\subset\Gamma_{\omega_0},
\end{equation}
such that $K_j$ is a normal subgroup of $K_{j-1}$ and the quotient $K_{j-1}/K_j$ is abelian or finite for $j=1,\dots,d$. We may assume that every quotient is abelian or a finite nonabelian simple group. Indeed, if a finite quotient $K_{j-1}/K_j$ is neither abelian nor simple, then it has a normal subgroup different from $\{1\}$ and from the whole group. This
subgroup has the form $K'/K_j$ with a normal subgroup $K'$ of $K_{j-1}$, and we insert $K'$ between $K_{j-1}$ and $K_j$. The new quotients $K_{j-1}/K'$ and $K'/K_j$ have fewer elements than $K_{j-1}/K_j$. So this procedure ends after finitely many steps.

\begin{lemma}\label{lem:suitable}
Let $Q$ be a group that acts transitively on a set $O$, let $o\in O$, and let $Q_o$ be the stabilizer of $o$ in $Q$. Let $N$ be a normal subgroup of $Q$ which is transitive on $O$, and let
\[
N=D_0\supset D_1\supset\dots\supset D_d,\qquad D_d\subset Q_o,
\]
be a chain such that, for $j=1,\dots,d$, $D_j$ is a normal subgroup of $D_{j-1}$ and $D_{j-1}/D_j$ is abelian or a finite nonabelian simple group. Then there is a suitable chain from $Q$ to $Q_o$ with $k$ steps, where $k=0$ if $d=0$, and $k\le2^{d-1}$ if $d\ge1$.
\end{lemma}

For $Q=N=\Gamma$, $O=\Omega$, $o=\omega_0$ and the chain \eqref{eq:refined} we obtain Lemma~\ref{lem:chain}\ref{chainb} and the bound for $k$ in Remark~\ref{rem:bound}.

\begin{proof}
We use induction on $d$. If $d=0$, then $N\subset Q_o$. Since $N$ is transitive on $O$, it follows that $O=\{o\}$ and $Q=Q_o$. So the chain which consists only of $Q$ has the required properties. Let $d\ge1$, and suppose that the lemma holds for all smaller values of $d$.

\emph{Step 1: An auxiliary normal subgroup.} If $N/D_1$ is abelian, let $M$ be the subgroup of $N$ which is generated by all commutators of elements of $N$. If $N/D_1$ is a nonabelian simple group, let $M$ be the intersection of all groups $gD_1g^{-1}$ with $g\in Q$. In both cases, $M$ is a normal subgroup of $Q$ and $M\subset D_1$. For $o'\in O$ let
$M(o')=\{m(o'):m\in M\}$ be the orbit of $o'$ under $M$. These orbits form a partition of $O$. Since $M$ is normal, every $g\in Q$ maps the orbit $M(o')$ to the orbit $M(g(o'))$. So $Q$ acts on the set $\overline O$ of all orbits of $M$. This action and its restriction to $N$ are transitive. Let $H$ be the stabilizer of the orbit $M(o)$ in $Q$. Then
$Q_o\subset H$ and $M\subset H$.

\emph{Step 2: From $H$ to $Q_o$.} The group $H$ acts on the set $M(o)$, and $Q_o$ is the stabilizer of $o$ in $H$. The group $M$ is a normal subgroup of $H$ which is transitive on $M(o)$. We consider the chain
\[
M=M\cap D_1\supset M\cap D_2\supset\dots\supset M\cap D_d,\qquad M\cap D_d\subset Q_o .
\]
The group $M\cap D_j$ is a normal subgroup of $M\cap D_{j-1}$, and the quotient is isomorphic to the image of $M\cap D_{j-1}$ in $D_{j-1}/D_j$. This image is a normal subgroup, because $M\cap D_{j-1}$ is a normal subgroup of $D_{j-1}$. If $D_{j-1}/D_j$ is simple, it follows that the image is trivial or equal to $D_{j-1}/D_j$. So all quotients of the chain are abelian or
finite nonabelian simple groups. By the induction hypothesis, there is a suitable chain from $H$ to $Q_o$. It has no steps if $d=1$, and at most $2^{d-2}$ steps if $d\ge2$.

\emph{Step 3: From $Q$ to $H$.} The set $Q/H$ can be identified with $\overline O$. Let $C$ be the group of all elements of $N$ that map every orbit of $M$ to itself. This is a normal subgroup of $Q$ which contains $M$, and the group of permutations of $\overline O$ defined by the elements of $N$ is isomorphic to $N/C$.

If $N/D_1$ is abelian, then $N/C$ is abelian, because $C$ contains all commutators of elements of $N$. So the chain $Q\supset H$ is suitable. Now let $N/D_1$ be isomorphic to a finite nonabelian simple group $T$. For every $g\in Q$, the group $gD_1g^{-1}$ is a normal subgroup of $gNg^{-1}=N$, and $N/gD_1g^{-1}$ is isomorphic to $T$. So there is a surjective
homomorphism $N\to T$ whose kernel is $gD_1g^{-1}$. The intersection of these kernels is $M$. Hence $N/M$ is a subdirect power of $T$. We distinguish two cases.
\begin{itemize}[nosep]
\item Let $C\subset D_1$. Then $C=gCg^{-1}\subset gD_1g^{-1}$ for all $g\in Q$, and hence $C=M$. So $N/C$ is a subdirect power of $T$, and the chain $Q\supset H$ is suitable.
\item Let $C\not\subset D_1$. The set $CD_j$ of all products of an element of $C$ and an element of $D_j$ is a group, since $C$ is normal. The image of $C$ in the simple group $N/D_1$ is a normal subgroup different from $\{1\}$. So it is equal to $N/D_1$, which means that $CD_1=N$. We consider the chain
\[
N=CD_1\supset CD_2\supset\dots\supset CD_d,\qquad CD_d\subset H .
\]
The group $CD_j$ is a normal subgroup of $CD_{j-1}$, because it is mapped to itself by the conjugations with elements of $C$ and of $D_{j-1}$. Every coset of $CD_j$ in $CD_{j-1}$ contains an element of $D_{j-1}$. Hence $CD_{j-1}/CD_j$ is isomorphic to a quotient of $D_{j-1}/D_j$. So it is abelian or a finite nonabelian simple group. By the induction hypothesis for the
action of $Q$ on $\overline O$, there is a suitable chain from $Q$ to $H$. It has no steps if $d=1$, and at most $2^{d-2}$ steps if $d\ge2$.
\end{itemize}
The second case is treated separately, because $N/C$ is a quotient of $N/M$, and a quotient of a subdirect power of $T$ need not be a subdirect power of $T$ if infinitely many homomorphisms are involved.

The chains in Steps 2 and 3 can be combined to a suitable chain from $Q$ to $Q_o$. It has at most one step if $d=1$, and at most $2^{d-2}+2^{d-2}=2^{d-1}$ steps if $d\ge2$.
\end{proof}

\subsection{\texorpdfstring{Proof of Lemma~\ref{lem:shift} for nonabelian $N$}{Proof of the covering lemma for nonabelian N}}\label{app:shift}

We use the notation of Section~\ref{sec:lower} again. Let $N$ be a subdirect power of the finite nonabelian simple group $T$ with the homomorphisms $p_\xi:N\to T$, $\xi\in\Xi$. We recall that $N$ is a normal subgroup of $Q$ which is transitive on $O$, that $c=2(1+\mu)$, and that $\mu$ is the largest integer with $2^\mu\le|T|$. Let $s=s_j$. By \eqref{eq:nontrivial}, $s\in Q$ and $s\ne1$. If $\Fix(s)$ is empty, there is nothing to prove.
So we assume that $\Fix(s)$ is not empty. For a subgroup $R$ of $N$ let $\Fix(R)$ be the set of all elements of $O$ that are fixed by all elements of $R$. For $n\in N$ we have $\Fix(nRn^{-1})=n(\Fix(R))$.

\emph{Step 1: A finite subgroup of $N$.} Let $g\in N$. Since $N$ is a normal subgroup of $Q$, the commutator $[g,s]=g\,(sg^{-1}s^{-1})$ belongs to $N$. As $[g,s]=(gsg^{-1})\,s^{-1}$, it fixes all elements of $\Fix(s)\cap g(\Fix(s))$. We have $[g,s]\ne1$ for some $g\in N$. Otherwise $s$ would commute with all elements of $N$, so $\Fix(s)$ would be mapped to itself by all elements of the
transitive group $N$. This would imply $\Fix(s)=O$ and $s=1$. Hence there are $g\in N$ and $\xi_0\in\Xi$ with $p_{\xi_0}([g,s])\ne1$. The identity
\[
h\,[g,s]\,h^{-1}=[hg,s]\,[h,s]^{-1}\qquad(g,h\in N)
\]
shows that the group generated by all commutators $[g,s]$ with $g\in N$ is a normal subgroup of $N$. Its image under the surjective homomorphism $p_{\xi_0}$ is a normal subgroup of $T$ different from $\{1\}$, and hence it is equal to $T$. So we can choose $g_1,\dots,g_{m}\in N$ such that the elements $p_{\xi_0}([g_l,s])$, $l=1,\dots,m$, generate $T$ and none of them belongs to the
subgroup generated by the preceding ones. With each of these elements the order of the generated subgroup is multiplied by an integer greater than one. Therefore $2^{m}\le|T|$, and hence $m\le\mu$.

Let $R_0$ be the subgroup of $N$ generated by $[g_1,s],\dots,[g_{m},s]$. Then $p_{\xi_0}(R_0)=T$, and $R_0$ fixes all elements of the set
\begin{equation}\label{eq:Phi}
\Phi=\Fix(s)\cap g_1(\Fix(s))\cap\dots\cap g_{m}(\Fix(s)) .
\end{equation}
The group $R_0$ is finite. Indeed, the restriction of $p_\xi$ to $R_0$ is determined by the elements $p_\xi([g_l,s])$, $l=1,\dots,m$, of the finite group $T$. So there are only finitely many different restrictions, and every element of $R_0$ is determined by its images under them.

\emph{Step 2: A subgroup isomorphic to $T$.} Among all subgroups $R$ of $R_0$ with $p_{\xi_0}(R)=T$ we choose one with the smallest possible number of elements. We claim that, for every $\xi\in\Xi$, the restriction of $p_\xi$ to $R$ is either trivial or an isomorphism from $R$ to $T$. Let $E_\xi$ be the kernel of this restriction. Then $p_{\xi_0}(E_\xi)$ is a normal
subgroup of $T$. If it is equal to $T$, then $E_\xi=R$ by the choice of $R$. Otherwise it is equal to $\{1\}$, that is, $E_\xi\subset E_{\xi_0}$. Since $|R|/|E_\xi|\le|T|=|R|/|E_{\xi_0}|$, it follows that $E_\xi=E_{\xi_0}$. So the elements of $E_{\xi_0}$ belong to all groups $E_\xi$, and hence $E_{\xi_0}=\{1\}$. This proves the claim. In particular, $R$ is isomorphic to $T$.

Let $\Xi'$ be the set of all $\xi\in\Xi$ for which the restriction of $p_\xi$ to $R$ is an isomorphism. For $n\in N$ and $\xi\in\Xi'$ let $n_\xi$ be the element of $R$ with $p_\xi(n_\xi)=p_\xi(n)$. The map $n\mapsto n_\xi$ is a homomorphism from $N$ to $R$, and $r_\xi=r$ for $r\in R$.

\emph{Step 3: Three conjugate subgroups.} Let $a,b\in N$ and $n=a^{-1}b$, and let $W$ be the group generated by $R$, $aRa^{-1}$ and $bRb^{-1}$. We claim that
\begin{equation}\label{eq:three}
nRn^{-1}\subset W .
\end{equation}
Let $\Pi$ be the set of all pairs $(a_\xi,b_\xi)$ with $\xi\in\Xi'$. This is a finite subset of $R\times R$. For $r\in R$ and $\xi\in\Xi'$ we have
\[
r_\xi=r,\qquad (ara^{-1})_\xi=a_\xi ra_\xi^{-1},\qquad (brb^{-1})_\xi=b_\xi rb_\xi^{-1},\qquad (nrn^{-1})_\xi=a_\xi^{-1}b_\xi r\,b_\xi^{-1}a_\xi .
\]
So for each of these elements, and hence for all elements $w$ of $W$, the component $w_\xi$ depends only on the pair $(a_\xi,b_\xi)$. In this way, every $w\in W$ and every element of $nRn^{-1}$ defines a function on $\Pi$ with values in $R$. If $\xi\in\Xi\setminus\Xi'$, then $p_\xi$ is trivial on $R$, on all conjugates of $R$, and on $W$. Hence an element of $W$ or of $nRn^{-1}$ is
determined by the corresponding function. It is therefore sufficient to prove that \emph{all} functions $\Pi\to R$ correspond to elements of $W$. Let $\cW$ be the group of all functions that correspond to elements of $W$.

(i) Let $y=(y_1,y_2)$ and $y'=(y_1',y_2')$ be different elements of $\Pi$. Then for every $r\in R$ there is a function $w\in\cW$ with $w(y)=r$ and $w(y')=1$. To prove this, let $y_1\ne y_1'$; the case $y_2\ne y_2'$ is analogous. Since $R$ is simple and not abelian, only the element $1$ commutes with all elements of $R$. So there is an $r_1\in R$ with $y_1r_1y_1^{-1}\ne y_1'r_1y_1'^{-1}$. The
product of the function $(z_1,z_2)\mapsto z_1r_1z_1^{-1}$ and the constant function $y_1'r_1^{-1}y_1'^{-1}$ belongs to $\cW$. It has the value $1$ at $y'$ and a value different from $1$ at $y$. The values at $y$ of all functions $w\in\cW$ with $w(y')=1$ form a subgroup of $R$. It is a normal subgroup, because $\cW$ contains all constant functions. Since it is different from
$\{1\}$, it is equal to $R$.

(ii) Let $y\in\Pi$, and let $y^1,\dots,y^p$ be the other elements of $\Pi$. We show by induction on $l=0,\dots,p$ that for every $r\in R$ there is a function $w\in\cW$ with $w(y)=r$ and $w(y^1)=\dots=w(y^l)=1$. For $l=0$ we use a constant function. Suppose that the assertion holds for some $l<p$. For $r_1,r_2\in R$ choose $w_1\in\cW$ with $w_1(y)=r_1$ and $w_1(y^1)=\dots=w_1(y^l)=1$, and, by
(i), $w_2\in\cW$ with $w_2(y)=r_2$ and $w_2(y^{l+1})=1$. The commutator $[w_1,w_2]$ has the value $[r_1,r_2]$ at $y$ and the value $1$ at $y^1,\dots,y^{l+1}$. The commutators of elements of $R$ generate a normal subgroup different from $\{1\}$, that is, they generate $R$. This proves the assertion for $l+1$.

By (ii) with $l=p$, the group $\cW$ contains all functions that differ from $1$ at only one element of $\Pi$. Every function $\Pi\to R$ is a product of such functions. This proves \eqref{eq:three}.

\emph{Step 4: Two disjoint sets.} There is an $n\in N$ such that $\Fix(R)\cap n(\Fix(R))=\emptyset$. Suppose that this is not true. Then $\Fix(R)$ is not empty, and we fix an element $o\in\Fix(R)$. Let $n\in N$ be arbitrary. By assumption, there is an $o'\in\Fix(R)$ which is also fixed by $nRn^{-1}$. Since $N$ is transitive, there is an $a\in N$ with $a(o')=o$. Let $b=an$. Then
$n=a^{-1}b$. The groups $aRa^{-1}$ and $bRb^{-1}=a(nRn^{-1})a^{-1}$ fix $a(o')=o$. So the group $W$ in Step~3 fixes $o$, and by \eqref{eq:three} the group $nRn^{-1}$ fixes $o$. This means that $R$ fixes $n^{-1}(o)$. Since $n\in N$ is arbitrary and $N$ is transitive, $R$ fixes all elements of $O$. Hence $R=\{1\}$, which is a contradiction.

\emph{Step 5: Conclusion.} Let $n$ be as in Step 4. Since $R\subset R_0$, the set $\Phi$ in \eqref{eq:Phi} is contained in $\Fix(R)$. Hence $\Phi\cap n(\Phi)=\emptyset$. In other words, no element of $O$ belongs to all of the $2(1+m)$ sets
\[
\Fix(s),\quad g_l(\Fix(s)),\quad n(\Fix(s)),\quad ng_l(\Fix(s))\qquad(l=1,\dots,m) .
\]
Since $2(1+m)\le c$, the assertion of Lemma~\ref{lem:shift} follows, if some of the sets are repeated in the case $m<\mu$. \qed

\bibliographystyle{plainurl}
\bibliography{Witsenhausen}
\end{document}